\documentclass[11pt,reqno]{amsart}
\usepackage[T1]{fontenc}
\usepackage[utf8]{inputenc}
\usepackage{fullpage}

 \newif\ifHideFoot
\HideFoottrue 

\ifHideFoot
\else
\usepackage[notref,notcite]{showkeys}
\fi 

\usepackage{amssymb,amsmath,amsthm,amscd,mathrsfs,graphicx}
\usepackage[dvipsnames]{xcolor}
\usepackage[cmtip,all,matrix,arrow,tips,curve]{xy}
\usepackage{comment}

\newif\ifarxivversion
\ifdefined\JOURNALVERSION
  \arxivversionfalse
\else
  \arxivversiontrue
\fi

\usepackage{hyperref}
\hypersetup{colorlinks=true,citecolor=ForestGreen,linkcolor=Maroon,urlcolor=NavyBlue}
\usepackage{mathtools}
\usepackage{mathpazo}
\usepackage{cleveref}
\usepackage{enumitem}
\usepackage{tikz-cd}

\numberwithin{equation}{section}
\newtheorem{teo}{Theorem}[section]

\newtheorem{lem}[teo]{Lemma}

\newtheorem{teoalpha}{Theorem}

\theoremstyle{definition}
\newtheorem{exa}[teo]{Example}
\newtheorem{dfn}[teo]{Definition}
\theoremstyle{remark}
\newtheorem{rem}[teo]{Remark}

\ifHideFoot

\newcommand{\Yano}[1]{}
\newcommand{\Shend}[1]{}

\else 

\newcommand{\marg}[1]{\normalsize{{
\color{red}\footnote{{\color{blue}#1}}}{\marginpar[\vskip
-.25cm{\color{red}\hfill\tiny\thefootnote$\implies$}]{\vskip
-.2cm{\color{red}$\impliedby$\tiny\thefootnote}}}}}
\newcommand{\Yano}[1]{\marg{(Yano) #1}}
\newcommand{\Shend}[1]{\marg{(Shend) #1}}

\fi

\newcommand{\C}{\mathbb{C}}
\newcommand{\Q}{\mathbb{Q}}

\newcommand{\Db}{D^b}

\newcommand{\IC}{\operatorname{IC}}

\newcommand{\Mbar}{\overline{\mathcal M}}

\newcommand{\suboplus}{%
  \mathrel{\vcenter{\offinterlineskip
    \halign{\hfil$##$\hfil\cr
      \scriptstyle\subset\cr
      \noalign{\kern 0.25ex}
      \oplus\cr
    }}}%
}

\title[Hodge modules and moduli of curves]
{Hodge modules, the decomposition theorem, and moduli of curves}

\author{Shend Zhjeqi}
\address{University of Michigan, Department of Mathematics, 
Ann Arbor, MI 48109, USA }
\email{shendzh@umich.edu}

\date{\today}

\newcommand{\cS}{\mathcal{S}}

\begin{document}

\begin{abstract}
We consider the decomposition theorem, at the level of Hodge modules, for forgetful morphisms between moduli stacks of marked stable curves.  
We use a version of the decomposition theorem for stacks established recently by Davison, which follows from work of Achar and Bernstein--Lunts on equivariant Hodge modules.  For all of the forgetful morphisms for genus zero marked stable curves, and for the one- and two-point forgetful morphisms for marked stable curves in any genus, we describe all the data arising in the decomposition theorem, such as supports, local systems, multiplicities, and shifts. More generally, we do the same for  one-point forgetful morphisms between Hassett spaces in any genus.  Our last result is that for forgetful morphisms for marked stable curves, every stable-graph boundary stratum in the moduli space occurs as a support in the decomposition theorem for a suitable forgetful morphism that forgets sufficiently many markings.  Our results have some overlap with the recent work of Zhang regarding the decomposition theorem at the level of constructible complexes, although our techniques differ. 
\end{abstract}

\maketitle

\section{Introduction}

The decomposition theorem expresses the direct image of a pure Hodge module under a proper
algebraic map of varieties as a direct sum of shifted pure Hodge modules. The decomposition theorem has many homological applications; for example, in \cite[Prop. 24]{MiglioriniShende2013}, knowing the decomposition theorem for relative Hilbert schemes of points for families of curves over a smooth base yielded the independence of perverse filtrations on cohomologies of the fibers of these relative Hilbert schemes. Similar results hold for families of compactified Jacobians \cite[Thm. 1.1]{MaulikYun2014}.
A related support problem arises for universal compactified Jacobians, namely, the support theorem of Migliorini--Shende--Viviani implies that the push forward of $\mathbb Q^H$ for a
smoothable fine universal compactified Jacobian has only full-support summands
\cite[Thm.~1.7]{MSV}.  Pandharipande--Petersen--Schmitt--Wood used this  to prove that
the cohomology of such universal compactified Jacobians is independent of the degree and stability
condition, and they gave a separate proof based on stable-graph boundary combinatorics
\cite[Thm.~1.2 and Secs.~3.1--3.4]{PPSW2026}.  Wu subsequently proved a full-support theorem for relative good-moduli universal
compactified Jacobians and described the resulting decomposition explicitly
\cite[Thm.~1.1]{Wu2026}.   
In another direction, the decomposition theorem has been used to compute the intersection cohomology of moduli of semistable vector bundles of arbitrary rank over a curve \cite{FelisettiSzenesTrapeznikova2025}.  The papers \cite{Schnell2023HodgeTheory,
deCataldoKimSchnell2026Support, MaulikShen2022IntersectionCohomology,Park2023DuBois} use the decomposition theorem for a number of other applications.

In applications, determining the supports, local systems, shifts, and multiplicities of the summands that arise from applying the decomposition theorem can be quite difficult (see e.g., \cite{MaulikShen2021Endoscopic, MauriMiglioriniPagaria2023, deCataldoHeinlothMigliorini2021, GrushevskyHulek2017Satake,MaulikShen2023CohomologicalIndependence,GoettscheSoergel1993,Franco2020}). To give a sense of the scale of the problem, one can consider the work of 
 Mauri, Migliorini, and Pagaria determining the summands in the decomposition theorem for the $\mathrm{GL}_n$ Hitchin morphism  \cite[Thms.~1.1, 1.6, and~1.8]{MauriMiglioriniPagaria2023}  over the locus of reduced spectral curves, or the work of Grushevsky and Hulek determining the summands in the decomposition theorem for the second Voronoi morphism $\overline{\mathcal A}_g^{\operatorname{Vor}}\to \overline{\mathcal A}_g^{\operatorname{Sat}}$
 \cite[Sections~3 and~7--9]{GrushevskyHulek2017Satake}.

  The aim of this paper is to determine these data for several forgetful morphisms between compactified moduli spaces of pointed curves. These spaces are smooth DM stacks. The decomposition theorem for Hodge modules on stacks is known; for one approach, see \cite{DavisonBPS}, which follows from work of Achar \cite{achar_2013} and Bernstein--Lunts \cite{BernsteinLunts1994} on equivariant Hodge modules. For another approach, following \cite{tubach_2024}, see Appendix \S \ref{app: Decomposition Theorem for stacks}.
   The push forward used in this version of the decomposition theorem agrees with the push forward constructed recently by Tubach in more generality \cite{tubach_2024},  and which we used recently in another paper \cite{CMZlog_general_type_KSBA} to investigate the log kodaira dimension of KSBA moduli spaces.

 Our first class of examples consists of the genus-zero forgetful morphisms
\[
 f_{0,n,m}:=f_{n,m}\colon \overline M_{0,n}\longrightarrow \overline M_{0,m},
\qquad n\ge m\ge3,
\]
which are in fact projective morphisms of smooth projective varieties, and so we can use the classical decomposition theorem for these results.  
The boundary strata of $\overline M_{0,m}$ are indexed by stable $m$-labelled trees.  If $\Gamma$
is such a tree, we write $S_\Gamma\subseteq\overline M_{0,m}$ for the corresponding stratum and
$e(\Gamma)$ for the number of internal edges of $\Gamma$; i.e., not including legs.  Using Knudsen's description of the
universal curve \cite[Prop.~2.1, Thm.~2.4, and Cor.~2.6]{KnudsenII} and the standard boundary stratification
\cite[Secs.~6.6--7.1]{KontsevichManin1994}, we prove that every simple summand in the
decomposition theorem for $f_{n,m}$ is a shift and Tate twist of a (Hodge module theoretic) intersection complex $IC_{\overline S_\Gamma}(\mathbb Q^H)$. We recall that the intersection complex is just another name for the minimal extension, see \cite[Def.~1.4.22]{BBD} and \cite[(4.5.10)]{Saito1990}. More precisely, $\overline S_\Gamma$ occurs as a support if
and only if $(\operatorname{codim}_{\overline M_{0,m}}\overline S_\Gamma =)$ $e(\Gamma)\le n-m$.   Note that this bound is necessary by the Goresky--MacPherson support estimate \cite[Thm.~7.3.1]{Ngo2010} (see Lemma \ref{lem:support-estimate}). 

\begin{teoalpha}[Explicit decomposition in genus $0$]\label{mainthm:genus0-explicit-decomposition}
For every $n\geq m\geq 3$, there exist uniquely determined integers $p_{n,m,\Gamma,i}\geq 0$ satisfying a recursive formula in terms of generating functions (see Theorem \ref{thm:recursion}), such that
\begin{align*}
f_{0,n,m,+}\mathbb{Q}^H_{\overline{ M}_{0,n}}[\dim \overline{M}_{0,n}]&
\simeq \bigoplus_{\Gamma}\bigoplus_{i\geq0}
IC_{\overline S_\Gamma}(\mathbb Q^H)(-i)^{\oplus p_{n,m,\Gamma,i}}
[n-m+e(\Gamma)-2i]
\end{align*}
where the sum is over all possible dual graphs $\Gamma$ of curves in $\overline M_{0,m}$.  
\end{teoalpha}

For concreteness, we provide a few examples of the theorem here.

\begin{exa}[The case $n=m+1$]
Let $m\geq 3$. Then the decomposition for the
level-one forgetful morphism is
\begin{align*}
f_{0,m+1,m,+}\mathbb Q^H_{\overline M_{0,m+1}}[m-2]
\simeq{}&
IC_{\overline M_{0,m}}(\mathbb Q^H)[1]
\oplus
IC_{\overline M_{0,m}}(\mathbb Q^H)(-1)[-1]
\\
&\oplus
\bigoplus_{\substack{\Gamma\\ e(\Gamma)=1}}
IC_{\overline S_\Gamma}(\mathbb Q^H)(-1),
\end{align*}
where the last sum ranges over all stable genus-zero dual graphs with
$m$ legs and exactly one edge; these are divisorial strata. Thus, the two full-support summands occur
with multiplicity one, and for every irreducible boundary divisor of
$\overline M_{0,m}$ there is precisely one summand, also with
multiplicity one. No other summands occur.
\end{exa}

\begin{exa}[Examples of $2$- and $3$-pointed forgetful morphisms]
    Let $\bullet_{m}$ denote the dual graph with one vertex,
$m$ labelled legs, and no edges.  We take the case $(n,m)=(6,4)$ and we write out the full support terms more concretely,
\begin{align*}
f_{0,6,4,+}\mathbb Q^H_{\overline M_{0,6}}[3]
\simeq{}&
\mathbb Q^H_{\overline M_{0,4}}[3]
\oplus
\mathbb Q^H_{\overline M_{0,4}}(-1)^{\oplus6}[1]
\oplus
\mathbb Q^H_{\overline M_{0,4}}(-2)[-1]
\\
&\oplus
\bigoplus_{\Gamma\neq\bullet_{4}}
\bigoplus_{i\geq0}
IC_{\overline S_\Gamma}(\mathbb Q^H)(-i)^{
\oplus p_{6,4,\Gamma,i}}
[2+e(\Gamma)-2i],
\end{align*}

and similarly, for the case $(n,m)=(8,5)$,

\begin{align*}
f_{0,8,5,+}\mathbb Q^H_{\overline M_{0,8}}[5]
\simeq{}&
\mathbb Q^H_{\overline M_{0,5}}[5]
\oplus
\mathbb Q^H_{\overline M_{0,5}}(-1)^{\oplus24}[3]
\oplus
\mathbb Q^H_{\overline M_{0,5}}(-2)^{\oplus24}[1]
\oplus
\mathbb Q^H_{\overline M_{0,5}}(-3)[-1]
\\
&\oplus
\bigoplus_{\Gamma\neq\bullet_{5}}
\bigoplus_{i\geq0}
IC_{\overline S_\Gamma}(\mathbb Q^H)(-i)^{
\oplus p_{8,5,\Gamma,i}}
[3+e(\Gamma)-2i].
\end{align*}
\end{exa}

From \Cref{mainthm:genus0-explicit-decomposition} one sees already that the decompositions for  compactified Jacobians exhibit
very different support behavior from the decompositions for the forgetful morphisms for moduli of curves; in the compactified Jacobian case, the push forward has only full support summands, whereas the push forward by the forgetful-maps for curves have summands supported on smaller substacks. The difference reflects what the two different families detect in a degeneration to a separating curve $C=C_{1}\cup_{q}C_{2}$. The universal curve detects the irreducible components of the fiber: $H^{2}(C)$ has one generator for each component, and therefore gains an additional class along a separating boundary divisor, producing a summand supported there. By contrast, the compactified Jacobian is governed by $H^{1}(C)$, and at a separating node one has $H^{1}(C)\simeq H^{1}(C_{1})\oplus H^{1}(C_{2})$; the corresponding compactified Jacobian is a product of the compactified Jacobians  of the two components, so its cohomology does not generate an extra summand over this locus.

\Cref{mainthm:genus0-explicit-decomposition} also determines 
 corresponding multiplicity Laurent polynomials (see Def. \ref{multiplicity_polynomial}) which encode the integers $p_{n,m,\Gamma,i}$; we give a recursive formula for these polynomials. The explicit Betti-number formula has already appeared in work of other people, see
\cite[Cor.~1.2]{AluffiMarcolliNascimento2025}. 
\Cref{mainthm:genus0-explicit-decomposition} is proved in \Cref{thm:genus0-explicit-decomposition}. After stating some related results below, we discuss the strategy of the proof. 

Note that over $M_{0,m}$, the fibers of $f_{n,m}$ are Fulton--MacPherson compactifications of
configurations on a rational curve with $m$ punctures.  The Chow motives and Chow rings of ordinary and weighted Fulton--MacPherson spaces have been studied by Li \cite[Thm.~4.2]{LiFMmotive}, Sato  \cite[Thms.~1.1--1.2]{Sato2013}, and Petersen
 \cite[Thms.~3.2 and~3.4]{PetersenFMChow}.  Bergstr\"om and Minabe used Hassett reduction
morphisms to obtain a recursive calculation of the $S_n$-equivariant cohomology of
$\overline M_{0,n}$ \cite[Thm.~3.2]{BergstromMinabe}.  All of these are fiberwise or absolute calculations.  Our
results are relative: they determine how the cohomology of the fibers assemble into intersection-complex summands over the whole of $\overline M_{0,m}$.

\medskip 
Next we consider the arbitrary genus case, and assume always that $2g-2+n>0$.  Our second class of examples is the universal curve
\[
f_{g,n}=f_{g,n+1,n}\colon \overline{\mathcal M}_{g,n+1}
   \longrightarrow \overline{\mathcal M}_{g,n}.
\]

  Since this morphism has one-dimensional fibers,
 the Goresky--MacPherson support estimate for the decomposition theorem allows only divisorial supports to appear in the summands whose support are properly contained in $\overline{\mathcal M}_{g,n}$.  We prove that the only  divisors that do occur are the separating boundary divisors. 
We denote by $\mathbb L_{h,S}$ on the open stratum of the divisor $\Delta_{h,S}$
 the constant local system, unless the two components are
interchanged by an involution (this is the case $n=0$, $g$ is even, and the divisor corresponds to two curves of equal genus meeting at a point), in which case it descends to the sign local system, see \Cref{sign-local-system-and-else}.
We denote by $\mathbb V:=\mathbb V_{g,n}:=R^1{\pi_{g,n}}_*\mathbb Q$
the local system associated to the universal smooth curve $\pi_{g,n}:\mathcal C_{g,n}\to \mathcal M_{g,n}$.  

\begin{teoalpha}\label{mainthm:univ-curve-decomposition}
For every pair of non-negative integers $g$ and $n$ such that $2g-2+n>0$, we have that in $D^b(\mathsf {MHM}(\overline{\mathcal M}_{g,n}))$, 
\begin{align}\label{eq:main-decomposition}
f_{g,n,+}\mathbb Q^H_{\overline{\mathcal M}_{g,n+1}}[\dim \overline{\mathcal M}_{g,n+1}] \simeq{}& \mathbb Q^H_{\overline{\mathcal M}_{g,n}}[\dim \overline{\mathcal M}_{g,n}+1] \oplus IC_{\overline{\mathcal M}_{g,n}}(\mathbb V) \oplus \mathbb Q^H_{\overline{\mathcal M}_{g,n}}(-1)[\dim \overline{\mathcal M}_{g,n} -1]
\notag\\
&\oplus \bigoplus_{(h,S)\in\mathscr I^{\mathrm{sep}}_{g,n}} IC_{\Delta_{h,S}}( \mathbb L_{h,S})(-1)
\end{align}
where the sum is over the indexing set $\mathscr I^{\mathrm{sep}}_{g,n}$ of the separating boundary divisors; see Definition \ref{dfn:separating-boundary-index} and \Cref{sign-local-system-and-else}.
\end{teoalpha}

The genus-two compact-type case of this calculation appeared earlier in work of Petersen and
Tommasi.  Let
\[
\rho\colon\mathcal C^{\mathrm{ct}}_2\longrightarrow
\mathcal M^{\mathrm{ct}}_2
\]
be the universal curve over the compact type locus of  curves in $\overline{\mathcal{M}}_{2}$ and let
\[
j\colon\operatorname{Sym}^2\mathcal M_{1,1}
   \hookrightarrow\mathcal M^{\mathrm{ct}}_2
\]
denote the separating boundary.  In the $\ell$-adic setting, Petersen and Tommasi computed
\[
R^2\rho_*\mathbb Q_\ell
   \cong
   \mathbb Q_\ell(-1)\oplus j_*\mathcal{L}(-1),
\]
where $\mathcal{L}$ is the sign local system generated by the difference of the fundamental classes of the two elliptic-curve-components \cite[Lem.~5.2]{PetersenTommasi2014}.
Petersen further studied
\[
\mathcal M^{\mathrm{ct}}_{2,r}\longrightarrow\mathcal M^{\mathrm{ct}}_2
\]
for arbitrary $r$, proving that the summands have support either on the whole base or on
$\operatorname{Sym}^2\mathcal M_{1,1}$ and essentially computed the decomposition over this locus
\cite[Thm.~2.1, Rem.~4.1, and Props.~4.2--4.4]{Petersen2016}.  Our universal-curve theorem recovers the
Petersen--Tommasi calculation for $r=1$ after restricting our result to the case $(g,n)=(2,0)$ and to the compact type locus. At higher levels - meaning for the morphisms that forget more points - every stable-graph stratum eventually occurs as a support if one forgets sufficiently many points. 

\medskip 
In fact, the strategies we use in Theorem \ref{mainthm:univ-curve-decomposition} work in more generality for the Hassett moduli spaces $\overline {\mathcal M}_{g,A}$ of stable curves with $n$ marked points having weights $A=(a_1,\ldots,a_n)$ with $0<a_i\leq 1$ and  $2g-2+\sum_{i=1}^n a_i>0$. 
 Hassett constructs the
smooth proper Deligne--Mumford stacks $\overline{\mathcal M}_{g,A}$
\cite[Thm.~2.1 and Prop.~5.1]{Hassett2003} and the reduction and forgetful
morphisms between them
\cite[Thm.~4.1, Rem.~4.2, and Thm.~4.3]{Hassett2003}.  Forgetting a marking of weight $b$ factors
through the reduction to weight zero.  The reduction is birational and has exceptional loci over
collision strata indexed by subsets $I\subseteq\{1,\ldots,n\}$ satisfying
\[
|I|\ge2,\qquad
a_I:=\sum_{i\in I}a_i\le1,\qquad
a_I+b>1.
\]
Over the general point of such a stratum, the exceptional fiber is the genus-zero Hassett space
\[
T_I=\overline{\mathcal M}_{0,((a_i)_{i\in I},b,1)};
\]
see \cite[Prop.~4.5]{Hassett2003}. We consider the one-point forgetful morphism
$$
f_{g,A',A}: \overline {\mathcal M}_{g,A'}\longrightarrow \overline {\mathcal M}_{g,A}
$$
where $A'=(A,b):=(a_1,\dots,a_n,b)$. Let
$\pi:\mathcal C_{g,A}\to \mathcal M_{g,A}$ be the universal curve. Set $\mathbb V:=R^1\pi_*\mathbb Q$. For $(h,S)\in\mathscr I^{\mathrm{sep}}_{g,A}$ (see Definition \cref{dfn:Indexing-set-separting-divs-Hassett-space}), let
\[
\mathbb L_{h,S}:=
\begin{cases}
\mathbb L_{\mathrm{sgn}},
&\text{if }n=0,\ g\text{ is even, and }h=g/2,\\[2mm]
\Q_{\Delta_{h,S}^{\circ}},
&\text{otherwise},
\end{cases}
\]
where $\mathbb L_{\mathrm{sgn}}$ is the sign local system associated with
the involution exchanging the two components; see
\Cref{L_h_S-local-system-on-Hassett-spaces}.

\begin{teoalpha}\label{mainthm:one-point-Hassett-forgetful}
Assume $A=(a_1,\ldots,a_n)$ with $0<a_i\leq 1$ and  $2g-2+\sum_{i=1}^n a_i>0$, and let  $A'=(a_1,\dots,a_n,b)$ with $0<b\le 1$.  In the notation above,  there exist recursively defined integers $m_{I,j}\ge 0$, see \Cref{eq:m-recursion}, such that in 
$\Db\mathsf {MHM}(\overline{\mathcal M}_{g,A})$, 
\begin{align}\label{eq:hassett-decomposition-intro}
f_{g,A',A,+}\mathbb Q^H_{\overline{\mathcal M}_{g,A'}}[\dim \overline{\mathcal M}_{g,A'}] \simeq{}& \mathbb Q^H_{\overline{\mathcal M}_{g,A}}[\dim \overline{\mathcal M}_{g,A}+1] \oplus IC_{\overline{\mathcal M}_{g,A}}(\mathbb V) \oplus \mathbb Q^H_{\overline{\mathcal M}_{g,A}}(-1)[\dim \overline{\mathcal M}_{g,A}-1]
\notag\\
&\oplus \bigoplus_{(h,S)\in\mathscr I^{\mathrm{sep}}_{g,A}} IC_{\Delta_{h,S}}(\mathbb L_{h,S})(-1)
\notag\\
&\oplus \bigoplus_{I\in\mathscr C(A,b)} \bigoplus_{j=1}^{c_I} IC_{\Delta_I}(\mathbb Q^H)^{\oplus
m_{I,j}}(-j)[c_I+1-2j].
\end{align}
where the second sum is over the indexing set $\mathscr I^{\mathrm{sep}}_{g,A}$ of the separating boundary divisors; see Definition \ref{dfn:Indexing-set-separting-divs-Hassett-space} and the third sum is over the indexing set $\mathscr C(A,b)$ of the strata given by the divisors corresponding to points colliding, and the intersections of such divisors; see Definition \ref{eq:critical-collision-sets}. For $\Delta_I$ and $c_I$, see Definitions \ref{eq:Delta-I-definition} and \ref{codimension-definition} respectively.
\end{teoalpha}

We now outline the proofs of  Theorems \ref{mainthm:genus0-explicit-decomposition}, \ref{mainthm:univ-curve-decomposition}, and \ref{mainthm:one-point-Hassett-forgetful}.  
First, one has to understand the case $n=m+1$, which we refer to as level
$1$ maps.  One builds a guess for the decomposition, identifies the local
systems on the divisorial strata using natural cycle classes (see the proof
of Lemma~\ref{lem:genus0-universal-curve}), chooses the corresponding
decomposition-theorem inclusions, and then proves stalkwise that the resulting
map to
$f_{g,n+1,n,+}\mathbb Q^H_{\overline{\mathcal M}_{g,n+1}}
[\dim\mathcal M_{g,n+1}]$ is an isomorphism.  By proper base change, the
stalks of the latter are the cohomology of the fibers of $f_{g,n+1,n}$.
For Theorem~\ref{mainthm:genus0-explicit-decomposition}, the result then
follows by combinatorics and bookkeeping.  For
Theorem~\ref{mainthm:one-point-Hassett-forgetful}, one further uses that
decreasing the weight of a point in a Hassett space to zero factors the forgetful map as a birational morphism followed by the universal curve.  The latter morphisms are described in
\cite[Thm.~4.1, Rem.~4.2, Thm.~4.3, and Prop.~4.5]{Hassett2003}. We note that this strategy can be employed to compute the decomposition theorem for all forgetful maps. However, this becomes computationally more difficult. We will present another argument for the morphisms that forget two points.

\medskip 
Let
\[
\mathbb V_n:=
R^1\!\left(
f_{g,n+1,n}|_{f_{g,n+1,n}^{-1}(\mathcal M_{g,n})}
\right)_*\Q,
\]
and set $P_n:=IC_{\overline{\mathcal M}_{g,n}}(\mathbb V_n),$ and $ Q_n:=IC_{\overline{\mathcal M}_{g,n}}(\mathbb V_n^{\otimes2}).$
The indexing set $\mathscr I^{\mathrm{sep}}_{g,n}$ of the separating boundary divisors is defined in Definition~\ref{dfn:separating-boundary-index}.  For
$\delta=[(h,S)]\in\mathscr I^{\mathrm{sep}}_{g,n}$, let
\[
\xi_\delta^\circ:\widetilde{S}_{\delta}:=
\mathcal M_{h,S\cup\{\bullet\}}
\times
\mathcal M_{g-h,S^c\cup\{\bullet\}}
\longrightarrow\Delta_\delta^\circ
\]
be the clutching map, and let
$\pi_{\delta,\pm}:\mathcal C_{\delta,\pm}\to \widetilde{S}_{\delta}$ be the two
universal component curves pulled to the product.  We denote by $\mathbb W_\delta$ the
rank-$2g$ local system characterized by
\[
(\xi_\delta^\circ)^*\mathbb W_\delta
\simeq
R^1\pi_{\delta,+,*}\Q
\oplus
R^1\pi_{\delta,-,*}\Q,
\]
in the case that $\operatorname{Aut}(\Gamma)=\{1\}$, its action is of course trivial. If there is an involution of $\Gamma$, the two factors have a $\mathbb{Z}/2$-action interchanging them. We also have
\[
\mathbb A_\delta\simeq
\begin{cases}
\Q_{\Delta_\delta^\circ}^{\oplus3},
&\text{if $\delta$ is nonsymmetric},\\[2mm]
\Q_{\Delta_\delta^\circ}\oplus
\mathbb L_{\mathrm{sgn}}^{\oplus2},
&\text{if $\delta$ is symmetric},
\end{cases}
\qquad
\mathbb B_\delta\simeq\mathbb W_\delta^{\oplus2}.
\]
Thus $\mathbb A_\delta$ has rank three and $\mathbb B_\delta$ has
rank $4g$.

Let $\mathscr T^{(2)}_{g,n}$ and $\mathscr B_{g,n}$ denote,
respectively, the sets of stable two-edge trees and stable two-edge banana graphs
of type $(g,n)$.  For
$\Gamma\in\mathscr T^{(2)}_{g,n}$, 
\[
\mathbb T_\Gamma\simeq
\begin{cases}
\Q_{\mathcal S_\Gamma}^{\oplus2},
&\text{if $\operatorname{Aut}(\Gamma)=\{1\}$},\\[2mm]
\Q_{\mathcal S_\Gamma}\oplus\mathbb L_{\mathrm{sgn}},
&\text{if $\operatorname{Aut}(\Gamma)\simeq\mathbb Z/2\mathbb Z$}.
\end{cases}
\]

\begin{teoalpha}[The level-two decomposition]
\label{mainthm:level-two-comparison-map}
There is a noncanonical isomorphism in
$\Db\operatorname{MHM}(\overline{\mathcal{M}}_{g,n})$
\begin{equation}\label{eq:K2-candidate-intro}
\begin{aligned}
f_{g,n+2,n,+}
\mathbb Q^H_{\overline{\mathcal M}_{g,n+2}}
[\dim\overline{\mathcal M}_{g,n+2}]
\simeq{}&
\mathbb Q^H_{\overline{\mathcal M}_{g,n}}[d_n+2]
\oplus P_n[1]^{\oplus2}
\oplus Q_n
\\
&\oplus
\bigl(
\mathbb Q^H_{\overline{\mathcal M}_{g,n}}(-1)[d_n]
\bigr)^{\oplus(n+2)}
\oplus P_n(-1)[-1]^{\oplus2}
\\
&\oplus
\mathbb Q^H_{\overline{\mathcal M}_{g,n}}(-2)[d_n-2]
\\
&\oplus
\bigoplus_{\delta\in\mathscr I^{\mathrm{sep}}_{g,n}}
\left(
IC_{\Delta_\delta}(\mathbb A_\delta)(-1)[1]
\oplus IC_{\Delta_\delta}(\mathbb B_\delta)(-1)
\oplus IC_{\Delta_\delta}(\mathbb A_\delta)(-2)[-1]
\right)
\\
&\oplus
\bigoplus_{\Gamma\in\mathscr T^{(2)}_{g,n}}
IC_{\overline{\mathcal S}_\Gamma}(\mathbb T_\Gamma)(-2)
\\
&\oplus
\bigoplus_{\Gamma\in\mathscr B_{g,n}}
IC_{\overline{\mathcal S}_\Gamma}
\bigl(\Q_{\mathcal S_\Gamma}\bigr)(-2).
\end{aligned}
\end{equation}
\end{teoalpha}

\vspace{2mm}

We now outline the proof of Theorem \ref{mainthm:level-two-comparison-map}. 
We first apply the decomposition theorem and identify the coefficient variations of the resulting strict-support summands in increasing codimension. Constructibility with respect to the stable-graph stratification is an essential ingredient. Together with semisimplicity of the local systems that show up, and the fact that the intersection complexes of $\mathbb{V}_{\delta}$ and $\mathbb{W}_{\delta}$ are easily understood along the separating boundary divisors, we manage to detect the local systems that show up on smaller strata. The relative-dimension-two support estimate shows that the only possible strict supports are the whole space, boundary divisors, and closures of codimension 2 strata. The clutching maps are used to understand the support pieces by relating cohomology sheaves to local systems on clutching covers.

\medskip

Finally, we prove that every stable-graph boundary stratum eventually occurs as a support.  For
$m\ge n$, let
\[
f_{m,n}=f_{g,m,n}\colon
\overline{\mathcal M}_{g,m}\longrightarrow\overline{\mathcal M}_{g,n}
\]
be the morphism forgetting the last $m-n$ markings and stabilizing, constructed by Knudsen
\cite[Prop.~2.1 and Thm.~2.4]{KnudsenII}.  The boundary strata of
$\overline{\mathcal M}_{g,n}$ are indexed by stable graphs; we denote by $\mathcal S_\Gamma$ the
stratum associated to a stable graph $\Gamma$ and by $\overline{\mathcal S}_\Gamma$ its closure. For clutching morphisms, see
\cite[Def.~4.5 and Props.~4.14--4.15]{Schmitt2020}; the stack-theoretic normal-crossings boundary is
recalled in \cite[Thm.~5.1]{Schmitt2020}.  Our result is that, for every stable graph $\Gamma$ of
type $(g,n)$, the closed stratum $\overline{\mathcal S}_\Gamma$ occurs as a support for
some $f_{m,n}$; one may take
\[
m=n+3|E(\Gamma)|.
\]

\begin{teoalpha}[Every support occurs]\label{mainmain-thm-strata}
For every stable graph $\Gamma$ of type $(g,n)$, the closure
$\overline{\mathcal S}_\Gamma$ occurs as a strict support in the
decomposition theorem for
\[
f_{m,n}:
\overline{\mathcal M}_{g,m}\longrightarrow
\overline{\mathcal M}_{g,n},
\]
as long as $m\geq n+3|E(\Gamma)|$.
\end{teoalpha}

We now outline the proof of Theorem \ref{mainmain-thm-strata}.
The idea is to use the strategy of de Cataldo and Migliorini
 in their work on the decomposition theorem \cite[Sec.~4.1]{deCataldoMigliorini2005HodgeTheoryAlgebraicMaps},
\cite[Secs.~3.3.2 and~5.4]{dCM2009}, which allows  one to detect a support by understanding certain
intersection forms. The problem reduces to finding and showing that certain cycles have
non-zero intersection; upon finding the candidate cycles, the relevant calculations to show that the cycles have non-zero intersection had already been carried out \cite[Lem.~2.5]{Sharma2019PsiHassett}.

\medskip

The paper is organized as follows.
Section~\ref{sec:generalities} collects the decomposition theorem
for Deligne--Mumford stacks
(Theorem~\ref{thm:stack-decomposition}), the support
estimate, and component-cohomology calculations used subsequently.
Section~\ref{sec:genus-zero} determines the genus-zero
decompositions, i.e. for the morphisms $\overline M_{0,n}\to\overline M_{0,m}$, including their supports and multiplicities
(Theorems~\ref{thm:genus0-explicit-decomposition}
and~\ref{thm:recursion}).
Sections~\ref{sec:universal-curve} and~\ref{sec:hassett}
treat the universal curve and arbitrary one-point forgetful
morphisms of Hassett spaces
(Theorems~\ref{thm:universal-curve-general}
and~\ref{thm:one-point-Hassett-forgetful}).
Section~\ref{sec:level-two} contains the level-two
decomposition
(Theorem~\ref{thm:level-two-comparison-map}).
Lastly, Theorem~\ref{main-thm-strata} proves, using a local
intersection criterion, that every stable-graph stratum closure
eventually occurs as a support
(Theorem~\ref{main-thm-strata}).

\medskip

While preparing this manuscript, we became aware of the work of Zhang \cite{Zhang2026}, who studies the decomposition theorem, from the perspective of perverse sheaves, for forgetful morphisms between moduli spaces of stable pointed curves. While our work focuses on the decomposition theorem at the level of Hodge modules, forgetting the $D$-module structure of a Hodge module gives statements about perverse sheaves, and from this perspective, there are three main points of overlap. 

First, Zhang determines the decomposition for the universal curve $\overline{\mathcal M}_{g,n+1}\to\overline{\mathcal M}_{g,n}$ at the level of constructible $\mathbb Q$-complexes without needing to use chern classes; what we do differently is that we use Chern classes to identify the variation of Hodge structures on the separating-divisor summands, see \Cref{chern-class-induces-map}, and to construct the summand maps in genus zero, see the proof of Lemma~\ref{lem:genus0-universal-curve}. This yields the decomposition at the level of Hodge modules rather than just at the level of perverse sheaves.

Second, in regards to Hassett spaces and our  \Cref{thm:one-point-Hassett-forgetful} on $1$-point forgetful morphisms,  Zhang's  \cite[Thm. 3.2]{Zhang2026} and \cite[Prop. 2.4]{Zhang2026} could be put together to obtain the results at the level of the underlying constructible sheaves appearing in our \Cref{thm:one-point-Hassett-forgetful}. The main difference is that again our decomposition is at the level of Hodge modules. 

Third, Zhang proves \cite[Thm. 1.1]{Zhang2026} that, after sufficiently many markings are forgotten, every stable-graph stratum closure in $\overline{\mathcal M}_{g,n}$ occurs as the support of a direct summand. We obtain an effective result using  different methods.  Zhang's result is proved using Hassett wall-crossing, a spectral-sequence estimate for the fiber over the irreducible one-nodal divisor, and induction.  On the other hand,  our argument instead detects each prescribed stratum directly by a local intersection form: for a graph $\Gamma$, we construct a cycle isomorphic to $(\overline{\mathcal M}_{0,5})^{E(\Gamma)}$ on a normal slice and compute its self-intersection to be $2^{|E(\Gamma)|}$. This gives the explicit bound that $\overline{\mathcal S}_{\Gamma}$ occurs after forgetting $3|E(\Gamma)|$ markings. 

Moreover, in general, our results for the decomposition theorem determine more of the decomposition data: in genus zero we give the  supports, shifts, Tate twists, and recursive multiplicities; for arbitrary one-point Hassett forgetful maps we include the collision supports and their multiplicities; and we also determine the complete level-two decomposition that is not present in Zhang's work.

At the same time, we want to emphasize that Zhang also establishes \cite[Thm. 4.6]{Zhang2026}, an eventual-support statement for targets with general Hassett weight data, which is not covered by our work.

\section{Generalities}\label{sec:generalities}

We use conventions for mixed Hodge modules on DM stacks in \cite{CMZlog_general_type_KSBA}, that is to say, we define them naively via \'etale descent. 

Recently  Tubach \cite{tubach_2024} provided a $6$-functor formalism in the setting of $\infty$-categories that can be applied in the setting we are in; the connection to the conventions we are using here  is explained in \cite[\S 3.7.1]{CMZlog_general_type_KSBA}.
We will use the notation for $\infty$-derived categories of mixed Hodge modules on finite-type complex algebraic stacks  following Tubach \cite{tubach_2024}; cohomology objects are for the
perverse $t$-structure.  One exception for clarity here is that 
functors in the $\infty$-category setting will have the $\infty$ superscript, and the functors without the $\infty$ superscript will denote the functors on homotopy categories.

For instance, for a 
projective representable morphism $f:\mathcal X\to\mathcal Y$ of
finite-type complex Deligne--Mumford stacks, we will denote by  $f^\infty_+:\operatorname{D}^b_{H,c}(\mathcal X)\to \operatorname{D}^b_{H,c}(\mathcal Y)$ the push forward functor at the level of $\infty$-categories, and we denote by $f_+: h\operatorname{D}^b_{H,c}(\mathcal X)\to h\operatorname{D}^b_{H,c}(\mathcal Y)$ the push forward at the level of homotopy categories.  We also recall that 
the functor $\mathcal H^if_+$ defines a push forward  $\mathcal H^if_+:\mathsf {HM}(\mathcal X,w)\to  \mathsf {HM}(\mathcal Y,w+i)$, taking pure Hodge modules of weight $w$ to pure Hodge modules of weight $w+i$; see \cite[\S 3.7.1]{CMZlog_general_type_KSBA}.

\subsection{Punctual weights and pure complexes}

Let $X$ be a complex algebraic variety and let
$K\in D^b\operatorname{MHM}(X)$.  For a closed point
$x\in X$, denote by $i_x:\{x\}\hookrightarrow X$ the inclusion.
Since
\[
\operatorname{MHM}(\mathrm{pt})
\simeq \operatorname{MHS}^{p}_{\mathbb Q},
\]
the cohomology objects of $i_x^*K$ and $i_x^!K$ are polarizable
mixed Hodge structures.  Following
\cite[Def.~C.1]{HennecartNAH}, we say that $K$ has
\emph{punctual weights $\leq w$} if
\[
H^r(i_x^*K)
\quad\text{has weights }\leq w+r
\]
for every closed point $x\in X$ and every $r\in\mathbb Z$.
Similarly, $K$ has \emph{punctual weights $\geq w$} if
\[
H^r(i_x^!K)
\quad\text{has weights }\geq w+r
\]
for every $x$ and $r$.  Thus upper bounds are detected on stalks,
whereas lower bounds are detected on costalks.

There is also an intrinsic definition in terms of the weight
filtrations on the cohomology objects of $K$; i.e. $K$ has
weights $\leq w$, respectively $\geq w$, if
\[
\operatorname{Gr}^W_\ell\mathcal H^j(K)=0
\qquad
\text{for }\ell>w+j,
\quad\text{respectively for }\ell<w+j,
\]
for every $j$.

Tubach gives another description.  Let
$\omega_{\leq a}$ denote the weight-truncation functor constructed in
\cite[Construction~4.3.1]{tubach_2024}.  This functor is perverse
$t$-exact, and its restriction to the perverse heart is the usual
weight filtration.  Consequently, there are canonical identifications
\[
\mathcal{H}^j(\omega_{\leq a}K)
\simeq W_a\mathcal H^j(K),
\]
where the cohomology sheaves are with respect to the $\operatorname{MHM}$ t-structure.
It follows that the morphism appearing in Tubach's definition,
\[
\mathcal{H}^j(\omega_{\leq w+j}K)
\longrightarrow
\mathcal{H}^j(K),
\]
is an isomorphism if and only if
$\mathcal H^j(K)$ has weights $\leq w+j$.  Thus, for bounded
complexes, the following three conditions are equivalent:
\begin{align*}
& H^r(i_x^*K)\text{ has weights }\leq w+r
   &&\text{for every $x$ and $r$},\\
\Longleftrightarrow\quad&
\mathcal H^j(K)\text{ has weights }\leq w+j
   &&\text{for every $j$},\\
\Longleftrightarrow\quad&
\mathcal{H}^j(\omega_{\leq w+j}K)\longrightarrow \mathcal{H}^j(K)
   \text{ is an isomorphism}
   &&\text{for every $j$}.
\end{align*}
The first equivalence is
\cite[Prop.~C.7]{HennecartNAH}, while the second follows from the
preceding identity and
\cite[Def.~4.3.3]{tubach_2024}.  
The corresponding three lower-bound conditions are also equivalent.
Recall that $\mathcal H^r$ denotes cohomology for the standard
$t$-structure on $D^b\operatorname{MHM}(X)$; under the rational
realization functor, it corresponds to perverse cohomology
${}^pH^r$.  Saito's duality functor is an exact contravariant
autoequivalence of $\operatorname{MHM}(X)$, and its derived extension
is compatible with Verdier duality of the underlying rational complexes.  Consequently,
\[
{}^pH^r(\mathbb D_XK)
=
\operatorname{rat} \mathcal H^r(\mathbb D_XK)
\simeq \operatorname{rat}
\mathbb D_X\mathcal H^{-r}(K)=
\mathbb D_X {}^p H^{-r}(K).
\]
We also have,
\[
H^r(i_x^*\mathbb D_XK)
\simeq
H^r(\mathbb D_{\mathrm{pt}}i_x^!K)
\simeq
\mathbb D\,H^{-r}(i_x^!K).
\]

For $M\in\operatorname{MHM}(X)$,
\[
W_a(\mathbb D_XM)
=
\mathbb D_X(M/W_{-a-1}M),
\qquad
\operatorname{Gr}^W_a(\mathbb D_XM)
\simeq
\mathbb D_X\operatorname{Gr}^W_{-a}(M);
\]
see \cite[Prop.~2.6, (2.6.1), p.~242]{Saito1990}.
Consequently,
\[
M\text{ has weights }\leq a
\quad\Longleftrightarrow\quad
\mathbb D_XM\text{ has weights }\geq-a,
\]
and
\[
M\text{ has weights }\geq a
\quad\Longleftrightarrow\quad
\mathbb D_XM\text{ has weights }\leq-a.
\]
In particular, duality sends a pure object of weight $a$ to a pure
object of weight $-a$.

Using the two preceding duality isomorphisms, for every $r$ we obtain
\[
\begin{aligned}
\mathcal H^r(\mathbb D_XK)
   \text{ has weights }\leq -w+r
&\quad\Longleftrightarrow\quad
\mathcal H^{-r}(K)
   \text{ has weights }\geq w-r,\\
H^r(i_x^*\mathbb D_XK)
   \text{ has weights }\leq -w+r
&\quad\Longleftrightarrow\quad
H^{-r}(i_x^!K)
   \text{ has weights }\geq w-r.
\end{aligned}
\]
Replacing $r$ by $-j$ shows that the first line is exactly the
intrinsic condition
\[
\mathcal H^j(K)\text{ has weights }\geq w+j,
\]
whereas the second is exactly the costalk condition
\[
H^j(i_x^!K)\text{ has weights }\geq w+j.
\]
Saito states the resulting stalk--costalk criterion
explicitly in
\cite[Rem.~4.6(1), (4.6.1), p.~328]{Saito1990}.

It follows that $K$ is \emph{punctually pure of weight $w$} if and
only if it is pure of weight $w$ in the sense that
\[
\operatorname{Gr}^W_\ell\mathcal H^j(K)=0
\qquad\text{whenever }\ell\neq w+j,
\]
or equivalently, if $\mathcal H^j(K)$ is a pure Hodge module of
weight $w+j$ for every $j$.  This is Saito's definition
\cite[\S4.5, (4.5.1), p.~324]{Saito1990}.

For example, if $a:\mathbf P^1\to\mathrm{pt}$, then
\[
a_+\mathbb Q_{\mathbf P^1}^H[1]
\simeq
\mathbb Q^H[1]\oplus\mathbb Q^H(-1)[-1].
\]
Its nonzero cohomology objects are
\[
\mathcal H^{-1}\simeq\mathbb Q^H,
\qquad
\mathcal H^1\simeq\mathbb Q^H(-1),
\]
of weights $0=1+(-1)$ and $2=1+1$, respectively.  Hence, the
complex  is pure of weight $1$, even though its two cohomology objects
have different weights.

Finally, a pure complex is formal with respect to the standard
$t$-structure on $D^b\operatorname{MHM}(X)$: if $K$ is pure,
then there is a noncanonical isomorphism
\[
K\simeq\bigoplus_{j\in\mathbb Z}\mathcal H^j(K)[-j].
\]
Indeed, Saito proves the required higher-Ext vanishing in
\cite[(4.5.3), p.~324]{Saito1990} and deduces the above decomposition
in \cite[(4.5.4), p.~324]{Saito1990}.

Note that the conditions defining the weights of a complex $C$ are ultimately conditions on cohomologies $\mathcal{H}^i(C)\in \operatorname{MHM}(X)$. Since, even for DM stacks, the cohomology objects on $ h\operatorname{D}^b_{H,c}(\mathcal X)$ give us an object in $\operatorname{MHM}(\mathcal{X})$, we can still define the weights in the same way as for varieties.

An object $K\in h\operatorname{D}^b_{H,c}(\mathcal X)$ is called \emph{semisimple} if it is isomorphic to a finite direct sum of shifts of simple objects of the heart
$\mathsf{MHM}(\mathcal X)$; see \cite[\S 2.3, paragraph following (2.8)]{AcharKitchen2014}. 

 The following is the form of the decomposition
theorem needed here.

\begin{teo}[Decomposition theorem for DM stacks, {\cite[Cor. 4.3.8]{tubach_2024}}]
\label{thm:stack-decomposition}

Let $f:\mathcal X\to\mathcal Y$ be a projective representable morphism of
finite-type complex Deligne--Mumford stacks.  If
$\mathsf M$  in $h\operatorname{D}^b_{H,c}(\mathcal X)$ is semisimple, pure of weight $w$ (e.g., $\mathsf M$ is in $\mathsf {HM}(\mathcal X,w)$), then
\[
f_+\mathsf M\simeq\bigoplus_i\mathcal H^i(f_+\mathsf M)[-i],
\]
in $h\operatorname{D}^b_{H,c}(\mathcal Y)$, 
and each $\mathcal H^i(f_+\mathsf M)$ is semisimple, pure of weight $w+i$.
Moreover, if  $\mathsf M$ is in $\mathsf {HM}(\mathcal X,w)$, then $\mathcal H^if_+\mathsf M$ is in $\mathsf {HM}(\mathcal Y,w+i)$. 
\end{teo}

\begin{proof}
Deligne--Mumford stacks, under the definition used in \cite{CMZlog_general_type_KSBA}, have affine stabilizers.  Properness gives
$f^\infty_+=f^\infty_*\simeq f^\infty_!$.  Tubach's two weight inequalities make $f^\infty_+\mathsf M$ pure
\cite[Props.~4.2.5, 4.3.6; Cor.~4.3.7]{tubach_2024}; the splitting and
semisimplicity follow from \cite[Cor.~4.3.8]{tubach_2024}.  Applying the homotopy functor gives the statement at the level of homotopy categories.  The assertion about Hodge modules is explained in \cite[\S 3.7.1]{CMZlog_general_type_KSBA}.
\end{proof}

The forgetful morphisms below are projective and representable, and their
sources are smooth, so the theorem applies to their shifted constant Hodge
modules.

We shall repeatedly use the following support estimate
\cite[\S7.3, Thm.~7.3.1]{Ngo2010}. It is stated for schemes but it automatically follows in this setting by pullback to an etale cover.

\begin{lem}[Goresky-McPherson support estimate]\label{lem:support-estimate}
Let $f:\mathcal X\to \mathcal Y$ be projective, with $\mathcal X$ and $\mathcal Y$ smooth integral 
Deligne--Mumford stacks of finite type over $\mathbb C$, and suppose every fiber has dimension at most $r$.  If
$\IC_Z(L)$ is a simple summand of ${}^p\!\mathcal H^a(f_+\Q_X^H[\dim X])$, then
\[
\operatorname{codim}_Y Z\le 2r+\dim Y-\dim X-|a|.
\]
In particular, every support for $f_{g,n,m}$ has codimension at most $n-m$. \qed
\end{lem}

We recall the following characterization of the intersection complexes via support conditions.

\begin{lem}[Support condition for intersection complexes, {\cite[2.1.11]{BBD}}]\label{lem:IC-support-condition}
Let $Y$ be an integral separated Deligne--Mumford stack of dimension $d$, and let $j:U\hookrightarrow Y$ be a dense
smooth open substack. Let $L$ be a local system on $U$. For $0\leq r<d$,
\[
\dim \operatorname{Supp}\mathcal H^{-r}(IC_Y(L))<r.
\]
\end{lem}

If $C$ is a connected projective nodal curve with dual graph $\Gamma_C$, then
normalization gives canonical identifications
\begin{equation}\label{eq:H2-components}
H^2(C,\Q)(1)=\bigoplus_{v\in V(\Gamma_C)}\Q\varepsilon_v,
\end{equation}
where $\varepsilon_v$ is the fundamental class of the component
indexed by $v$. 

\subsection{Constructibility with respect to the natural stratification}

\begin{lem} \label{constructibility-lemma}
Let $f:=f_{g,n+k,n}:\Mbar_{g,n+k}\to \Mbar_{g,n}$ be the morphism forgetting the last $k$ markings. Then, $Rf_* \mathbb{Q}$ is constructible with respect to the graph-type stratification and every irreducible
strict support is the closure of a stratum.
\end{lem}

\begin{proof}
For each $T$, a stable-graph stratum in $\overline{ \mathcal{M}}_{g,n}$, pass
to an \`etale chart and stratify $f^{-1}(T)$ by the source graph strata.  On each
source stratum, the restriction of $f$ is a submersion onto $T$.  Since
$f$ is proper,
\[
f|_{f^{-1}(T)}:f^{-1}(T)\longrightarrow T,
\]
by \cite[Prop. 11.1]{Mather2012}, it is a  stratified-topologically locally trivial morphism. By proper base change and \cite[Example 2.5.13]{Dimca2004}, $Rf_{*}\Q$ is constructible for the stable-graph stratification, and every irreducible
strict support is the closure of a stratum.  
\end{proof}

\section{Genus zero}\label{sec:genus-zero}

Let $f_{n,m}:\overline M_{0,n}\to \overline M_{0,m}$  forget the
last $n-m$ markings.  A stable $m$-labelled tree is a finite tree with legs
labelled by $\{1,\ldots,m\}$ such that every vertex has valence at least
$3$.  Let $\mathcal T_m$ be the set of its isomorphism classes.  For
$\Gamma\in\mathcal T_m$, write $S_\Gamma\subset \overline M_{0,m}$ for the corresponding
locally closed boundary stratum and put $e(\Gamma):=|E(\Gamma)|$.  The
clutching morphism identifies
\[
\overline S_\Gamma\simeq
\prod_{v\in V(\Gamma)}\overline M_{0,\operatorname{val}(v)},
\qquad
\operatorname{codim}_{\overline M_{0,m}}\overline S_\Gamma=e(\Gamma);
\]
see \cite[Def.~6.6.1 and Secs.~6.8.1 and~7.1]{KontsevichManin1994}.  In particular,
$\overline S_\Gamma$ is smooth. 

For $r\ge3$, let
\begin{equation}\label{D:Dr}
\mathscr  D_r:=
\bigl\{\sigma=\{S,S^c\}\mid S\subseteq\{1,\ldots,r\},\
|S|\ge2,\ |S^c|\ge2\bigr\}.
\end{equation}
Thus $\mathscr D_r$ indexes the irreducible boundary divisors of
$\overline M_{0,r}$ (the generic point of such a divisor corresponds to two rational curves joined at a point with the points indexed by $S$ on one component and the points indexed by $S^c$ on the other); write $D_\sigma\subset \overline M_{0,r}$ for the divisor indexed by
$\sigma\in\mathscr D_r$.   The induction rests on the following level-one calculation.

\begin{lem}[The universal rational curve]\label{lem:genus0-universal-curve}
For $r\ge3$,
\begin{equation}\label{eq:genus-zero-level-one}
f_{r+1,r,+}\Q^H_{\overline M_{0,r+1}}[r+1-3]\simeq
\Q^H_{\overline M_{0,r}}[r-2]\oplus\Q^H_{\overline M_{0,r}}(-1)[r-4]
\oplus\bigoplus_{\sigma\in\mathscr D_r}
 i_{\sigma,+}\Q^H_{D_\sigma}(-1)[r-4],
\end{equation}
where $i_\sigma:D_\sigma\hookrightarrow \overline M_{0,r}$ is the inclusion. 
\end{lem}

\begin{proof}
Set $f=f_{r+1,r}$ and $f_{r+1,r,+}\Q^H_{\overline M_{0,r+1}}[r+1-3]$. he full-support terms over $M_{0,r}$ come from $H^0$ and $H^2$ of the
fibers. Then, Lemma \ref{lem:support-estimate} shows that, besides the full supports, there are only possible divisor supports, and these are  in perverse degree zero. 
Shifted adjunction gives
\[
u:\Q^H_{\overline M_{0,r}}[r-2]\longrightarrow f_+f^*\Q^H_{\overline M_{0,r}}[r-2]=f_+\Q^H_{\overline M_{0,r+1}}[r-2].
\]
Let $s_1:\overline M_{0,r}\to \overline M_{0,r+1}$ be the first-marking section and
$S_1=s_1(\overline M_{0,r})$.  The morphism defined by
$\ell:=c_1(\mathcal O_{\overline M_{0,r+1}}(S_1)):\mathbb{Q}^H_{\overline M_{0,r+1}}\to \mathbb{Q}^H_{\overline M_{0,r+1}}(1)[2] $, explicitly, $\ell$ is the composite of restriction to $S_1$ with its Gysin morphism:
\[
\Q^H_{\overline M_{0,r+1}}
\longrightarrow
s_{1,+}\Q^H_{\overline M_{0,r}}
\longrightarrow
\Q^H_{\overline M_{0,r+1}}(1)[2].
\]
If
$\eta:\Q^H_{\overline M_{0,r}}\to
f_+\Q^H_{\overline M_{0,r+1}}$
is the adjunction unit, define
\begin{equation} \label{Main-morphism-construction}
\begin{aligned}
\alpha:\quad
\Q^H_{\overline M_{0,r}}(-1)[r-4]
&\xrightarrow{\eta(-1)[r-4]}
f_+\Q^H_{\overline M_{0,r+1}}(-1)[r-4]\\
&\xrightarrow{\,f_+(\ell(-1)[r-4])\,}
f_+\Q^H_{\overline M_{0,r+1}}[r-2].
\end{aligned}
\end{equation}
by composing, applying $f_+$, and shifting the first Chern class map.

For $\sigma=\{S,S^c\}\in\mathscr D_r$, choose the representative
$S$ so that $1\in S$, and put
\[
\widetilde D_\sigma:=D_{\{S,S^c\cup\{r+1\}\}}\subset f^{-1}(D_\sigma).
\]
Note, this gives one of the two boundary divisors that dominate $D_{\sigma}$. The side we chose, is the one where for the general member, the $r+1$-st marking sits in a different component from the $1$-st marking. The other choice would have led to the general member having both $r+1$-st marking and the $1$-st marking to be on the same irreducible component.
The class $c_1(\mathcal O_{\overline M_{0,r+1}}(\widetilde D_\sigma))$ gives
\[
\gamma_\sigma:\Q^H_{\overline M_{0,r}}[r-4]\longrightarrow f_+\Q^H_{\overline M_{0,r+1}}[r-2](1).
\]
This line bundle is trivial over $f^{-1}(\overline M_{0,r}\setminus D_\sigma)$, so
$\gamma_\sigma$ restricts to zero there.  For
$j_\sigma:\overline M_{0,r}\setminus D_\sigma\hookrightarrow \overline M_{0,r}$, the localization triangle
\[
j_{\sigma,!}\Q^H_{\overline M_{0,r}\setminus D_\sigma}[r-4]\longrightarrow
\Q^H_{\overline M_{0,r}}[r-4]\longrightarrow
i_{\sigma,+}\Q^H_{D_\sigma}[r-4]\xrightarrow{+1}
\]
therefore factors $\gamma_\sigma$ through the middle-to-right map.  After a
Tate twist this yields
\[
\beta_\sigma:i_{\sigma,+}\Q^H_{D_\sigma}(-1)[r-4]\longrightarrow f_+\Q^H_{\overline M_{0,r+1}}[r-2].
\]
All these arrows are morphisms in $\Db\operatorname{MHM}(\overline M_{0,r})$.  We have thus constructed
\[
\Phi:=u\oplus\alpha\oplus\bigoplus_{\sigma\in\mathscr D_r}\beta_\sigma
\]
from the right side of \eqref{eq:genus-zero-level-one} to $f_+\Q^H_{\overline M_{0,r+1}}[r-2]$.

To better understand our construction, we take a moment to describe what these morphisms do fiberwise. Choose a point $x=[(C,p_1,\cdots ,p_r)]$. The map $u|_x:\mathbb{Q}_x[r-2]\to H^{*+r-2}(C,\mathbb{Q})$ sends $1$ to the class \underline{1}$_{C}\in H^0(C,\mathbb{Q}).$ Also, $\alpha_x(1)=\ell|_{C}=c_1(\mathcal O_{\overline M_{0,r+1}}(S_1)|_C)=c_1(\mathcal O_{C}(p))$, where $p=C_1\cap S_1$. Lastly, fix a $\sigma \in \mathscr{D}_r$. For a point $x\not\in D_{\sigma},$ the map $\beta_{\sigma}|_x=0$. If a fiber has dual tree $T$, normalization identifies its $H^2$ cohomology with $\bigoplus_{v\in V(T)}\Q(-1)\varepsilon_v$ (see \Cref{eq:H2-components}). Orient $T$ away from the component $v_0$ containing the first
marking. Let $s,t$ be the source and target maps under this orientation. For $x\in D_{\sigma}$, we obtain $\beta_{\sigma}|_x(1)=c_1(\mathcal O_{\overline M_{0,r+1}}(\widetilde D_\sigma)|_C)=\pm(\varepsilon_{s(e)}-\varepsilon_{t(e)})$ where the positive coefficient corresponds to the component not contained in closure of $\widetilde{D}_{\sigma}$. 

To see that $\Phi$ is an isomorphism, one checks it on
stalks: Choose a point $x$. Taking cohomologies, we see that the only non-trivial check is that this is an isomorphism on the $H^2$ of the fibers.   As discussed above, the section
class and the vertical divisor classes are, up to signs,
\[
\varepsilon_{v_0},\qquad
\varepsilon_{s(e)}-\varepsilon_{t(e)}\quad(e\in E(T)).
\]  These vectors form a basis.  By proper base change, we are done.
\end{proof}

\begin{rem}\label{rem:genus-zero-stratum-IC}
For every $\Gamma\in\mathcal T_m$, the closure $\overline S_\Gamma$ is
smooth of dimension $m-3-e(\Gamma)$.  Hence,
\begin{equation}\label{E:IC=QQg0}
\IC_{\overline S_\Gamma}(\Q^H)
=i_{\Gamma,+}\Q^H_{\overline S_\Gamma}[m-3-e(\Gamma)],
\end{equation}
where $i_\Gamma:\overline S_\Gamma\hookrightarrow \overline M_{0,m}$ is the closed
immersion. 
\end{rem}

With $m\le n$ fixed, then for $\sigma=\{S,S^c\}\in\mathscr D_n$ (see \eqref{D:Dr}), choose
the unique representative $S$ (i.e., after interchanging $S$ and $S^c$ if necessary) for which, if we define 
\[\label{R_n_m-defining-property}
A=S\cap\{1,\ldots,m\},\qquad
T=S\cap\{m+1,\ldots,n\},
\]
then 
either $|A|\le1$, or $2\le|A|\le m-2$ and $1\in A$.  Denote this set of representatives by 
\begin{equation}\label{E:Rnm-def}
\mathscr R_{n,m}.
\end{equation}
 The motivation for defining this indexing set is that it is precisely the choice of representatives that is needed in order to describe how the morphism $f_{n,m}|_{D_{\sigma}}$ factors; see proof of Theorem~\ref{eq:genus-zero-decomposition}, more precisely the part between  \Cref{eq:genus-zero-induction} and \Cref{eq:genus-zero-even-Tate}. In particular, this set $\mathscr R_{n,m}$ indexes  the irreducible boundary divisors of $\overline{M}_{0,n}$; the irreducible components indexed by $S$ such that $|A|\le 1$ are exactly the components that dominat $\overline M_{0,m}$ (see the proof of \Cref{thm:genus0-explicit-decomposition}). 

\begin{teo}[Explicit decomposition in genus zero]
\label{thm:genus0-explicit-decomposition}
For $n\ge m\ge3$ there are unique integers $p_{n,m,\Gamma,i}\ge0$ such
that (see also \eqref{E:IC=QQg0})
\begin{equation}\label{eq:genus-zero-decomposition}
f_{n,m,+}\Q^H_{\overline M_{0,n}}[n-3]\simeq
\bigoplus_{\Gamma\in\mathcal T_m}\bigoplus_{i\ge0}
\IC_{\overline S_\Gamma}(\Q^H)(-i)^{\oplus p_{n,m,\Gamma,i}}
[n-m+e(\Gamma)-2i].
\end{equation}
Moreover, $\overline S_\Gamma$ occurs if and only if
$e(\Gamma)\le n-m$.
\end{teo}

\begin{proof}
We prove the decomposition and the support assertion simultaneously, for
all pairs $(n,m)$, by induction on $n-m$.  If $n=m$, the map is the identity,
so only the one-vertex tree occurs.  Assume the assertions are known for at most
$n-m$ forgotten markings. 
Now decompose $f_{n+1,m}=f_{n,m}\circ f_{n+1,n}$.  
 Applying $f_{n,m,+}$ to
\eqref{eq:genus-zero-level-one} gives
\begin{equation}\label{eq:genus-zero-induction}
f_{n+1,m,+}\Q^H_{\overline M_{0,n+1}}[n-2]\simeq f_{n,m,+}\Q^H_{\overline M_{0,n}}[n-3][1]\oplus f_{n,m,+}\Q^H_{\overline M_{0,n}}[n-3](-1)[-1]
\oplus\bigoplus_{\sigma\in\mathcal D_n}
(f_{n,m}|_{D_\sigma})_+\Q_{D_\sigma}^H(-1)[n-4].
\end{equation}

Now we just need to describe $f_{n,m}$ restricted to $D_\sigma$.   We want to further decompose this map $f_{n,m}|_{D_\sigma}$ by forgetting first the points on one component, and then the points on the other component.  This description will depend how the last $n-m$ points we are forgetting are distributed among the two components.

To be careful about this, we can do this  by first forgetting just the sub-collection of points that lie  the points whose index lies in $S$, and then forgetting the remaining points, which lie in $S^c$.
To index things, given $\sigma=\{S,S^c\}\in\mathcal D_n$, 
 choose its
representative $S\in\mathscr R_{n,m}$, and put
\[
A=S\cap\{1,\ldots,m\},\qquad
T=S\cap\{m+1,\ldots,n\},\qquad a=|A|,\qquad q=|T|.
\]
In other words, generically, we will first be forgetting  the $q$ points indexed by $T$,  leaving $a$ points on the first component (which must be collapsed if $a=0,1$); then we will forget the rest of the points.  

This process leads to two decompositions of the map (depending on how the points are distributed). 
More precisely, under the clutching isomorphism, $f_{n,m}|_{D_\sigma}$ is respectively
\begin{align*}
\overline M_{0,q+1+a}\times \overline M_{0,n-q+1-a}&\xrightarrow{\mathrm{pr}_2}\overline M_{0,n-q+1-a}
\xrightarrow{f_{n-q+1-a,m}}\overline M_{0,m} &&(a=0,1),\\
\overline M_{0,a+q+1}\times \overline M_{0,n-a-q+1}&\xrightarrow{
f_{a+q+1,a+1}\times f_{n-a-q+1,m-a+1}}
\overline M_{0,a+1}\times \overline M_{0,m-a+1}\xrightarrow{\iota_A}\overline M_{0,m} &&(2\le a\le m-2).
\end{align*}

Now, we are essentially done, using Kunneth and proper base change.   More carefully, 
for $k\ge3$, put $b_{k,2j}:=\dim_\Q H^{2j}(\overline M_{0,k},\Q)$.  The cohomology of
$\overline M_{0,k}$ is even Tate \cite[Thm.~1]{Keel1992}, and therefore
\begin{equation}\label{eq:genus-zero-even-Tate}
R\Gamma(\overline M_{0,k},\Q^H)[k-3]
\simeq\bigoplus_{j\ge0}
\Q^H_{\mathrm{pt}}(-j)^{\oplus b_{k,2j}}[k-3-2j].
\end{equation}
Set
\[
\mathsf J_\sigma:=(f_{n,m}|_{D_\sigma})_+\Q^H_{D_\sigma}(-1)[n-4].
\]
In the first two cases above, $D_\sigma$ dominates $\overline M_{0,m}$, and K\"unneth, proper base change,  and
\eqref{eq:genus-zero-even-Tate} give, respectively,
\begin{align*}
\mathsf J_\sigma&\simeq
\bigoplus_{j\ge0}f_{n-q+1,m,+}\Q^H_{\overline M_{0,n-q+1}}[n-q+1-3](-j-1)^{\oplus b_{q+1,2j}}
[q-2-2j] &&(a=0),\\
\mathsf J_\sigma&\simeq
\bigoplus_{j\ge0}f_{n-q,m,+}\Q^H_{\overline M_{0,n-q}}[n-q-3](-j-1)^{\oplus b_{q+2,2j}}
[q-1-2j] &&(a=1).
\end{align*}
By induction, now we are done with the first case.

Let us now consider the second case, so suppose now that $2\le a\le m-2$.  The factorization above and the
compatibility of external products with proper direct image give
\[
\mathsf J_\sigma\simeq
\iota_{A,+}\!\left(
\bigl(f_{a+q+1,a+1,+}\Q^H_{\overline M_{0,a+q+1}}[a+q-2]\boxtimes
f_{n-a+q+1,m-a+1,+}\Q^H_{\overline M_{0,n-a+q+1}}[n-a+q-2]\bigr)(-1)
\right).
\]
By the induction hypothesis, the summands of the first and second factor, say indexed by
$(\Gamma_1,i_1)$ with $\Gamma_1\in\mathcal T_{a+1}$ and by $(\Gamma_2,i_2)$ with
$\Gamma_2\in\mathcal T_{m-a+1}$, have the form
\[
\IC_{\overline S_{\Gamma_1}}(\Q^H)(-i_1)
[q+e(\Gamma_1)-2i_1], \textrm{ and } \IC_{\overline S_{\Gamma_2}}(\Q^H)(-i_2)
[n-m-q+e(\Gamma_2)-2i_2],
\]
respectively.
Using
\[
\IC_{\overline S_{\Gamma_1}}(\Q^H)\boxtimes
\IC_{\overline S_{\Gamma_2}}(\Q^H)
\simeq
\IC_{\overline S_{\Gamma_1}\times\overline S_{\Gamma_2}}(\Q^H),
\]
we obtain terms of the fom
\[
\IC_{\overline S_{\Gamma_1}\times\overline S_{\Gamma_2}}(\Q^H)
\bigl(-(i_1+i_2+1)\bigr)
[n-m+e(\Gamma_1)+e(\Gamma_2)-2(i_1+i_2)].
\]
Note, $e(\Gamma)=e(\Gamma_1)+e(\Gamma_2)+1$.  Setting
$i=i_1+i_2+1$, the shift becomes $n-m+e(\Gamma_1)+e(\Gamma_2)-2(i_1+i_2)
=n+1-m+e(\Gamma)-2i$. Thus the third case also has the form in \eqref{eq:genus-zero-decomposition}.

Lemma~\ref{lem:support-estimate} gives the necessity of
$e(\Gamma)\le n-m$.  For the
converse at the induction step, let $e(\Gamma)\le n+1-m$.  If
$e(\Gamma)=0$, the full-support summand occurs.  Otherwise choose an edge and
cut it into $\Gamma_A$ and $\Gamma_{A^c}$.  Since
\[
e(\Gamma_A)+e(\Gamma_{A^c})=e(\Gamma)-1\le n-m,
\]
we may choose $q$ with
\[
e(\Gamma_A)\le q\le n-m-e(\Gamma_{A^c}).
\]
By induction the two factors occur for the two maps in the third line above;
their external product, followed by $\iota_A$, has support
$\overline S_\Gamma$.  Hence, we are done.
\end{proof}

Denote by $\bullet_m$ the one-vertex $m$-labelled tree.
We now give the promised numerical recursion.
\begin{dfn}[Multiplicity polynomial]\label{multiplicity_polynomial} 
Regarding the morphism $f_{0,n,m}\colon \overline M_{0,n}\longrightarrow \overline M_{0,m}$, 
and using the integers $p_{n,m,\Gamma,i}$ defined in \Cref{thm:genus0-explicit-decomposition} counting the number of summands of $$\IC_{\overline S_\Gamma}(\Q^H)(-i)
[n-m+e(\Gamma)-2i]$$ appearing in the decomposition theorem for $f_{0,n,m,+}\mathbb{Q}^H_{\overline{ M}_{0,n}}[\dim \overline{M}_{0,n}]$,  define the \emph{multiplicity polynomial}, which is a Laurent polynomial, as 
\begin{equation}\label{eq:multiplicity-polynomial}
\displaystyle \mathsf P_{n,m,\Gamma}(t):= \sum_{k=-\infty}^\infty \left(\sum_{n-m+e(\Gamma)-2i=k}p_{n,m,\Gamma,i}
 \right)t^k= 
\sum_{i\ge0}p_{n,m,\Gamma,i}
t^{n-m+e(\Gamma)-2i}.
\end{equation}
\end{dfn}

\begin{rem}
Note, one could define a more naive generating function $q_{n,m,\Gamma}(t):=\sum_{j\ge 0}p_{n,m,\Gamma,j}t^j$. Then by a change of coordinates, $$\mathsf P_{n,m,\Gamma}(t)=t^{n-m+e(\Gamma)}q_{n,m,\Gamma}(t^{-2}).$$ The reason we prefer $\mathsf P_{n,m,\Gamma}(t)$  is that this way the coefficient of $t^k$ determines the rank of the push forward in perverse degree $k$.    
\end{rem}

\begin{dfn}[Edge partiton]\label{D:EdgePart}
Given $A\subseteq \{1,\ldots,m\}$ so that $2\le |A|\le m-2$, call $A$ an edge-partition of $\Gamma$ if there exists an edge $e$ so that upon cutting it into two disjoint half-edges, the legs of $A$ and those of $\{1,\cdots, m\}\setminus A$ live in different components. Denote the two
resulting labelled trees by $\Gamma_A,\Gamma_{A^c}$ respectively.
\end{dfn}

\begin{teo}[Multiplicity recursion]\label{thm:recursion}
The Laurent polynomials \eqref{eq:multiplicity-polynomial} are determined recursively by
\[
\mathsf P_{m,m,\Gamma}(t)=
\begin{cases}1,&\Gamma=\bullet_m,\\0,&\Gamma\ne\bullet_m,
\end{cases}
\]
and
\begin{equation}\label{eq:tree-recursion}
\mathsf P_{n+1,m,\Gamma}(t)=
(t+t^{-1})\mathsf P_{n,m,\Gamma}(t)
+\sum_{S\in\mathscr R_{n,m}}\eta_{S,\Gamma}(t),
\end{equation}
where  the sum is over the set $\mathscr R_{n,m}$ from \eqref{E:Rnm-def}  indexing the irreducible boundary components of $\overline M_{0,n}$, and if  $A=S\cap\{1,\ldots,m\}$, $T=S\cap\{m+1,\ldots,n\}$,
$a=|A|$, and $q=|T|$, then 

\[
\eta_{S,\Gamma}(t):=
\begin{cases}
\mathsf P_{q+1+a,3,\bullet_3}(t)
\mathsf P_{n-q+1-a,m,\Gamma}(t),&|A|\le 1\\
\mathsf P_{q+1+a,1+a,\Gamma_A}(t)
\mathsf P_{n-q+1-a,m+1-a,\Gamma_{A^c}}(t),
&2\le |A|\le m-2\text{ and $A$ is an edge-partition of $\Gamma$ (Def.\ref{D:EdgePart})},\\
0,&\text{otherwise}.
\end{cases}
\]
\end{teo}

\begin{proof}
The case $n=m$ is obvious.

For the recursion: for each
$\Gamma$, we look at Equation \eqref{eq:genus-zero-induction} and we keep track of the multiplicities of summands with strict support
$\overline S_\Gamma$.  The first two terms
contribute
\[
t\mathsf P_{n,m,\Gamma}(t)+t^{-1}\mathsf P_{n,m,\Gamma}(t).
\]
Fix $S\in\mathscr R_{n,m}$, put $\sigma(S)=\{S,S^c\}$, and retain the
notation $A,T,a,q$ from the proof of
Theorem~\ref{thm:genus0-explicit-decomposition}.  If $a=0$, K\"unneth gives
\[
(f_{n,m}|_{D_{\sigma(S)}})_+\Q_{D_{\sigma(S)}}^H(-1)[n-4]
\simeq
f_{n-q+1,m,+}\Q^H_{\overline M_{0,n-q+1}}[n-q+1-3]\otimes R\Gamma(\overline M_{0,q+1},\Q^H)[q-2](-1).
\]
Hence, the contribution with support
$\overline S_\Gamma$ is
\[
\mathsf P_{q+1,3,\bullet_3}(t)
\mathsf P_{n-q+1,m,\Gamma}(t).
\]
For $a=1$, the same argument, using
\[
(f_{n,m}|_{D_{\sigma(S)}})_+\Q_{D_{\sigma(S)}}^H(-1)[n-4]
\simeq
f_{n-q,m,+}\Q^H_{\overline M_{0,n-q}}[n-q-3]\otimes R\Gamma(\overline M_{0,q+2},\Q^H)[q-1](-1),
\]
gives
\[
\mathsf P_{q+2,3,\bullet_3}(t)
\mathsf P_{n-q,m,\Gamma}(t).
\]

Suppose finally that $2\le a\le m-2$.  K\"unneth for Hodge modules and the
factorization of $f_{n,m}|_{D_{\sigma(S)}}$ give
\footnotesize
\begin{equation}\label{temp-eqn-contribution}
(f_{n,m}|_{D_{\sigma(S)}})_+\Q_{D_{\sigma(S)}}^H(-1)[n-4]
\simeq
(\iota_A)_+\bigl(
f_{a+q+1,a+1,+}\Q^H_{\overline M_{0,a+q+1}}[a+q-2]\boxtimes
f_{n-a+q+1,m-a+1,+}\Q^H_{\overline M_{0,n-a+q+1}}[n-a+q-2]\bigr)(-1).
\end{equation}
\normalsize

For stable labelled trees $\Gamma_1$ and $\Gamma_2$ on the two factors,
let $\Gamma_1\star_A\Gamma_2$ be the $m$-labelled tree obtained by joining
their last legs.  The morphism $\iota_A$ identifies $\overline S_{\Gamma_1}\times\overline S_{\Gamma_2}$ with $\overline S_{\Gamma_1\star_A\Gamma_2}$.
By K\"unneth, the product of the two relevant Laurent polynomials is the contribution of \Cref{temp-eqn-contribution} to \Cref{eq:tree-recursion}.  A pair $(\Gamma_1,\Gamma_2)$ with
$\Gamma_1\star_A\Gamma_2\simeq\Gamma$ exists if and only if $A$ is an
edge-partition of $\Gamma$; in that case cutting the joining edge gives the
unique pair $(\Gamma_A,\Gamma_{A^c})$.  The contribution to $\mathsf{P}_{n+1,m,\Gamma}(t)$ is therefore
\[
\begin{cases}
\mathsf P_{a+q+1,a+1,\Gamma_A}(t)
\mathsf P_{n-a-q+1,m-a+1,\Gamma_{A^c}}(t),
&\text{if $A$ is an edge-partition of $\Gamma$},\\
0,&\text{otherwise}.
\end{cases}
\]
Summing over $S\in\mathscr R_{n,m}$ proves \eqref{eq:tree-recursion}.
\end{proof}

\section{The universal curve}\label{sec:universal-curve}

Assume $2g-2+n>0$, set $d:=3g-3+n,$ and let $f:\Mbar_{g,n+1}\to \Mbar_{g,n}$ be the universal stable curve.  Over
$\mathcal M_{g,n}$ set
\[
\mathbb V:=R^1(f|_{f^{-1}(\mathcal M_{g,n})})_*\Q.
\]
\begin{dfn}\label{dfn:separating-boundary-index}
Let
\begin{equation}\label{eq:separating-index}
\mathscr I^{\mathrm{sep}}_{g,n}:=
\left\{(h,S)\ \middle|\
\begin{array}{c}
0\le h\le g,\ S\subseteq\{1,\ldots,n\},\\
2h-1+|S|>0,\quad2(g-h)-1+|S^c|>0
\end{array}\right\}\big/((h,S)\sim(g-h,S^c)).
\end{equation}
Write $\Delta_{h,S}$ for the corresponding separating divisor.
\end{dfn}
On the one-edge stratum of $\Delta_{h,S}$, set
\begin{equation}\label{sign-local-system-and-else}
\mathbb L_{h,S}:=
\begin{cases}
\mathbb L_{\mathrm{sgn}},&n=0\text{ and }h=g/2,\\
\Q_{\Delta_{h,S}^{\circ}},&\text{otherwise},
\end{cases}
\end{equation}
where $\mathbb L_{\mathrm{sgn}}$ is the sign local system for the
involution exchanging the two components; it is a pure variation of weight zero
and type $(0,0)$.

\begin{teo}[Universal-curve decomposition]
\label{thm:universal-curve-general}
There is a noncanonical isomorphism in $\Db\operatorname{MHM}(\Mbar_{g,n})$ 
\begin{equation}\label{eq:universal-decomposition}
\begin{aligned}
f_+\Q^H_{\Mbar_{g,n+1}}[d+1]\simeq{}&
\Q_{\Mbar_{g,n}}^H[d+1]\oplus\IC_{\Mbar_{g,n}}(\mathbb V)
\oplus\Q_{\Mbar_{g,n}}^H(-1)[d-1]\\
&\oplus\bigoplus_{(h,S)\in\mathscr I^{\mathrm{sep}}_{g,n}}
\IC_{\Delta_{h,S}}(\mathbb L_{h,S})(-1).
\end{aligned}
\end{equation}
\end{teo}

\begin{proof}

\textit{Part 1:} The full support terms.

The support estimate Lemma \ref{lem:support-estimate} permits only
perverse degrees $-1,0,1$; further, the terms in perverse degrees $\pm 1$ have full support, and every
proper support (which is forced to appear in perverse degree $0$) is a divisor.  Over $\mathcal M_{g,n}$ the three relevant variations of Hodge structures are
\[
R^0f_*\Q_{\Mbar_{g,n+1}}|_{\mathcal{M}_{g,n}}=\Q_{\mathcal{M}_{g,n}},\qquad R^1f_*\Q_{\Mbar_{g,n+1}}|_{\mathcal{M}_{g,n}}=\mathbb V,
\qquad R^2f_*\Q_{\Mbar_{g,n+1}}|_{\mathcal{M}_{g,n}}=\Q_{\mathcal{M}_{g,n}}(-1),
\]
of weights $0,1,2$, respectively.  Their intermediate extensions, shifted appropriately, are the
first three terms of \eqref{eq:universal-decomposition}; As a sanity check, note that each shifted Hodge-module summand, seen as a complex, has the correct weight $d+1$.

We now realize the top full-support term by a morphism built using the chern class of a divisor.  If $n>0$, let
$s_1:\Mbar_{g,n}\to\Mbar_{g,n+1}$ be the first-marking section and use
$c_1(\mathcal O(s_1(\Mbar_{g,n})))$; if $n=0$, use
$(2g-2)^{-1}c_1(\omega_f)$. The adjunction unit followed by cup product, then shifted and
twisted appropriately (see Equation \ref{Main-morphism-construction}), gives
\begin{equation}\label{eq:universal-top-class-map}
\alpha_{\mathrm{top}}:\Q_{\Mbar_{g,n}}^H(-1)[d-1]\longrightarrow f_+\Q^H_{\Mbar_{g,n+1}}[d+1].
\end{equation}
By restricting to $\mathcal M_{g,n}$,it is easy to see that this is an isomorphism onto the full support top summand.  Thus \eqref{eq:universal-top-class-map} is a summand.

\textit{Part 2:} The divisorial supported terms.

If $x$ is general in a boundary divisor $D=\Delta_{h,S}$, proper base change and the
support condition for intermediate extensions (see Lemma \ref{lem:IC-support-condition}) show that the total rank of the coefficient systems with strict support $D$ is
\begin{equation}\label{eq:divisor-rank}
\dim H^2(f^{-1}(x),\Q)-1.
\end{equation}
By \eqref{eq:H2-components}, this is zero on the nonseparating divisor and
one on every separating divisor.

It remains to construct and identify this rank-one system. 

For intuition's sake, we note, $ H^2(f^{-1}(x),\Q)$ naturally contains as generators the components of the fibers, and the local system with support on $D$ that will show up is the monodromy representation for these components. In the general case, the marking precludes non-trivial monodromy, but in the case $n=0$ and $h=g/2$ the components can be exchanged, giving the sign representation.

 On the clutching cover
\[
\xi_{h,S}^{\circ}:T_{h,S}:=
\mathcal M_{h,S\cup\{\star\}}
\times\mathcal M_{g-h,S^c\cup\{\star\}}
\longrightarrow\Delta_{h,S}^{\circ},
\]
let $\pi_\pm:\mathcal C_\pm\to T_{h,S}$ denote the two component families,
$s_\pm$ be their gluing sections, and also let 
$\pi:\mathcal C':=\mathcal C_+\cup_{s_+=s_-}\mathcal C_-\to T_{h,S}$
the glued family.  Let
\[
\nu:\mathcal C_+\amalg\mathcal C_-\longrightarrow\mathcal C'
\]
be the relative normalization map which exists in this case.  The relative normalization sequence gives
an isomorphism
\[
\nu^*:R^2\pi_*\Q_{\mathcal C'}(1)\xrightarrow{\sim}
R^2(\pi_+)_*\Q_{\mathcal C_+}(1)\oplus R^2(\pi_-)_*\Q_{\mathcal C_-}(1).
\]
For $\sigma\in\{+,-\}$, relative trace is an isomorphism
\[
\operatorname{tr}_{\pi_\sigma}:
R^2(\pi_\sigma)_*\Q(1)\xrightarrow{\sim}\Q_{T_{h,S}}.
\]
Writing $\jmath_\sigma$ for the inclusion of the corresponding direct
summand, define the normalized component class by
\[
\varepsilon_\sigma:\Q_{T_{h,S}}
\xrightarrow{\operatorname{tr}_{\pi_\sigma}^{-1}}
R^2(\pi_\sigma)_*\Q_{\mathcal C_{\sigma}}(1)
\xrightarrow{\jmath_\sigma}
R^2(\pi_+)_*\Q_{\mathcal C_+}(1)\oplus R^2(\pi_-)_*\Q_{\mathcal C_-}(1)
\xrightarrow{(\nu^*)^{-1}}R^2\pi_*\Q_{\mathcal C'}(1),
\]
and use the same notation for the image of $1$.  Consequently
\[
R^2\pi_*\Q_{\mathcal C'}(1)=\Q_{T_{h,S}}\varepsilon_+\oplus\Q_{T_{h,S}}\varepsilon_-
\]
as a constant pure variation of weight zero and type $(0,0)$.  In
particular,
$\mathbb E^-:=\Q_{T_{h,S}}(\varepsilon_+-\varepsilon_-)$ is a pure weight-zero
subvariation of type $(0,0)$.

Put $N_\pm=s_\pm^*\mathcal O_{\mathcal C_\pm}(s_\pm)$ and
\[
\mathscr L_+:=\mathcal O_{\mathcal C_+}(s_+),\qquad
\mathscr L_-:=\mathcal O_{\mathcal C_-}(-s_-)
\otimes\pi_-^*(N_+\otimes N_-).
\]
Their restrictions to the gluing sections are both $N_+$, so they glue to a
line bundle $\mathscr L$ on $\mathcal C'$.  Fiberwise, over $x=[(C,p_1,\cdots,p_n)]$. Choose an orientation for the edge and let  $s,t$ be the source and target functions. We have
$c_1(\mathscr L)|_C=\varepsilon_+|_C-\varepsilon_-|_C= \pm (\varepsilon_{s(e)}-\varepsilon_{t(e)})$.  Since the Chern class of
an algebraic line bundle has type $(1,1)$, the following are morphisms in the derived category of
mixed Hodge modules:
\begin{equation}\label{chern-class-induces-map}
\Q^H_{T_{h,S}}
\xrightarrow{\eta_\pi}\pi_+\Q^H_{\mathcal C'}
\xrightarrow{\ \cup c_1(\mathscr L)\ }
\pi_+\Q^H_{\mathcal C'}(1)[2].
\end{equation}
Similarly to the proof in Lemma \ref{lem:genus0-universal-curve}, after shifting and twisting, \eqref{chern-class-induces-map} induces on the clutching cover a morphism so that fiberwise over $x$, so that in cohomological degree $(-d+1)$ it sends $1$ to $\varepsilon_+-\varepsilon_-$.  In the symmetric case, equip
$\mathbb E^-$ with the sign linearization and average this morphism over the
factor-exchange involution; its map on $R^2$ is unchanged.  It therefore
descends to a nonzero morphism
\[
\overline\gamma^-_{h,S}:\mathbb L_{h,S}(-1)[d-1]
\longrightarrow f_+\Q^H_{\Mbar_{g,n+1}}[d+1]|_{\Delta_{h,S}^{\circ}}.
\]

In fact, by \cite[Rem. 1.17]{EllSaito1989} and proper base change (see proof of Lemma \ref{lem:genus0-universal-curve}), one obtains, 
\[
\overline\gamma^-_{h,S}:\mathbb L_{h,S}(-1)[d-1]
\longrightarrow i_{h,S}^! (f_+\Q^H_{\Mbar_{g,n+1}}[d+1])\to  (f_+\Q^H_{\Mbar_{g,n+1}}[d+1])|_{\Delta_{h,S}^{\circ}},
\]
where $i_{h,S}:{\Delta_{h,S}^{\circ}}\hookrightarrow \Mbar_{g,n}$. Temporarily let $X_{\Delta_{h,S}^{\circ}}$ to be the union of $\mathcal{M}_{g,n}$ and $\Delta_{h,S}^{\circ}$, and let $\tilde{i}_{h,S}:{\Delta_{h,S}^{\circ}}\hookrightarrow X_{\Delta_{h,S}^{\circ}}$ be the induced morphism. It is an open substack of $\Mbar_{g,n}$. We have,

\begin{equation}\label{gamma-map-for-divisor-terms}
\overline\gamma_{h,S}:\tilde{i}_{h,S,*}\mathbb L_{h,S}(-1)[d-1]
\longrightarrow f_+\Q^H_{\Mbar_{g,n+1}}[d+1]|_{{X_{\Delta_{h,S}^{\circ}}}}.
\end{equation}

Pick an arbitrary point $x\in \Delta_{h,S}^{\circ}$. Restricting to this point and taking $H^{2-(d+1)}$, knowing that only the term above and the top-summand  given by $\alpha_{top}$ contribute to $H^2$, it is easy to see that after taking $^p\mathcal{H}^0(-)$ in \eqref{gamma-map-for-divisor-terms} we get a (split) inclusion; we argue this below.

If the morphism $^p\mathcal{H}^0( \overline\gamma_{h,S})$ was zero, it would mean that $\overline\gamma_{h,S}$ can be seen as a morphism 
\[\gamma: \tilde{i}_{h,S,*}\mathbb L_{h,S}(-1)[d-1]
\longrightarrow \Q_{\Mbar_{g,n}}^H[d+1]\oplus\Q_{\Mbar_{g,n}}^H(-1)[d-1],\]
but because there are no negative Ext groups between Hodge modules, we obtain  that
\[\overline\gamma_{h,S}:\tilde{i}_{h,S,*}\mathbb L_{h,S}(-1)[d-1]
\longrightarrow \Q_{\Mbar_{g,n}}^H[d+1].\]
However, this would force that after taking stalks at $x$ and taking $H^{2-(d+1)}$, the morphism would be zero which is not true. Hence, we have proved $^p\mathcal{H}^0( \overline\gamma_{h,S})\neq 0.$

Choosing a decomposition-theorem splitting therefore gives a split monomorphism
\begin{equation}\label{eq:universal-global-boundary-map}
\beta_\delta:
\IC_{\Delta_\delta}(\mathbb L_\delta)(-1)\longrightarrow f_+\Q^H_{\Mbar_{g,n+1}}[d+1].
\end{equation}

Only this chosen split inclusion is used below; it need not restrict to the
particular Chern-class morphism in \eqref{chern-class-induces-map}.

\textit{PART 3:} Concluding that \eqref{eq:universal-decomposition} holds. 

We now form the map from the guessed decomposition  \eqref{eq:universal-decomposition} to $f_+\Q^H_{\Mbar_{g,n+1}}[d+1]$.  Denote the shifted adjunction by
$u:\Q_{\Mbar_{g,n}}^H[d+1]\to f_+\Q^H_{\Mbar_{g,n+1}}[d+1]$. Compose it with a projection to the
full-support $R^0$-term. Restrict to $\mathcal M_{g,n}$. There it is easy to check that the morphism is non-zero. Hence, this realizes the composition of $u$ with a projection as an isomorphism. Hence, $u$ is a summand.

For the $R^1$-summand $\mathbb{V}$, choose a split inclusion
$\alpha_{\mathrm{mid}}:\IC_{\Mbar_{g,n}}(\mathbb V)\to f_+\Q^H_{\Mbar_{g,n+1}}[d+1]$. If $G$ denotes the right-hand side of
\eqref{eq:universal-decomposition}, the maps just constructed can be assembled into
\[
\Phi:=u\oplus\alpha_{\mathrm{mid}}\oplus\alpha_{\mathrm{top}}
\oplus\bigoplus_\delta\beta_\delta:G\longrightarrow f_+\Q^H_{\Mbar_{g,n+1}}[d+1].
\]
Choose a decomposition-theorem splitting for $f_+\Q^H_{\Mbar_{g,n+1}}[d+1]$.  Order
the summands of $G$ and $f_+\Q^H_{\Mbar_{g,n+1}}[d+1]$ by perverse degree and, within one degree, by strict
support. This way, we can think of $\Phi$ as a matrix of morphisms between Hodge modules. This matrix is upper-triangular: negative Ext-groups between Hodge modules vanish, and in one perverse degree there are no morphisms between nonisomorphic simple strict-support factors.  Its diagonal entries are isomorphisms by the constructions above; In perversity degrees $-1$ and $1$ this can be seen on the full support terms. In perversity degree $0$, since we have found a collection of summands and stalkwise the dimensions of the fibers of $H^2(C_{x})$ are exhausted by the contribution of the full support terms and the divisorial contributions that we found, we know that $\Phi$ is an isomorphism.
\end{proof}

\section{One-point forgetful morphisms for Hassett spaces}
\label{sec:hassett}
Let $A=(a_1,\ldots,a_n)$, with $0<a_i\le1$ and
$2g-2+\sum_i a_i>0$, and let $0<b\le1$.  Put
\[
X:=\Mbar_{g,(A,b)},\qquad Y:=\Mbar_{g,A},\qquad d:=\dim Y,
\]
and let $f:X\to Y$ forget the marking of weight $b$.  For
$I\subseteq\{1,\ldots,n\}$ write $a_I=\sum_{i\in I}a_i$ and set
\begin{equation}\label{eq:critical-collision-sets}
\mathscr C(A,b):=
\{I:|I|\ge2,\ a_I\le1,\ a_I+b>1\}.
\end{equation}
For $I\in\mathscr C(A,b)$ let $\Delta_I\subset Y$ be the locus on which
the sections indexed by $I$ coincide, i.e.
\begin{equation}\label{eq:Delta-I-definition}
 \Delta_I:=\{(C;p_1,\ldots,p_n)\in  \overline {\mathcal M}_{g,A}
 \mid p_i=p_j\text{ for all }i,j\in I\}\subseteq \overline{\mathcal M}_{g,A}
\end{equation}
with its reduced stack structure. Replacing these sections by one
section of weight $a_I$ identifies
\begin{equation}\label{codimension-definition}
\Delta_I\simeq\Mbar_{g,(a_I,(a_k)_{k\notin I})},
\qquad c_I:=\operatorname{codim}_Y\Delta_I=|I|-1.
\end{equation}
Let
\[
T_I:=\Mbar_{0,((a_i)_{i\in I},b,1)},\qquad
b_{I,j}:=\dim H^{2j}(T_I,\Q),
\]
so $\dim T_I=c_I$, and define, for $1\le j\le c_I$,
\begin{equation}\label{eq:m-recursion}
m_{I,j}:=b_{I,j}-
\sum_{\substack{J\in\mathscr C(A,b)\\J\subsetneq I}}m_{J,j}.
\end{equation}
We use the convention $m_{I,j}=0$ for $j>c_I$.

Let $Y^{\mathrm{sm}}\subset Y$ be the locus of smooth underlying curves,
let $\pi:\mathcal C^{\mathrm{sm}}\to Y^{\mathrm{sm}}$ be the universal
curve, and put $\mathbb V=R^1\pi_*\Q$.
Put
\begin{equation} \label{dfn:Indexing-set-separting-divs-Hassett-space}
\mathscr I^{\mathrm{sep}}_{g,A}:=
\left\{(h,S)\ \middle|\
\begin{array}{c}
0\le h\le g,\ S\subseteq\{1,\ldots,n\},\\
2h-1+a_S>0,\quad 2(g-h)-1+a_{S^c}>0
\end{array}
\right\}\big/((h,S)\sim(g-h,S^c)).
\end{equation}
This set parametrizes the separating boundary divisors in $\overline{\mathcal{M}}_{g,A}$. Let $\Delta_{h,S}\subset Y$ be the corresponding separating divisor to $[(h,S)]$.
Writing $A_S=(a_i)_{i\in S}$, let
\[
\xi_{h,S}^{\circ}:
\mathcal M_{h,A_S\cup(1)}\times
\mathcal M_{g-h,A_{S^c}\cup(1)}
\longrightarrow\Delta_{h,S}^{\circ}
\]
be the clutching cover.  With normalized component classes
$\varepsilon_\pm$, define the type-$(0,0)$ system
$\mathbb L_{h,S}$ by descent from
\begin{equation}\label{L_h_S-local-system-on-Hassett-spaces}
(\xi_{h,S}^{\circ})^*\mathbb L_{h,S}
=\Q(\varepsilon_+-\varepsilon_-).
\end{equation}

\begin{teo}[Hassett spaces]
\label{thm:one-point-Hassett-forgetful}
In $\Db\operatorname{MHM}(Y)$ one has
\begin{equation}\label{eq:hassett-decomposition}
\begin{aligned}
f_+\Q_X^H[d+1]\simeq{}&
\Q_Y^H[d+1]\oplus\IC_Y(\mathbb V)
\oplus\Q_Y^H(-1)[d-1]\\
&\oplus\bigoplus_{(h,S)\in\mathscr I^{\mathrm{sep}}_{g,A}}
\IC_{\Delta_{h,S}}(\mathbb L_{h,S})(-1)\\
&\oplus\bigoplus_{I\in\mathscr C(A,b)}\ \bigoplus_{j=1}^{c_I}
\IC_{\Delta_I}(\Q^H)^{\oplus m_{I,j}}(-j)[c_I+1-2j].
\end{aligned}
\end{equation}
In particular, all integers defined by \eqref{eq:m-recursion} are
nonnegative.
\end{teo}

\begin{proof}
Let $p:\mathcal C:=\Mbar_{g,(A,0)}\to Y$ be the universal curve.
Lowering the last weight from $b$ to zero gives a reduction morphism
$\rho:X\to\mathcal C$ and $f=p\circ\rho$; see
\cite[Thm.~4.1, Rem.~4.2, Thm.~4.3, and Prop.~4.5]{Hassett2003}.
The proof of Theorem~\ref{mainthm:univ-curve-decomposition}, unchanged for
weighted markings, gives the first two lines of
\eqref{eq:hassett-decomposition} for
$p_+\Q^H_{\mathcal C}[d+1]$.

It remains to calculate $\rho_+\Q_X^H[d+1]$.  For
$I\in\mathscr C(A,b)$, let $Z_I\subset\mathcal C$ be the locus where the
zero-weight section equals every section indexed by $I$.  Projection gives
an isomorphism $p|_{Z_I}:Z_I\xrightarrow{\sim}\Delta_I$, and
$\operatorname{codim}_{\mathcal C}Z_I=|I|$.  If
\[
Z_I^\circ:=Z_I\setminus
\bigcup_{I\subsetneq J\in\mathscr C(A,b)}Z_J,
\]
then the restriction is the product projection
\begin{equation}\label{eq:hassett-local-product}
\rho^{-1}(Z_I^\circ)\simeq Z_I^\circ\times T_I\longrightarrow Z_I^\circ.
\end{equation}
See \cite[Prop.~4.5]{Hassett2003}; also, $\rho$ is an isomorphism away
from $\bigcup_I Z_I$.  If the generic point of a proper strict
support $W$ lies in $Z_I^\circ$, \eqref{eq:hassett-local-product} forcesforces $W=Z_I$ and th supported VHS th supported VHS is constant.
The cohomology of $T_I$ is even Tate
\cite[Thm.~1 and Cor.~2]{Ceyhan2009}.  The strict-support decomposition and
the preceding argument show that there are no other supports.
The class in $H^{2j}(T_I)$ has shift $|I|-2j=c_I+1-2j$ and twist $(-j)$.
Thus, for unique integers $n_{I,j}\ge0$,
\[
\rho_+\Q_X^H[d+1]\simeq\Q^H_{\mathcal C}[d+1]
\oplus\bigoplus_{I\in\mathscr C(A,b)}\ \bigoplus_{j=1}^{c_I}
\IC_{Z_I}(\Q^H)^{\oplus n_{I,j}}(-j)[c_I+1-2j].
\]
The supports containing $Z_I$ are  exactly the $Z_J$ with $J\subseteq I$ with $J\in\mathscr C(A,b)$.  Each $Z_J\simeq\Delta_J$ is smooth,
so $\IC_{Z_J}(\Q^H)=\Q^H_{Z_J}[\dim Z_J]$; In $H^{2j}(T_I)$ its stalk contributes exactly $n_{J,j}$. By proper base change,
\[
b_{I,j}=\sum_{\substack{J\in\mathscr C(A,b)\\J\subseteq I}}n_{J,j}
\qquad(1\le j\le c_I),
\]
where $n_{J,j}=0$ for $j>c_J$.
This system of linear equations is the same as \eqref{eq:m-recursion}, so $n_{I,j}=m_{I,j}$.
Applying $p_+$ to the preceding decomposition and using $f=p\circ\rho$
gives
\[
\begin{aligned}
f_+\Q_X^H[d+1]
\simeq{}&p_+\Q^H_{\mathcal C}[d+1]\\
&\oplus
\bigoplus_{I\in\mathscr C(A,b)}\ \bigoplus_{j=1}^{c_I}
p_+\IC_{Z_I}(\Q^H)^{\oplus m_{I,j}}(-j)[c_I+1-2j].
\end{aligned}
\]
For each $I$, one has
$p\circ i_{Z_I}=i_{\Delta_I}\circ(p|_{Z_I})$, and
$p|_{Z_I}:Z_I\xrightarrow{\sim}\Delta_I$; hence
\[
p_+\IC_{Z_I}(\Q^H)=\IC_{\Delta_I}(\Q^H).
\]
The decomposition of $p_+\Q^H_{\mathcal C}[d+1]$ is the first two lines
of \eqref{eq:hassett-decomposition}.  Thus, we obtain \eqref{eq:hassett-decomposition}.
\end{proof}

\section{The two-point forgetful morphism}\label{sec:level-two}

Assume $2g-2+n>0$ and $g>0$. Put
\[
U_n:=\mathcal{M}_{g,n},\qquad d_n:=3g-3+n.
\]
Write $f_n:\overline{\mathcal{M}}_{g,n+1}\to \overline{\mathcal{M}}_{g,n}$ and
$F_n=f_n\circ f_{n+1}:\overline{\mathcal{M}}_{g,n+2}\to \overline{\mathcal{M}}_{g,n}$. Let
\[
\mathbb V_n:=R^1(f_n|_{f_n^{-1}(U_n)})_*\Q,\qquad
P_n:=\IC_{\overline{\mathcal{M}}_{g,n}}(\mathbb V_n),\qquad
Q_n:=\IC_{\overline{\mathcal{M}}_{g,n}}(\mathbb V_n^{\otimes2}).
\]

We define the variations of Hodge structures which are relevant for us.  For
$\delta=[(h,S)]\in\mathscr I^{\mathrm{sep}}_{g,n}$, let
\[
\widetilde{S}_{\delta}:=\mathcal M_{h,S\cup\{\bullet\}}
\times\mathcal M_{g-h,S^c\cup\{\bullet\}}
\longrightarrow\Delta_\delta^\circ
\]
be the clutching cover.  Relative trace on the two universal
component curves gives global normalized component classes
$\varepsilon_+,\varepsilon_-$.  On $\widetilde{S}_{\delta}$ put
\[
\widetilde{\mathbb E}_\delta=
\Q_{\widetilde{S}_{\delta}} \varepsilon_+ \oplus \Q_{\widetilde{S}_{\delta}} \varepsilon_-,\quad
\widetilde{\mathbb L}_\delta =  \Q_{\widetilde{S}_{\delta}}(\varepsilon_+-\varepsilon_-),
\]
and, for the two component families
$\pi_{\delta,\pm}:\mathcal C_{\delta,\pm}\to \widetilde{S}_{\delta}$, put
\begin{equation}\label{W-tilde-defining-equation}
    \widetilde{\mathbb W}_\delta=
R^1\pi_{\delta,+,*}\Q_{\mathcal C_{\delta,+}}\oplus R^1\pi_{\delta,-,*}\Q_{\mathcal C_{\delta,-}}.
\end{equation}

These systems descend, for the natural factor-exchange action, to
$\mathbb E_\delta,\mathbb L_\delta,\mathbb W_\delta$ on
$\Delta_\delta^\circ$.  Define
\begin{equation}\label{eq:AB-local-systems}
\mathbb A_\delta:=
\mathbb L_\delta\otimes(\Q_{\Delta_{\delta}^{\circ}}\oplus\mathbb E_\delta),
\qquad
\mathbb B_\delta:=
(\mathbb W_\delta\otimes\mathbb L_\delta)
\oplus(\mathbb L_\delta\otimes\mathbb W_\delta).
\end{equation}
Their pullbacks to $\widetilde{S}_{\delta}$ are denoted
$\widetilde{\mathbb A}_\delta$ and $\widetilde{\mathbb B}_\delta$.

Now let $\Gamma$ be a stable two-edge graph, and let
\begin{equation}\label{Clutching-cover-set-tilde-notation}
\pi_\Gamma:\widetilde S_\Gamma:=
\prod_{v\in V(\Gamma)}\mathcal M_{g(v),n(v)}
\longrightarrow\mathcal S_\Gamma
\end{equation}
be its clutching cover. Note that in the case of divisors we will interchangeably use the notations $\Delta_{\delta}$ and   $\overline{S}_{\Gamma_{\delta}}$, where $\Gamma_{\delta}$ is the graph corresponding to $\delta$. Similarly to above, on $\widetilde S_\Gamma$, set
\begin{equation}\label{define-widetilde-E}
\widetilde{\mathbb E}_\Gamma
:=\bigoplus_{v\in V(\Gamma)}\Q_{\widetilde S_\Gamma}\cdot \varepsilon_v.
\end{equation}
Write
$\operatorname{Br}(\Gamma)=\{e\in E(\Gamma) | e\text{ is a separating edge}\}$.
 If $e$ is a separating edge, choose a labeling by $+$ and $-$ of the two connected components of $\Gamma_C\setminus e$, and denote their vertex sets by $V_{e,+}$ and $V_{e,-}$, respectively. Let
\begin{equation}\label{definition-L-Gamma_e}
\widetilde{\mathbb L}_{\Gamma,e}:=
\Q_{\widetilde S_\Gamma}\!\left(\sum_{v\in V_{e,+}}\varepsilon_v-
\sum_{v\in V_{e,-}}\varepsilon_v\right).
\end{equation}

If $\Gamma$ is a two-edge tree, put
\begin{equation}\label{eq:T-Gamma-definition}
\widetilde{\mathbb T}_\Gamma:=
\bigoplus_{\substack{(e,e')\in E(\Gamma)^2\\e\ne e'}}
\widetilde{\mathbb L}_{\Gamma,e}\otimes
\widetilde{\mathbb L}_{\Gamma,e'}.
\end{equation}
Let $\mathbb T_\Gamma$ be the descent of (\ref{eq:T-Gamma-definition}) to $\mathcal{S}_{\Gamma}$ under the canonically induced action (if the automorphism moves an edge $e$, the action moves its corresponding lines $\widetilde{L}_{\Gamma,e}$ accordingly).  

If $\Gamma$ is a banana graph (a graph with two vertices that are joined by exactly two edges), put
\[
\widetilde{\mathbb L}_\Gamma=
\Q_{\widetilde S_\Gamma}(\varepsilon_+-\varepsilon_-)
\]
and let $\mathbb L_\Gamma$ be its descent to $\mathcal{S}_{\Gamma}$.

Denote the sets of stable two-edge trees and banana graphs of type
$(g,n)$ by $\mathscr T_{g,n}^{(2)}$ and $\mathscr B_{g,n}$.

\subsection{Variations of Hodge structures on the local systems}

Now, we describe the weights and Hodge filtrations on the local systems described above.  For the smooth proper families
$\pi_{\delta,\pm}$, the local systems
$R^1\pi_{\delta,\pm,*}\Q$ carry their usual polarizable variations of
weight $1$, where the only possible Hodge types that can appear are $(1,0)$ and $(0,1)$.  Relative trace gives an
isomorphism
\[
\operatorname{tr}_{\pi_{\delta,\pm}}:
R^2\pi_{\delta,\pm,*}\Q_{\mathcal C_{\delta,\pm}}(1)\xrightarrow{\sim}\Q_{\widetilde{S}_{\delta}}.
\]
It follows that
\[
\begin{array}{c|c|c}
\text{variation}&\text{weight}&\text{Hodge types appearing}\\ \hline
\mathbb E_\delta,\ \mathbb L_\delta,\ \mathbb A_\delta
&0&(0,0)\\
\mathbb W_\delta,\ \mathbb B_\delta
&1&(1,0),(0,1).
\end{array}
\]

For a two-edge graph $\Gamma$, let
$f_{\Gamma}:\mathcal C_\Gamma\to\widetilde S_\Gamma$ be the pulled-back
universal curve, let
$f_{\Gamma,v}:\mathcal C_{\Gamma,v}\to\widetilde S_\Gamma$ be its
smooth component families, and let
\[
\nu_\Gamma:\coprod_{v\in V(\Gamma)}\mathcal C_{\Gamma,v}
\longrightarrow\mathcal C_\Gamma
\]
be the relative normalization.  The normalization sequence and relative
trace give isomorphisms
\[
R^2f_{\Gamma,*}\Q_{\mathcal C_\Gamma}(1)
\xrightarrow[\nu_\Gamma^*]{\sim}
\bigoplus_{v\in V(\Gamma)}R^2f_{\Gamma,v,*}\Q_{\mathcal C_{\Gamma,v}}(1)
\xrightarrow[\oplus_v\operatorname{tr}_{f_{\Gamma,v}}]{\sim}
\bigoplus_{v\in V(\Gamma)}\Q_{\widetilde S_\Gamma}.
\]
This endows $\widetilde{\mathbb E}_\Gamma$ with a polarizable variation of
weight $0$ and type $(0,0)$.  Hence $\widetilde{\mathbb L}_{\Gamma,e}$,
$\widetilde{\mathbb T}_\Gamma$, and $\widetilde{\mathbb L}_\Gamma$ have
weight $0$ and type $(0,0)$.  Their
$\operatorname{Aut}(\Gamma)$-linearizations preserve these Hodge
structures, so the descents $\mathbb T_\Gamma$ and $\mathbb L_\Gamma$ are
polarizable variations of weight $0$ and type $(0,0)$.

Finally, $\mathbb V_n$ is a polarizable variation of weight $1$, so
$\mathbb V_n^{\otimes2}$ has weight $2$.  Since
$\dim \overline{\mathcal{M}}_{g,n}=d_n$, $\dim\Delta_\delta=d_n-1$, and
$\dim\overline{\mathcal S}_\Gamma=d_n-2$, the corresponding pure Hodge
modules have weights
\[
\begin{gathered}
\operatorname{wt}(P_n)=d_n+1,
\qquad \operatorname{wt}(Q_n)=d_n+2,\\
\operatorname{wt}\IC_{\Delta_\delta}(\mathbb A_\delta)=d_n-1,
\qquad
\operatorname{wt}\IC_{\Delta_\delta}(\mathbb B_\delta)=d_n,\\
\operatorname{wt}\IC_{\overline{\mathcal S}_\Gamma}(\mathbb T_\Gamma)
=
\operatorname{wt}\IC_{\overline{\mathcal S}_\Gamma}
(\Q_{\mathcal S_\Gamma})=d_n-2.
\end{gathered}
\]
Recall that if a pure Hodge module $M$ has weight
$w$, then $M[k]$ is pure as a complex of weight $w+k$.  Consequently every
summand on the right of \eqref{eq:K2-candidate} is pure, as a complex, of
weight $d_n+2$, equal to the weight of $F_{n,+}\Q^H_{\overline{\mathcal{M}}_{g,n+2}}[d_n+2]$.

\begin{teo}[The level-two decomposition]
\label{thm:level-two-comparison-map}
There is a noncanonical isomorphism in $\Db\operatorname{MHM}(\overline{\mathcal{M}}_{g,n})$
\begin{equation}\label{eq:K2-candidate}
\begin{aligned}
F_{n,+}\Q^H_{\overline{\mathcal{M}}_{g,n+2}}[d_n+2]\simeq{}&
\Q^H_{\overline{\mathcal{M}}_{g,n}}[d_n+2]
\oplus P_n[1]^{\oplus2}
\oplus Q_n
\oplus\bigl(\Q^H_{\overline{\mathcal{M}}_{g,n}}(-1)[d_n]\bigr)^{\oplus(n+2)}\\
&\oplus P_n(-1)[-1]^{\oplus2}
\oplus\Q^H_{\overline{\mathcal{M}}_{g,n}}(-2)[d_n-2]\\
&\oplus\bigoplus_{\delta\in\mathscr I^{\mathrm{sep}}_{g,n}}
\left(
\IC_{\Delta_\delta}(\mathbb A_\delta)(-1)[1]
\oplus\IC_{\Delta_\delta}(\mathbb B_\delta)(-1)
\oplus\IC_{\Delta_\delta}(\mathbb A_\delta)(-2)[-1]
\right)\\
&\oplus\bigoplus_{\Gamma\in\mathscr T_{g,n}^{(2)}}
\IC_{\overline{\mathcal S}_\Gamma}(\mathbb T_\Gamma)(-2)\\
&\oplus\bigoplus_{\Gamma\in\mathscr B_{g,n}}
\IC_{\overline{\mathcal S}_\Gamma}
(\Q_{\mathcal S_\Gamma})(-2).
\end{aligned}
\end{equation}
\end{teo}
We collect some local calculations needed for the proof. 

Let $x=[C,p_1,\ldots,p_n]\in\overline{\mathcal M}_{g,n}$. Let $e$ be
the number of nodes of $C$ (i.e. $e=|E(\Gamma_C)|$), and put $Y_C:=F_n^{-1}(x)$.

\begin{lem}\label{lem:K2-fibers-supports}
The product of the forgetful morphisms that forget one of the last two markings gives a canonical morphism
\[
\kappa_C:Y_C\longrightarrow C\times C.
\]
And this is an isomorphism away from the $n$ points $\{(p_i,p_i)\}_{i=1}^n$ and the
$e$ points $\{(q,q)\}_{q\in E(\Gamma_{C})}$ indexed by the nodes of $C$. Further, every exceptional fiber of $\kappa_C$ is
$\overline M_{0,4}\simeq\mathbb P^1$, and
\begin{equation}\label{eq:K2-contraction-triangle}
\Q_{C\times C}\longrightarrow R\kappa_{C,*}\Q_{Y_C}
\longrightarrow\bigoplus_z\Q_z(-1)[-2]\xrightarrow{+1},
\end{equation}
and
\begin{equation}\label{eq:K2-top-fiber}
H^4(Y_C,\Q)\simeq H^2(C,\Q)^{\otimes2}.
\end{equation}
If the number of nodes of C is $e=1$, the cohomological connecting map 
\begin{equation}\label{coho-conn-map-vanishes}
H^2(\bigoplus_z\Q_z(-1)[-2])
\longrightarrow H^3(C\times C,\Q)
\end{equation}
induced by \eqref{eq:K2-contraction-triangle} vanishes. Consequently, in this case,
\[\label{eq:H2-H3-sequences}
0\longrightarrow H^2(C\times C,\Q)
\longrightarrow H^2(Y_C,\Q)
\longrightarrow\Q(-1)^{n+1}\longrightarrow0,
\qquad
H^3(C\times C,\Q)\xrightarrow{\sim}H^3(Y_C,\Q).
\]

Every irreducible strict support of $F_{n,+}\Q^H_{\overline{\mathcal{M}}_{g,n+2}}[d_n+2]$ is either
$\overline{\mathcal M}_{g,n}$, a boundary divisor, or the closure of a
two-edge stratum. At a general point of a support of codimension $c$,
a summand in perverse degree $a$ contributes to fiber cohomology in degree
\begin{equation}\label{eq:K2-support-fiber-degree}
c+a+2.
\end{equation}
\end{lem}

\begin{proof}
For the description of $\kappa_C$, one can easily show that $\kappa_C$ is an isomorphism away from the points listed in the lemma via the functor of points descriptions. Note that over a collision of the last two additional markings with a marking from $\{p_i\}_{i=1}^n$ or a node, the contracted rational subcurve (note, it could be a tree) has four distinguished points and therefore, the space of such configurations is isomorphic to $\overline M_{0,4}$. Proper base change shows that the cone of the unit has a single nonzero cohomology sheaf, in degree two, equal to $\bigoplus_z\Q_z(-1)$. This gives \eqref{eq:K2-contraction-triangle}. Its degree-four part and the
K\"unneth formula give \eqref{eq:K2-top-fiber}.

\vspace{2mm}

Suppose now that $C$ has exactly one node $q$. Consider the long exact sequence in cohomology given by
\eqref{eq:K2-contraction-triangle} and denote the $H^2$-to-$H^3$ cohomological
boundary map (after twisting by $(1)$) by
\[
\partial_\kappa:\bigoplus_z\Q_z
\longrightarrow H^3(C\times C,\Q)(1).
\]
Write $\nu^{-1}(q)=\{q^-,q^+\}$ where $\nu:C^\nu\to C$ is the normalization. Let $\partial_\nu$ be the boundary map on the cohomology long exact sequence induced by the short exact sequence
\[
0\longrightarrow\Q_C\longrightarrow\nu_*\Q_{C^\nu}
\longrightarrow\Q_q\longrightarrow0.
\]

Let $v^\pm$ be the irreducible component of $C^{\nu}$
containing $q^\pm$ respectively. Let
\[
\eta:=\partial_\nu(1)\in H^1(C,\Q),
\qquad
\zeta:=\varepsilon_{v^+}-\varepsilon_{v^-}
\in H^2(C,\Q)(1).
\]

Set $E:=H^2(C,\Q)(1)$, and $\rho_1:=\operatorname{pr}_1\circ\kappa_C$. Let $\mathcal S_C=\bigoplus_z \mathbb{Q}_z$ be the sum of skyscraper sheaves supported at the
markings and at the node $q$. Apply $\operatorname{pr}_{1,*}$ to \Cref{eq:K2-contraction-triangle} and take cohomology sheaves on $C$  to obtain
\begin{equation} \label{Pushed-triangle-Lemma.6.2}
0\longrightarrow\underline E_C
\longrightarrow R^2\rho_{1,*}\Q_{Y_C}(1)
\longrightarrow\mathcal S_C\longrightarrow0.
\end{equation}
Now, taking cohomology of this last short exact sequence of sheaves gives the following connecting homomorphism
\[
\beta:H^0(C,\mathcal S_C)\longrightarrow
H^1(C,\underline E_C)=H^1(C,\Q)\otimes E.
\]
This is the $(1,2)$-K\"unneth component of $\partial_\kappa$.

Let $j:U\hookrightarrow C$ be the open complement of the markings and the
node in $C$. Over $U$, the middle sheaf in \Cref{Pushed-triangle-Lemma.6.2} is canonically $\underline E_U$.
Adjunction and the identification
$j_*\underline E_U=\nu_*\underline E_{C^\nu}$ give the middle vertical
arrow below:
\[
\begin{tikzcd}[column sep=small]
0\arrow[r]&\underline E_C\arrow[r]\arrow[d,equal]&
R^2\rho_{1,*}\Q_{Y_C}(1)\arrow[r]\arrow[d]&
\mathcal S_C\arrow[r]\arrow[d,"\Theta"]&0\\
0\arrow[r]&\underline E_C\arrow[r]&
\nu_*\underline E_{C^\nu}\arrow[r]&
\Q_q\otimes E\arrow[r]&0.
\end{tikzcd}
\]

Indeed, the fiber of $\rho_1$ over $q$, i.e. $D:=\rho_1^{-1}(q)$, is obtained by inserting a $\mathbb{P}^1$ at the node $q$ on the copy of $C$ in the fiber of $\operatorname{pr}_1$. Note, $H^2(D)(1)\simeq E \oplus \mathbb{Q}$. One can see that the right-top horizontal map, at $q,$ is $E\oplus \mathbb{Q}\to \mathbb{Q}$ given by $(e,b)\mapsto b.$
A local calculation for the middle vertical map shows that it sends $(e,b)\mapsto (e+b\varepsilon_{v^+},e+b\varepsilon_{v^-})$. Their difference is $b\zeta$, so,
\[ \Theta(\mathbf 1_{p_i})=0,
\,\, \textrm{and } \,\,
\Theta(\mathbf1_q)=1\otimes\zeta. \]

Taking cohomology of the diagram above gives
\[
\beta(\mathbf1_{p_i})=0,
\qquad
\beta(\mathbf1_q)=\eta\otimes\zeta.
\]
By symmetry, we obtain
\[
\partial_\kappa(\mathbf1_{p_i})=0,
\qquad
\partial_\kappa(\mathbf1_q)
=\eta\boxtimes\zeta+\zeta\boxtimes\eta.
\]
If $q$ is separating, the map
$H^0(C^\nu,\Q)\to H^0(q,\Q)$ is surjective, so $\eta=0$.
If $q$ is nonseparating, we have $\zeta=0$. Thus $\partial_\kappa=0$, and so Equation \eqref{coho-conn-map-vanishes} follows.

By Lemma \ref{constructibility-lemma}, every irreducible strict support
is the closure of a stable-graph stratum.
Lemma \ref{lem:support-estimate} gives $c\leq 2-|a|$, proving the
support assertion. 
The generic stalk of $\IC_Z(L)[-a]$ lies in constructible cohomological degree $a-d_n+c$. Proper base change puts the contribution in constructible cohomological degree $-d_n-2+r$ into 
$H^r(Y_C,\Q)$. This gives Equation \eqref{eq:K2-support-fiber-degree}.
\end{proof}

For the next lemma, let $x=[C]$ with dual graph $\Gamma_C=\Gamma$. There are standard normal-crossing
coordinates at $x\in\Mbar_{g,n}$; choose such coordinates. Choose a nearby smooth fiber $C_\eta$, and set $H:=H^1(C_\eta,\Q)$ with its limiting Mixed Hodge structure, and let $N_e$ be the logarithm of the
Picard--Lefschetz monodromy along the divisorial boundary corresponding to the edge $e$. Note that the monodromies are unipotent and the monodromy operators commute in our case so this makes sense.  For $r\ge1$ put
\[
N_e^{(r)}:=\sum_{j=1}^r
1^{\otimes(j-1)}\otimes N_e\otimes1^{\otimes(r-j)}.
\]
Define the complex
\begin{equation}\label{eq:IC-image-complex}
\mathcal K_{\Gamma,r}^p:=
\bigoplus_{\substack{I\subseteq E(\Gamma)\\|I|=p}}
\operatorname{Im}\!\left(
\prod_{e\in I}N_e^{(r)}:H^{\otimes r}\to H^{\otimes r}(-p)
\right),
\end{equation}
with the usual Cech-type differential induced by the $N_e^{(r)}$.

\begin{lem}[Intersection-complex stalks]\label{lem:K2-IC-stalks}
For $g>0$,
\begin{equation} \label{CKS-input}
\mathcal H^{-d_n+p}
\bigl(\IC_{\overline{\mathcal{M}}_{g,n}}(\mathbb V_n^{\otimes r})\bigr)_x
\simeq H^p(\mathcal K_{\Gamma,r}^{\bullet}).
\end{equation}
In particular:
\begin{enumerate}[label=\textup{(\roman*)}]
\item At a point in the open stratum of a nonseparating boundary divisor, if
$h=\dim H^1(C,\Q)=2g-1$, the only nonzero stalks of $P_n,Q_n$ occur in
degree $-d_n$ and have ranks $h$ and $h^2+1$, respectively;
\item At a point in the open stratum of a separating boundary divisor, the only nonzero stalks of $P_n,Q_n$ occur in degree
$-d_n$ and the restrictions to the clutching cover $\widetilde{S}_{\delta}$  of these VHS-es are
$\widetilde{\mathbb W}_\delta$ and
$\widetilde{\mathbb W}_\delta^{\otimes2}$ respectively (see Equation \ref{W-tilde-defining-equation});
\item On a codimension 2 stratum $S_{\Gamma}$,
\[
\mathcal H^{-d_n+2}(Q_n)|_{S_{\Gamma}}=0.
\]
\end{enumerate}
\end{lem}

\begin{proof}
For the Equation \ref{CKS-input}, see \cite[Sec.~1]{CattaniKaplanSchmid1987}.  

Disjoint
vanishing cycles satisfy $N_eN_{e'}=0$.  For one nonseparating node, $N_e$
has one Jordan block of length two and $2g-2$ trivial blocks; the kernels of
$N_e^{(1)}$ and $N_e^{(2)}$ have dimensions $h$ and $h^2+1$.  At a
separating node $N_e=0$, hence (i) follows.

For the global assertion in~\textup{(ii)}, fix a separating divisor
$\Delta_\delta$ and put
\[
X_\delta^\dagger:=U_n\cup\Delta_\delta^\circ,
\qquad j_\delta:U_n\hookrightarrow X_\delta^\dagger.
\]
The stratum $\Delta_\delta^\circ$ is a smooth Cartier divisor in the smooth
stack $X_\delta^\dagger$.  Let
\[
f_\delta:\mathcal C_\delta:=
\overline{\mathcal{M}}_{g,n+1}\times_{\overline{\mathcal{M}}_{g,n}}X_\delta^\dagger
\longrightarrow X_\delta^\dagger
\]
Note, the locus $X_\delta^\dagger$ is inside the locus of compact type curves.  Therefore, for the relative Jacobian,
\[
a_\delta:J_\delta:=\operatorname{Pic}^0
(\mathcal C_\delta/X_\delta^\dagger)
\longrightarrow X_\delta^\dagger,
\]
we obtain
\[
R^1a_{\delta,*}\Q_{J_{\delta}}\xrightarrow{\sim}R^1f_{\delta,*}\Q_{\mathcal C_\delta}.
\]
Consequently, for every $r\ge1$,
\[
\overline{\mathbb V}_{\delta,r}:=
(R^1f_{\delta,*}\Q_{\mathcal C_\delta})^{\otimes r}
\]
is a polarizable variation of hodge structures of weight $r$ on $X_\delta^\dagger$, whose
restriction to $U_n$ is $\mathbb V_n^{\otimes r}$.  Since it extends
across the smooth divisor $\Delta_\delta^\circ$, intermediate extension
across $j_\delta$ gives
\[
\IC_{\overline{\mathcal{M}}_{g,n}}(\mathbb V_n^{\otimes r})|_{X_\delta^\dagger}
\simeq\overline{\mathbb V}_{\delta,r}[d_n]
\qquad(r\ge1).
\]

Recall, $\xi_\delta^\circ:\widetilde{S}_{\delta}\to\Delta_\delta^\circ$ is the
clutching cover and $\pi_\delta:\mathcal C_{\delta}\to \widetilde{S}_{\delta}$ is the pullback of
$f_\delta|_{\Delta_\delta^\circ}$, and
\[
\nu_\delta:
\mathcal C_{\delta,+}\amalg\mathcal C_{\delta,-}
\longrightarrow\mathcal C_{\delta}
\]
be the (relative) normalization.  Proper base change gives
\[
(\xi_\delta^\circ)^*
(\overline{\mathbb V}_{\delta,1}|_{\Delta_\delta^\circ})
\simeq R^1\pi_{\delta,*}\Q_{\mathcal C_{\delta}}.
\]
Let $\sigma_\delta:\widetilde{S}_{\delta}\to\mathcal C_{\delta}$ be the common
image of the two gluing sections.  The normalization sequence
\[
0\longrightarrow\Q_{\mathcal C_{\delta}}
\longrightarrow(\nu_\delta)_*\Q_{
\mathcal C_{\delta,+}\amalg\mathcal C_{\delta,-}}
\longrightarrow\Q_{\sigma_\delta(\widetilde{S}_{\delta})}
\longrightarrow0
\]
gives a surjection
$R^0\pi_{\delta,+,*}\Q_{\mathcal C_{\delta,+}}\oplus R^0\pi_{\delta,-,*}\Q_{\mathcal C_{\delta,-}}
\to\Q_{\widetilde{S}_{\delta}}$ and a canonical isomorphism of VHS-es
\[
R^1\pi_{\delta,*}\Q_{\mathcal C_{\delta}}\xrightarrow{\sim}
R^1\pi_{\delta,+,*}\Q_{\mathcal C_{\delta,+}}\oplus R^1\pi_{\delta,-,*}\Q_{\mathcal C_{\delta,-}}
=\widetilde{\mathbb W}_\delta.
\]
Taking tensor powers gives, for every $r\ge1$,
\[
(\xi_\delta^\circ)^*
(\overline{\mathbb V}_{\delta,r}|_{\Delta_\delta^\circ})
\xrightarrow{\sim}\widetilde{\mathbb W}_\delta^{\otimes r}.
\]
For $r=1,2$, these are the two VHS-es asserted in
\textup{(ii)}.

Finally, this case corresponds to the two-edge case. So, we are looking at the $r=2$ image complex described before with monodromy operators. The last differential is
surjective: every element of
$\operatorname{Im}(N_{e_1}^{(2)}N_{e_2}^{(2)})$ is the image under
$N_{e_2}^{(2)}$ of an element of
$\operatorname{Im}N_{e_1}^{(2)}$.
\end{proof}

For a two-edge graph $\Gamma$, orient its separating edges and put
\begin{equation}\label{eq:component-quotient}
q:=\sum_v\varepsilon_v, \quad
\widetilde W_\Gamma:=
\widetilde{\mathbb E}_\Gamma\Big/
\left(\Q_{\widetilde{S}_{\Gamma}} \cdot q+ \sum_{e\in\operatorname{Br}(\Gamma)}
\widetilde{\mathbb L}_{\Gamma,e}\right).
\end{equation}
For a separating edge $e$, choose an ordering
$V(\Gamma)=V_{e,+}\amalg V_{e,-}$ of the two components of
$\Gamma\setminus\{e\}$ and put
\begin{equation}\label{definition-E-Gamma_e}
\widetilde{\mathbb E}_{\Gamma,e} := \Q_{\widetilde{S}_{\Gamma}}\cdot \!\left(\sum_{v\in V_{e,+}}\varepsilon_v\right) \oplus
\Q_{\widetilde{S}_{\Gamma}}\cdot \!\left(\sum_{v\in V_{e,-}}\varepsilon_v\right)
\subseteq\widetilde{\mathbb E}_\Gamma.
\end{equation}

This subvariation is independent of the ordering of the two sides.  Define
\begin{equation}\label{eq:A-Gamma-e}
\widetilde{\mathbb A}_{\Gamma,e}:=
\widetilde{\mathbb L}_{\Gamma,e}\otimes
(\Q_{\widetilde{S}_{\Gamma}}\oplus\widetilde{\mathbb E}_{\Gamma,e}).
\end{equation}

\begin{dfn}
    A separating type is an equivalence class
$\delta=[(h,S)]$, where $0\le h\le g$,
$S\subseteq\{1,\ldots,n\}$, both
$(h,S\cup\{\bullet\})$ and $(g-h,S^c\cup\{\bullet\})$ are stable,
and $(h,S)\sim(g-h,S^c)$.
For $e\in\operatorname{Br}(\Gamma)$, deleting $e$ gives two connected
graphs; if one has total genus $h$ and leg labels $S$, put
$\delta(e):=[(h,S)]$.  This is independent of the chosen side.
\end{dfn}

Recall,  $\pi_\Gamma:\widetilde S_\Gamma\to\mathcal S_\Gamma$ and
$\widetilde\xi_\Gamma:\widetilde S_\Gamma\to
\overline{\mathcal M}_{g,n}$ for its composition with the inclusion
of $\mathcal S_\Gamma$.

\begin{rem}
Assume that $|E(\Gamma)|=2$.  There are four types of $\Gamma$:
\begin{enumerate}[label=\textup{(\roman*)}]
\item $\Gamma $ is a tree:
$\operatorname{Aut}(\Gamma)=\mathbb Z/2\mathbb Z$ if the end vertices have equal
genera and neither carries a leg; otherwise $Aut(\Gamma)=\{1\}$.

\item $\Gamma$ has one separating edge and one self-loop:
Then, $\operatorname{Aut}(\Gamma)=\mathbb Z/2\mathbb Z$ and it is generated by the non-trivial involution on the loop.
\item $\Gamma$ is a banana graph:
$\operatorname{Aut}(\Gamma)=\mathbb Z/2\mathbb Z$, generated by exchanging the edges,
unless the vertices have equal genera and neither carry a leg.
In that case,
$\operatorname{Aut}(\Gamma)=\mathbb Z/2\mathbb Z\times \mathbb Z/2\mathbb Z$,
with the second, commuting involution exchanging the vertices.

\item $\Gamma$ has two self-loops on one vertex:
$\operatorname{Aut}(\Gamma)=(\mathbb Z/2\mathbb Z)^2\rtimes S_2$, of order $8$.
The two factors $\mathbb Z/2\mathbb Z$ are the involutions on the individual loops, and $S_2$
exchanges the loops.
\end{enumerate}
\end{rem}

Now, we detect the restriction of $P_n$ and that of divisor-supported terms in \eqref{eq:K2-candidate}.

\begin{lem}[Restriction to a codimension-two stratum]
\label{lem:K2-two-edge-restrictions}
Let $|E(\Gamma)|=2$, and write
$\widetilde\xi_\Gamma:\widetilde S_\Gamma\to\Mbar_{g,n}$ for the clutching map.
Let $f_\Gamma:\mathcal C_\Gamma\to \widetilde S_\Gamma$ be the pullback of the universal curve.

The only possible ordinary cohomology sheaves of
$\widetilde\xi_\Gamma^*P_n$ occur in degrees $-d_n$ and $-d_n+1$.
In degree $-d_n$ the restriction is $R^1f_{\Gamma,*}\Q_{\mathcal C_\Gamma}$.
In degree $-d_n+1$ there is a noncanonical
$\operatorname{Aut}(\Gamma)$-equivariant isomorphism
\begin{equation}\label{eq:P-component-quotient}
\mathcal H^{-d_n+1}(\widetilde\xi_\Gamma^*P_n)(1)
\simeq \widetilde W_\Gamma .
\end{equation}

For the divisorial terms of \eqref{eq:K2-candidate}, the possible
ordinary cohomology degrees on $\widetilde S_\Gamma$ are as follows (the last column records in which cohomology group the fibers of the divisorial term restricted to $[C]$ live in):
\[
\begin{array}{c|c|c}
\text{divisorial term} & \text{ordinary degree} & \text{fiber cohomology of }Y_C \\ \hline
\IC_{\Delta_\delta}(\mathbb A_\delta)(-1)[1]  & -d_n   & H^2 \\
\IC_{\Delta_\delta}(\mathbb B_\delta)(-1)     & -d_n+1 & H^3 \\
\IC_{\Delta_\delta}(\mathbb A_\delta)(-2)[-1] & -d_n+2 & H^4
\end{array}
\]
In particular, the total contribution from divisor-supported terms to $\widetilde{\xi}_\Gamma^{*} R^{4}F_{n,*}\mathbb{Q}_{\overline{\mathcal{M}}_{g,n+2}}$ is a local system on $\widetilde S_\Gamma$, and it is
\begin{equation}\label{eq:divisor-two-edge-contribution}
\bigoplus_{e\in\operatorname{Br}(\Gamma)}
\widetilde{\mathbb A}_{\Gamma,e}(-2).
\end{equation}
\end{lem}

\begin{proof}
\emph{Restriction along a separating edge.}
For a separating type $\delta=[(h,S)]$, let
\begin{equation}\label{definition-Stilde-inside-Soverline}
\begin{aligned}
j_\delta:\widetilde S_\delta
  &=\mathcal M_{h,S\cup\{\bullet\}}\times
    \mathcal M_{g-h,S^c\cup\{\bullet\}}\ \hookrightarrow\
    \overline S_\delta,\\
\overline S_\delta
  &=\Mbar_{h,S\cup\{\bullet\}}\times\Mbar_{g-h,S^c\cup\{\bullet\}} .
\end{aligned}
\end{equation}
Let $G_\delta$ be trivial unless the two factors have the same type,
in which case it is generated by switching the two factors.
The finite clutching map
$[\overline{S}_{\delta}/G_\delta]\to\overline{\mathcal{M}}_{g,n}$
is the normalization of the boundary divisor $\mathcal{S}_{\delta}=\Delta_\delta$. The fiber-product formula
\cite[Appendix~A.3, Prop.~9]{GraberPandharipande2003}
identifies $\widetilde S_\Gamma\times_{\overline{\mathcal{M}}_{g,n}}[\overline{S}_{\delta}/G_\delta]$ with several disjoint copies of
$\widetilde S_\Gamma$ (one for every separating edge of type $\delta$).
Since finite maps are small, finite proper base change gives,
for any $\mathbb{H}$, and in particular for $\mathbb H=\mathbb L,\mathbb A,\mathbb B$,
\begin{equation}\label{eq:K2-clutching-pullback}
\widetilde\xi_\Gamma^*\IC_{\Delta_\delta}(\mathbb H_\delta)
\simeq
\bigoplus_{\substack{e\in\operatorname{Br}(\Gamma)\\
\delta(e)=\delta}}
r_{\Gamma,e}^*\IC_{\overline{S}_{\delta}}(\widetilde{\mathbb H}_\delta),
\end{equation}
where $\widetilde{\mathbb{H}}_{\delta}=\widetilde{\xi}^*_{\delta}\mathbb{H}_{\delta}$, and
\[\widetilde\xi_\Gamma: \widetilde S_\Gamma\longrightarrow \overline{\mathcal{M}}_{g,n}, \textrm{ and } \ 
r_{\Gamma,e}:\widetilde S_\Gamma\longrightarrow
\overline{\mathcal{M}}_{h,\delta,+}
\times\overline{\mathcal{M}}_{g-h,\delta,-}=\overline{S}_{\delta}
\]
where this last map is obtained by cutting $e$, clutching all remaining edges separately
on the two resulting sides, retaining the two legs of $e$ as the
attaching markings $\bullet_\pm$, and sending the ordered sides to
the "$+$" and "$-$" factors, respectively.

On $\widetilde S_\delta$ the two component classes give a basis of
$\widetilde{\mathbb E}_\delta$. Let $\bar\varepsilon_+,\bar\varepsilon_-$ denote formal symbols for now. On $\overline S_\delta$ and put
\[
\overline{\mathbb E}_\delta
 =\Q_{\overline S_\delta}\bar\varepsilon_+\oplus\Q_{\overline S_\delta}\bar\varepsilon_-,
\qquad
\overline{\mathbb L}_\delta
 =\Q_{\overline S_\delta}(\bar\varepsilon_+-\bar\varepsilon_-),
\qquad
\overline{\mathbb A}_\delta
 =\overline{\mathbb L}_\delta\otimes
  (\Q_{\overline S_\delta}\oplus\overline{\mathbb E}_\delta).
\]
These are constant extensions of the coefficient systems on the ordered
open stratum. Since $\overline S_\delta$ is smooth of dimension
$d_\delta=d_n-1$, we have
\begin{equation}\label{eq:K2-A-constant-extension-short}
\IC_{\overline S_\delta}(\widetilde{\mathbb H}_\delta)
  \simeq \overline{\mathbb H}_\delta[d_\delta],
\qquad \mathbb H=\mathbb L,\mathbb A .
\end{equation}

Write $V_{e,+}$ and $V_{e,-}$ for the sets of vertices on the two sides
of $e$; this makes sense as $e$ is separating. In the component basis $(\varepsilon_v)_{v\in V(\Gamma)}$
of $\widetilde{\mathbb E}_\Gamma$, put
$u_{e,\pm}=\sum_{v\in V_{e,\pm}}\varepsilon_v$.
The morphism of constant local systems
\[
\eta_{\Gamma,e}: r_{\Gamma,e}^*\overline{\mathbb E}_\delta
  \longrightarrow \widetilde{\mathbb E}_\Gamma,
\qquad \bar\varepsilon_\pm\longmapsto u_{e,\pm},
\]
identifies its source with
$\widetilde{\mathbb E}_{\Gamma,e}=\Q_{\widetilde S_\Gamma} u_{e,+}\oplus\Q_{\widetilde S_\Gamma} u_{e,-}$
of \eqref{definition-E-Gamma_e}.  This also identifies
$r_{\Gamma,e}^*\overline{\mathbb A}_\delta$ with
$\widetilde{\mathbb A}_{\Gamma,e}$ of \eqref{eq:A-Gamma-e}.
Thus, we can deduce that the contribution of the term in
\eqref{eq:K2-clutching-pullback} indexed by $e\in Br(\Gamma)$ is
\[
\widetilde{\mathbb L}_{\Gamma,e}[d_n-1]
\quad\text{for }\mathbb H=\mathbb L,
\qquad
\widetilde{\mathbb A}_{\Gamma,e}[d_n-1]
\quad\text{for }\mathbb H=\mathbb A .
\]

\emph{The full-support term $P_n$.}
Pullback \eqref{eq:universal-decomposition} to $\widetilde S_\Gamma$. Apply $\mathcal H^{-d_n+1}(-)(1)$ to it. Proper base
change for the left side of the obtained equation is
\begin{equation}\label{eq:K2-level-one-base-change-short}
\mathcal H^{-d_n+1}\!\left(
  \widetilde\xi_\Gamma^* f_{n,+}\Q^H_{\Mbar_{g,n+1}}[d_n+1]
  \right)(1)\simeq R^2 f_{\Gamma,*}\Q_{\mathcal C_\Gamma}(1).
\end{equation}
Now, let $\nu_\Gamma:\coprod_v\mathcal C_{\Gamma,v}\to\mathcal C_\Gamma$
be the normalization, with smooth proper families $f_{\Gamma,v}:\mathcal C_{\Gamma,v}\to \widetilde S_\Gamma$. So,
\begin{equation}\label{eq:K2-component-trace-map-short}
R^2f_{\Gamma,*}\Q_{\mathcal C_\Gamma}(1)
 \xrightarrow[\simeq]{\ \nu_\Gamma^*\ } \bigoplus_v R^2f_{\Gamma,v,*}\Q_{\mathcal C_{\Gamma,v}}(1)
 \xrightarrow[\simeq]{\ \oplus_v\operatorname{tr}_{f_{\Gamma,v}}\ }
 \bigoplus_v\Q_{\widetilde S_\Gamma}\varepsilon_v .
\end{equation}
This identifies the left side of the decomposition with
\begin{equation}\label{widetilde-equals-R^2}
R^2f_{\Gamma,*}\Q_{\mathcal C_\Gamma}(1)\simeq\widetilde{\mathbb E}_\Gamma .
\end{equation}

On the right side of the equation obtained after pulling back \eqref{eq:universal-decomposition} to $\widetilde S_\Gamma$ and applying $\mathcal H^{-d_n+1}(-)(1)$ to it, we have:

$\Q_{\Mbar_{g,n}}(-1)[d_n-1]$ contributes $\Q_{\widetilde S_\Gamma}$, while
$\Q_{\Mbar_{g,n}}[d_n+1]$ has zero cohomology in this degree. Each
$\IC_{\Delta_\delta}(\mathbb L_\delta)(-1)$ contributes one
$\widetilde{\mathbb L}_{\Gamma,e}$ for every separating edge $e\in Br(\Gamma)$ of type $\delta(e)=\delta$. Writing
$$\mathbb P_\Gamma=\mathcal H^{-d_n+1}(\widetilde\xi_\Gamma^*P_n)(1),$$
we obtain
\begin{equation}\label{eq:K2-level-one-degree-two-short}
\widetilde{\mathbb E}_\Gamma\simeq
\Q_{\widetilde S_\Gamma}\oplus\mathbb P_\Gamma
\oplus\bigoplus_{e\in\operatorname{Br}(\Gamma)}
\widetilde{\mathbb L}_{\Gamma,e}.
\end{equation}

Orient every separating edge $e$ and put
\[
c_e:=\varepsilon_{s(e)}-\varepsilon_{t(e)},
\qquad
d_e:=\sum_{v\in V_{e,+}}\varepsilon_v-
\sum_{v\in V_{e,-}}\varepsilon_v,
\]
with $s(e)\in V_{e,+}$.  It is easy to see that the vectors defined by the restrictions of $c_e$ to any fiber over a point in $\widetilde{S}_{\Gamma}$ are linearly independent.  With $q$ as defined in
\eqref{eq:component-quotient}, we have
\[
\mathcal R_\Gamma:=
\Q_{\widetilde S_{\Gamma}} \cdot q\oplus\bigoplus_{e\in\operatorname{Br}(\Gamma)}\Q_{\widetilde S_{\Gamma}} \cdot c_e
\subseteq\widetilde{\mathbb E}_\Gamma.
\]
The assignments $1\mapsto q$ and
$d_e\mapsto c_e$
give an $\operatorname{Aut}(\Gamma)$-equivariant identification
\[
\Q_{\widetilde S_{\Gamma}}\oplus\bigoplus_{e\in\operatorname{Br}(\Gamma)}
\widetilde{\mathbb L}_{\Gamma,e}\xrightarrow{\sim}\mathcal R_\Gamma.
\]

Consequently, we have $\mathbb{P}_{\Gamma}\simeq \widetilde{W}_{\Gamma},$ proving the assertion (\ref{eq:P-component-quotient}).

 In ordinary sheaf cohomology degree $-d_n$, only $P_n$ contributes from the right side of \eqref{eq:universal-decomposition}, and proper base
change identifies the left side with $R^1f_{\Gamma,*}\Q_{\mathcal C_\Gamma}$. 

\emph{The divisorial terms of \eqref{eq:K2-candidate}.}
For the two $\mathbb A_\delta$-terms, the calculation  \eqref{eq:K2-A-constant-extension-short} already
gives the coefficients $\widetilde{\mathbb A}_{\Gamma,e}$ in degree
$-d_\delta$ before the shifts and shows there is no other contribution. 

For the $\widetilde{\mathbb B}_\delta$-term, put
$d_{\delta,+}:=\dim \overline{\mathcal{M}}_{h,\delta,+}$, and $d_{\delta,-}:=\dim \overline{\mathcal{M}}_{h,\delta,-}$, and let
$\mathbb V_{\delta,\pm}$ be the middle-cohomology variations on the dense
smooth loci of the two factors.  We have
\begin{equation}\label{eq:K2-W-product-formula-short}
\begin{aligned}
\IC_{\overline{S}_{\delta}}(\widetilde{\mathbb W}_\delta)
\simeq{}
\IC_{\overline{\mathcal{M}}_{h,\delta,+}}(\mathbb V_{\delta,+})
\boxtimes\Q_{\overline{\mathcal{M}}_{g-h,\delta,-}}[d_{\delta,-}] \oplus
\Q_{\overline{\mathcal{M}}_{h,\delta,+}}[d_{\delta,+}]
\boxtimes\IC_{\overline{\mathcal{M}}_{g-h,\delta,-}}(\mathbb V_{\delta,-}),
\end{aligned}
\end{equation}
and, since $\overline{\mathbb L}_\delta$ extends over $\overline{S}_{\delta}$,
\begin{equation}\label{eq:K2-B-product-formula-short}
\begin{aligned}
\IC_{\overline{S}_{\delta}}(\widetilde{\mathbb B}_\delta)
\simeq{}
\bigl(\IC_{\overline{S}_{\delta}}(\widetilde{\mathbb W}_\delta)
\otimes\overline{\mathbb L}_\delta\bigr) \oplus
\bigl(\overline{\mathbb L}_\delta\otimes
\IC_{\overline{S}_{\delta}}(\widetilde{\mathbb W}_\delta)\bigr).
\end{aligned}
\end{equation}
 Fix a bridge $e$ of type $\delta$ and a geometric point $x\in\widetilde S_\Gamma$.
At $y=r_{\Gamma,e}(x)\in\overline S_\delta$, using Lemma
\ref{lem:K2-IC-stalks}, together with
\eqref{eq:K2-W-product-formula-short}, shows that
$\IC_{\overline{S}_{\delta}}(\widetilde{\mathbb B}_\delta)$ is concentrated there in
cohomology degree $-d_\delta$.

The table described in the lemma follows. In degree $-d_n+2$, which corresponds to
$H^4(Y_C)$, only the last row contributes. Summing the contributions gives
\eqref{eq:divisor-two-edge-contribution}. Hence, we are done.
\end{proof}

\begin{proof}[\textbf{Proof of Theorem}~\ref{thm:level-two-comparison-map}]
Choose a decomposition-theorem splitting. We identify the summands successively by codimension.

\smallskip
\noindent\emph{Full support.}
Over $U_n$, relative K\"unneth and the blow-up formula give
\begin{equation}\label{eq:K2-smooth-table}
\begin{array}{c|c}
r&R^rF_{n,*}\Q|_{U_n}\\ \hline
0&\Q_{U_n}\\
1&\mathbb V_n^{\oplus2}\\
2&\mathbb V_n^{\otimes2}\oplus\Q_{U_n}(-1)^{\oplus(n+2)}\\
3&\mathbb V_n(-1)^{\oplus2}\\
4&\Q_{U_n}(-2).
\end{array}
\end{equation}
Their intermediate extensions are exactly the first two lines of
\eqref{eq:K2-candidate}.

\smallskip
\noindent\emph{Divisorial supports.}
Let $x=[C,p_1,\cdots, p_n]$ be a general point in a boundary divisor of $\overline{\mathcal{M}}_{g,n}$.  Since $C$ has one node, the
hypercohomology sequence of \eqref{eq:K2-contraction-triangle}, after
twisting by $(1)$, contains
\begin{equation}\label{eq:K2-one-node-exact-sequence-short}
\begin{aligned}
0\longrightarrow H^2(C\times C,\Q)(1)
&\longrightarrow H^2(Y_C,\Q)(1)
\longrightarrow\Q^{\oplus(n+1)}
\xrightarrow{\partial_C}H^3(C\times C,\Q)(1)\\
&\longrightarrow H^3(Y_C,\Q)(1)\longrightarrow0,
\end{aligned}
\end{equation}
and $H^r(C\times C,\Q)\to H^r(Y_C,\Q)$ is an isomorphism for
$r\ne2,3$.  The $n+1$ generators correspond to the $n$ diagonal marking
sections and the diagonal node. By
Lemma~\ref{lem:K2-fibers-supports}, we have $\partial_C=0$.

Suppose now that the node is nonseparating and put
$h:=\dim H^1(C,\Q)=2g-1$.  K\"unneth gives
\[
\bigl(\dim H^r(C\times C,\Q)\bigr)_{r=0}^4
=(1,2h,h^2+2,2h,1).
\]
Equation \eqref{eq:K2-one-node-exact-sequence-short} therefore gives
\[
\bigl(\dim H^r(Y_C,\Q)\bigr)_{r=0}^4
=(1,2h,h^2+n+3,2h,1).
\]
By Lemma~\ref{lem:K2-IC-stalks}, the full-support terms in
\eqref{eq:K2-smooth-table} have precisely these stalk dimensions. In particular, no nonseparating-divisor summand can occur. 

Now, fix a divisor $\Delta_{\delta}:=\Delta_{h,S}\in \mathcal I^{\mathrm{sep}}_{g,n}$. 

We have the two smooth families $\pi_{\delta,\pm}:\mathcal C_{\delta,\pm}\to \widetilde{S}_{\delta}$  appearing in the restriction of the universal family
\[
\mathcal C_\delta:=
\mathcal C_{\delta,+}
\mathop{\coprod}_{s_{\delta,+},\,\widetilde{S}_{\delta},\,s_{\delta,-}}
\mathcal C_{\delta,-},
\qquad
\pi:\mathcal C_\delta\longrightarrow \widetilde{S}_{\delta}.
\] 
Here, $s_{\delta,\pm}$ are the sections giving the last marked points respectively. 

Also, note, there is a  finite normalization morphism
\[
\nu:\mathcal C_{\delta,+}\amalg\mathcal C_{\delta,-}
\longrightarrow\mathcal C_\delta.
\]
If $s_\delta$ is the common image of the gluing sections, then
\begin{equation}\label{eq:K2-separating-normalization-sequence-short}
0\longrightarrow\Q_{\mathcal C_\delta}
\longrightarrow
\nu_*\Q_{\mathcal C_{\delta,+}\amalg\mathcal C_{\delta,-}}
\longrightarrow(s_\delta)_*\Q_{\widetilde{S}_{\delta}}
\longrightarrow 0.
\end{equation}
Apply $R^0\pi_*$ to the right morphism above. We get the surjection
\[
\Q_{\widetilde{S}_{\delta}}^{\oplus2}\longrightarrow\Q_{\widetilde{S}_{\delta}},
\qquad(a_+,a_-)\longmapsto a_+-a_-.
\]
The long exact sequence of
\eqref{eq:K2-separating-normalization-sequence-short}, followed in degree
two by relative trace, gives  $\operatorname{Aut}(\Gamma_{\delta})$-equivariant
isomorphisms
\begin{equation}\label{eq:K2-separating-normalization-cohomology-short}
R^1\pi_*\Q_{\mathcal C_\delta}\xrightarrow{\sim}\widetilde{\mathbb W}_\delta,
\qquad
R^2\pi_*\Q_{\mathcal C_\delta}(1)\xrightarrow{\sim}\widetilde{\mathbb E}_\delta.
\end{equation}

Let
\[
F:\mathcal Y_\delta:=\overline{\mathcal{M}}_{g,n+2}\times_{\overline{\mathcal{M}}_{g,n}}\widetilde{S}_{\delta}\to \widetilde{S}_{\delta},
\qquad
p:\mathcal C_\delta^{(2)}:=\mathcal C_\delta\times_{\widetilde{S}_{\delta}}\mathcal C_\delta\to \widetilde{S}_{\delta},
\]
and let
$\kappa_\delta:\mathcal Y_\delta\to
\mathcal C_\delta\times_{\widetilde{S}_{\delta}}\mathcal C_\delta$
be the two-point stabilization morphism.  Let $Z_\delta$ be the disjoint
union of the $n$ diagonal marking sections and the diagonal node section.
The relative unit and trace maps give the factor-exchange-equivariant
triangle
\begin{equation}\label{eq:K2-relative-contraction-triangle-delta-short}
\Q_{\mathcal C_\delta^{(2)}}
\longrightarrow R\kappa_{\delta,*}\Q_{\mathcal Y_\delta}
\longrightarrow\Q_{Z_\delta}(-1)[-2]
\xrightarrow{+1},
\end{equation}
whose formation commutes with base change on $\widetilde{S}_{\delta}$.  Applying $Rp_*$
and twisting by $(1)$ gives
\begin{equation}\label{eq:K2-relative-one-node-exact-sequence-short}
\begin{aligned}
0\longrightarrow R^2p_*\Q_{\mathcal C_\delta^{(2)}}(1)
&\longrightarrow R^2F_*\Q_{\mathcal Y_\delta}(1)
\longrightarrow\Q_{\widetilde{S}_{\delta}}^{\oplus(n+1)}
\xrightarrow{\partial_\delta}R^3p_*\Q_{\mathcal C_\delta^{(2)}}(1)\\
&\longrightarrow R^3F_*\Q_{\mathcal Y_\delta}(1)\longrightarrow0.
\end{aligned}
\end{equation}

Apply $\pi_*$ to \eqref{eq:K2-separating-normalization-sequence-short}. Pulling back to a $\C$-point $t\to \widetilde{S}_{\delta}$  gives 
\[
\Q^2\xrightarrow{(a_+,a_-)\mapsto a_+-a_-}\Q
\xrightarrow{\partial_{\nu,t}}H^1(C_t,\Q).
\]
The first map is surjective, so
$\eta_t:=\partial_{\nu,t}(1)=0$.  If
$\zeta_t:=\varepsilon_+-\varepsilon_-$, the calculation in the proof of
Lemma~\ref{lem:K2-fibers-supports} sends the node generator in
\eqref{eq:K2-relative-one-node-exact-sequence-short} to
$\eta_t\boxtimes\zeta_t+\zeta_t\boxtimes\eta_t=0$; each marking generator
also maps to zero.  Proper base change gives
$(\partial_\delta)_t=0$ for every $t$, and hence
$\partial_\delta=0$.  Thus, up to Tate twist, the degree-two
part becomes
\begin{equation}\label{eq:K2-relative-degree-two-short-exact}
0\longrightarrow R^2p_*\Q_{\mathcal C_\delta^{(2)}}
\longrightarrow R^2F_*\Q_{\mathcal Y_\delta}
\longrightarrow\Q_{\widetilde{S}_{\delta}}(-1)^{\oplus(n+1)}
\longrightarrow0.
\end{equation}
Relative K\"unneth and
\eqref{eq:K2-separating-normalization-cohomology-short} show that the outer
terms are polarizable variations of weight two. We would like to show that the middle term underlies a polarizable variation of Hodge structure of weight two, or equivalently, that $R^2F_* \mathbb{Q}_{\mathcal{Y}_{\delta}}[d_{\delta}]$ underlies a smooth pure Hodge module of weight $d_n+1$. Suffices to do so etale locally. Note, by \cite[Rem. 4.6]{Saito1990}, the standard constructible t-structure lifts to a t-structure on $D^b(MHM(-))$. Also, note that after shifting by $[d_{\delta}]$, the sequence above becomes a short exact sequence of Perverse sheaves (since all three are local systems). Because $Gr^W_{\bullet}$ is exact and by purity of the outer terms of \eqref{eq:K2-relative-degree-two-short-exact}, we have $\operatorname{Gr}^W_k R^2F_*\Q_{\mathcal Y_\delta}^H=0$ for $k\neq 2$. So, the middle term in \eqref{eq:K2-relative-degree-two-short-exact} underlies a polarizable variation of Hodge structure of weight two.

Now, we know that \eqref{eq:K2-relative-degree-two-short-exact} splits noncanonically in the category of equivariant polarizable VHS-es of weight
two.  Relative K\"unneth now gives
\begin{equation}\label{eq:K2-separating-fiber}
\begin{aligned}
R^2F_*\Q_{\mathcal Y_\delta}&\simeq
\widetilde{\mathbb W}_\delta^{\otimes2}
\oplus\widetilde{\mathbb E}_\delta(-1)^{\oplus2}
\oplus\Q_{\widetilde{S}_{\delta}}(-1)^{\oplus(n+1)},\\
R^3F_*\Q_{\mathcal Y_\delta}&\simeq
(\widetilde{\mathbb W}_\delta\otimes
 \widetilde{\mathbb E}_\delta)(-1)
\oplus
(\widetilde{\mathbb E}_\delta\otimes
 \widetilde{\mathbb W}_\delta)(-1),\\
R^4F_*\Q_{\mathcal Y_\delta}&\simeq
\widetilde{\mathbb E}_\delta^{\otimes2}(-2).
\end{aligned}
\end{equation}

Put $q:=\varepsilon_++\varepsilon_-$ and
$\ell:=\varepsilon_+-\varepsilon_-$.  Equivariantly,
$\widetilde{\mathbb E}_\delta=\Q_{\widetilde{S}_{\delta}} \cdot q\oplus\Q_{\widetilde{S}_{\delta}}\cdot \ell
\simeq\Q_{\widetilde{S}_{\delta}}\oplus\widetilde{\mathbb L}_\delta$.  The proof of
Lemma~\ref{lem:K2-IC-stalks} (ii) gives the derived restrictions
\begin{equation}\label{eq:K2-separating-derived-restrictions-short}
(\xi_\delta^\circ)^*(P_n|_{\Delta_\delta^\circ})
\simeq\widetilde{\mathbb W}_\delta[d_n],
\qquad
(\xi_\delta^\circ)^*(Q_n|_{\Delta_\delta^\circ})
\simeq\widetilde{\mathbb W}_\delta^{\otimes2}[d_n].
\end{equation}
Thus the full-support contributions, after restricting, in degrees $2,3,4$ are
\begin{equation}\label{eq:K2-separating-full-support-table-short}
\begin{array}{c|c}
r&\text{full-support contribution to }R^rF_*\Q\\ \hline
2&\widetilde{\mathbb W}_\delta^{\otimes2}
   \oplus\Q(-1)^{\oplus(n+2)},\\
3&\widetilde{\mathbb W}_\delta(-1)^{\oplus2},\\
4&\Q(-2).
\end{array}
\end{equation}

Expanding
$\widetilde{\mathbb E}_\delta\simeq
\Q_{\widetilde{S}_{\delta}}\oplus\widetilde{\mathbb L}_\delta$ gives
\begin{align*}
\widetilde{\mathbb E}_\delta^{\oplus2}\oplus\Q_{\widetilde{S}_{\delta}}^{\oplus(n+1)}
&\simeq\Q_{\widetilde{S}_{\delta}}^{\oplus(n+2)}\oplus\widetilde{\mathbb A}_\delta,\\
(\widetilde{\mathbb W}_\delta\otimes\widetilde{\mathbb E}_\delta)
\oplus(\widetilde{\mathbb E}_\delta\otimes\widetilde{\mathbb W}_\delta)
&\simeq\widetilde{\mathbb W}_\delta^{\oplus2}
\oplus\widetilde{\mathbb B}_\delta,\\
\widetilde{\mathbb E}_\delta^{\otimes2}
&\simeq\Q_{\widetilde{S}_{\delta}}\oplus\widetilde{\mathbb A}_\delta.
\end{align*}
Consequently, the comparison of
\eqref{eq:K2-separating-fiber} with
\eqref{eq:K2-separating-full-support-table-short} give
\begin{align*}
R^2F_*\Q_{\mathcal Y_\delta}
&\simeq
\bigl(\widetilde{\mathbb W}_\delta^{\otimes2}
\oplus\Q_{\widetilde{S}_{\delta}}(-1)^{\oplus(n+2)}\bigr)
\oplus\widetilde{\mathbb A}_\delta(-1),\\
R^3F_*\Q_{\mathcal Y_\delta}
&\simeq\widetilde{\mathbb W}_\delta(-1)^{\oplus2}
\oplus\widetilde{\mathbb B}_\delta(-1),\\
R^4F_*\Q_{\mathcal Y_\delta}
&\simeq\Q_{\widetilde{S}_{\delta}}(-2)\oplus\widetilde{\mathbb A}_\delta(-2).
\end{align*}
These decompositions are equivariant.  Thus,
\[
\begin{array}{c|c|c}
r&a&\text{divisor-supported summand}\\ \hline
2&-1&\IC_{\Delta_\delta}(\mathbb A_\delta)(-1)[1],\\
3&0&\IC_{\Delta_\delta}(\mathbb B_\delta)(-1),\\
4&1&\IC_{\Delta_\delta}(\mathbb A_\delta)(-2)[-1].
\end{array}
\]
This proves the divisor-supported terms of $F_{n,+}\Q^H_{\overline{\mathcal{M}}_{g,n+2}}[d_n+2]$ are as stated in \eqref{eq:K2-candidate}.

\smallskip
\noindent\emph{Codimension two supports.} Fix $\Gamma$ with $e=|E(\Gamma)|=2.$ 
Here the support estimate forces perverse degree zero, and for a term $\mathbb{V}_{\Gamma}[d_{S_{\Gamma}}]$ supported on $S_{\Gamma}$,  
\eqref{eq:K2-support-fiber-degree} places the fiber $\mathbb{V}_{\Gamma,[C]}$ at the point $[C]$ inside
$H^4(Y_C)$.  Pull back to $\widetilde S_\Gamma$ and twist by $(2)$. Re-doing the proof of
\eqref{eq:K2-top-fiber} in a relative setting gives  $R^4F_{n,*}(\mathbb{Q})|_{\widetilde{\mathcal{S}}_{\Gamma}}\simeq \widetilde{\mathbb E}_\Gamma^{\otimes2}$.  The already determined full-support terms, after being restricted to the chosen codimension two stratum $\cS_{\Gamma}$, contribute
\[
\Q_{\widetilde{S}_{\Gamma}}\oplus\widetilde W_\Gamma^{\oplus2}.
\]
In particular, the term $Q_n$ does not contribute anything by Lemma~\ref{lem:K2-IC-stalks}(iii).
By Lemma~\ref{lem:K2-two-edge-restrictions}, we can identify the divisorial summands'
contribution with
\[
\widetilde{\mathbb A}^{\mathrm{div}}_\Gamma:=
\bigoplus_{e\in\operatorname{Br}(\Gamma)}
\widetilde{\mathbb A}_{\Gamma,e}.
\]
If $\widetilde{\mathbb R}_\Gamma$ is the residual coefficient, the
decomposition in this cohomological degree gives
\[
[\widetilde{\mathbb E}_\Gamma^{\otimes2}]
=[\Q_{\widetilde{S}_{\Gamma}}]+2[\widetilde W_\Gamma]
+[\widetilde{\mathbb A}^{\mathrm{div}}_\Gamma]
+[\widetilde{\mathbb R}_\Gamma].
\]
Hence
\begin{equation}\label{eq:K2-residual-class}
[\widetilde{\mathbb R}_\Gamma]=
[\widetilde{\mathbb E}_\Gamma^{\otimes2}]-[\Q_{\widetilde{S}_{\Gamma}}]
-2[\widetilde W_\Gamma]
-[\widetilde{\mathbb A}^{\mathrm{div}}_\Gamma]
\end{equation}
in the Grothendieck group of (semisimple)
$\operatorname{Aut}(\Gamma)$-equivariant polarisable VHS-es.

There are four graph types.  If $\Gamma$ is a two-edge tree with edges
$e,f$, then $\widetilde W_\Gamma=0$, and expanding the right side of
\eqref{eq:K2-residual-class} gives
\[
\widetilde{\mathbb R}_\Gamma\simeq
(\widetilde{\mathbb L}_{\Gamma,e}\otimes
 \widetilde{\mathbb L}_{\Gamma,f})
\oplus
(\widetilde{\mathbb L}_{\Gamma,f}\otimes
 \widetilde{\mathbb L}_{\Gamma,e})
=\widetilde{\mathbb T}_\Gamma.
\]
If $\Gamma$ is a banana graph, then it has no separating edges and
\[
\widetilde{\mathbb E}_\Gamma=\Q_{\widetilde{S}_{\Gamma}} \cdot q\oplus\widetilde{\mathbb L}_\Gamma,
\qquad
\widetilde W_\Gamma\simeq\widetilde{\mathbb L}_\Gamma;
\]
thus \eqref{eq:K2-residual-class} gives
$\widetilde{\mathbb R}_\Gamma\simeq
\widetilde{\mathbb L}_\Gamma^{\otimes2}$.

For $\Gamma$ having a separating edge and a self-loop,
$\widetilde{\mathbb E}_\Gamma=\Q_{\widetilde{S}_{\Gamma}} \cdot q\oplus
\widetilde{\mathbb L}_{\Gamma,e}$,
$\widetilde W_\Gamma=0$, and
$[\widetilde{\mathbb A}_{\Gamma,e}]
=[\widetilde{\mathbb E}_\Gamma^{\otimes2}]-[\Q_{\widetilde{S}_{\Gamma}}]$, so the residual local system $\widetilde{\mathbb{R}}_{\Gamma}$ is
zero. 

For $\Gamma$ with one vertex with two self-loops,
$\widetilde{\mathbb E}_\Gamma=\Q_{\widetilde{S}_{\Gamma}} \cdot q$, there are no separating edges, and the residual local system is again zero.

All these local systems have Hodge type $(0,0)$.
In a semisimple category, equality of Grothendieck classes gives non-canonical isomorphisms.  

Thus, we obtain the last two lines of \eqref{eq:K2-candidate}; Lemma~\ref{lem:K2-fibers-supports} excludes every other support and perverse degree.
\end{proof}

\section{Every boundary stratum eventually occurs}

We first isolate the main input \cite[Prop.~3.2 and Cor.~3.5]{JuteauMautnerWilliamson2014Parity} (or, more abstractly, \cite[Lem.~4.1.3 and its proof]{deCataldoMigliorini2005HodgeTheoryAlgebraicMaps}).

\begin{lem}[Cycle criterion]\label{lem:cycle-criterion}
Let $p:X\to B$ be projective surjective, with $X$ smooth of dimension $2r$, and let
$0\in B$.  Assume that
$F\subset p^{-1}(0)$ is smooth, proper, and of dimension $r$.  If
\[
\deg c_r(N_{F/X})\ne0,
\]
then ${}^p\!\mathcal H^0(Rp_*\Q_X[2r])$ has a nonzero summand supported at
$0$.
\end{lem}

\begin{proof}
Let $i:\{0\}\hookrightarrow B$ and put $X_0:=p^{-1}(0)$.  By
\cite[Prop.~3.2 and Cor.~3.5]{JuteauMautnerWilliamson2014Parity}, the
dimension of the image of the morphism
\[
\theta: H^0\!\left(i^!Rp_*\Q_X[2r]\right)
\longrightarrow H^0\!\left(i^*Rp_*\Q_X[2r]\right)
\]
is the multiplicity of the origin-supported summand of
$Rp_*\Q_X[2r]$.  Proper base change identifies the
morphism above with
\[
\theta_0:H^{2r}_{X_0}(X,\Q)\longrightarrow H^{2r}(X_0,\Q).
\]
Let $u_F\in H^{2r}_F(X,\Q)$ be the Thom class, let
$\widetilde u_F\in H^{2r}_{X_0}(X,\Q)$ be the induced class given by $q:F\hookrightarrow X_0$. Recall that the restriction of the Thom class to the zero
section (where here we realize an analytic neighborhood of $F$ as a neighborhood in its normal bundle) is the Euler class. Hence
\[
q^*\theta_0(\widetilde u_F)=e(N_{F/X})=c_r(N_{F/X}).
\]
Pairing with $[F]$ gives
$\langle q^*\theta_0(\widetilde u_F),[F]\rangle
=\deg c_r(N_{F/X})\ne0$.  Thus $\theta_0\ne0$, so $i_*\Q$ is a direct summand of $Rp_*\Q_X[2r]$.
Applying ${}^p\!\mathcal H^0$ to this splitting gives the assertion,
since ${}^p\!\mathcal H^0(i_*\Q)=i_*\Q$.
\end{proof}

\begin{dfn}[Normally nonsingular inclusion]
\label{def:stratified-normally-nonsingular}
Let $M=(M, \{S_{\alpha}\}_{\alpha})$ be a complex manifold with a chosen Whitney-stratification. Let $k:B\hookrightarrow M$ be a smooth submanifold of (complex) codimension $c$, with the induced stratification coming by intersecting the strata with $B$.  The inclusion $k$ is \emph{normally nonsingular with respect
to the chosen stratification} if some analytic neighborhood $N$ of $B$ admits
a retraction $\pi:N\to B$ with the following property.  Each $b\in B$
has an open neighborhood $D\subset B$ and a stratum-preserving
homeomorphism
\[
\pi^{-1}(D)\simeq D\times\C^c
\]
which identifies $\pi$ with the first projection and $D$ with
$D\times\{0\}$.  The strata on the product should be $A\times\C^c$ for the induced
strata $A$ of $D$.  See
\cite[\S3.5, before Lemma 3.5.4]{deCataldoMigliorini2005HodgeTheoryAlgebraicMaps}.
\end{dfn}

\begin{teo}
\label{main-thm-strata}
Let $\Gamma$ be a stable graph of type $(g,n)$.  Then
$\overline{\mathcal S}_\Gamma$ occurs as a strict support for
\[
f_{g,m,n}:\Mbar_{g,m}\longrightarrow\Mbar_{g,n}
\]
whenever $m\ge n+3|E(\Gamma)|$.
\end{teo}

\begin{proof}
Put $r=|E(\Gamma)|$, $s=\dim\mathcal S_\Gamma=3g-3+n-r$, and first take
$m=n+3r$.  For $r=0$ the map at this level is the identity.  Suppose
$r>0$, and write $f:X=\Mbar_{g,n+3r}\to Y=\Mbar_{g,n}$ and
$K=Rf_*\Q_X[\dim X]$.

Choose an irreducible smooth affine \'etale chart $a:V\to Y$ so that the fiber product $V\times_Y \cS_{\Gamma}\neq \emptyset$. Let $f_V:X_V=X\times_Y V\to V$.  Pull the stable-graph stratifications for $f$ back to
$X_V$ and $V$, taking connected components of the inverse images of the
strata.  As the map $a$ is \'etale, this induced stratification is a Whitney stratification
for $f_V$.  Let $U$ be a connected component of $a^{-1}(\mathcal S_\Gamma)$.
Then $\dim U=s$.  The restriction $a|_U$ is \'etale with open dense
image in $\mathcal S_\Gamma$.  Choose a general point $u\in U$ and put $x=a(u)$.

Take a smooth algebraic normal slice $k:(B,0)\hookrightarrow(V,u)$
to the stratum $U$ at $u$:  The slice has dimension $r$, meets $U$
only at $u$ locally, and satisfies
\[
T_uV=T_uU\oplus d_0k(T_0B).
\]
  The inclusion $ B \hookrightarrow V$ is normally nonsingular in the sense of Definition~\ref{def:stratified-normally-nonsingular}.
For each $e\in E(\Gamma)$, let $t_e$ be a local analytic smoothing
parameter around $u$ for the corresponding node.  The differentials $d_ut_e$
form a basis of $(T_uV/T_uU)^\vee$
\cite[Thm.~5.1(c) and Thm.~7.6]{Schmitt2020}.  Hence
$(t_e\circ k)_{e\in E(\Gamma)}$ is a system of analytic coordinates
on $B$ at $0$.

Put $X_B=X_V\times_V B$ and let $f_B:X_B\to B$ be the projection.
For $v\in f_V^{-1}(u)$, the source stratum through $v$ maps submersively
to $U$.  Hence $df_{V,v}(T_vX_V)$ contains $T_uU$, so
\[
df_{V,v}(T_vX_V)+dk_0(T_0B)=T_uV .
\]
It follows that $X_B$ is smooth of dimension $\dim X-s=4r$ along
$f_B^{-1}(0)$.  Since $f_B$ is proper, we may shrink $B$ about $0$
so that $X_B$ is smooth throughout.  Proper base change gives
\begin{equation}\label{eq:normal-slice-base-change}
k^*a^*K[-s]\simeq Rf_{B,*}\Q_{X_B}[4r]=:K_B .
\end{equation}

Let $W=U\times_{\mathcal S_\Gamma}\widetilde{\mathcal S}_\Gamma\to U$, it is an \'etale cover that factors through $\widetilde{\xi}_{\Gamma}:\widetilde{\mathcal{S}}_{\Gamma}\to \mathcal{S}_{\Gamma}$.  Write $h:W\to V$ for its composite with
$U\hookrightarrow V$ and choose $w\in W$ over $u$.  Let $\pi_W:\mathcal C_W\to W$ be the pullback of the universal
$n$-pointed stable curve along $a\circ h:W\to\Mbar_{g,n}$.
For each $v\in V(\Gamma)$, let $\pi_v:\mathcal C_v\to W$ be the smooth
family whose fiber is the normalization of the component labelled by $v$.
Their disjoint union gives the simultaneous normalization
\[
\nu_W:\widetilde{\mathcal C}_W
      :=\coprod_{v\in V(\Gamma)}\mathcal C_v
      \longrightarrow \mathcal C_W
\]
\cite[Prop.~6.34, diagram~(132)]{Schmitt2020}.
For each edge $e$, order its two half-edges and denote their incident
vertices by $v_e^+$ and $v_e^-$.  The half-edges determine sections $q_e^\pm:W\to\mathcal C_{v_e^\pm}$, and
$\nu_W\circ q_e^+=\nu_W\circ q_e^-$ is the node section indexed by $e$.
(Caution: For a loop, both sections lie on the same $\mathcal C_v$).

Choose an ordering $e_1,\ldots,e_r$ of $E(\Gamma)$.  Assign to $e_i$ the
three forgotten labels $p_{e_i,j}:=n+3(i-1)+j$ for $1\le j\le 3$.
Thus
\[
P_{e_i}:=\{p_{e_i,1},p_{e_i,2},p_{e_i,3}\}
        =\{n+3i-2,n+3i-1,n+3i\},\qquad
\bigsqcup_{i=1}^r P_{e_i}=\{n+1,\ldots,n+3r\}.
\]
Set
\[
G_e:=\Mbar_{0,\{a_e,b_e\}\cup P_e},\qquad
G:=\prod_{e\in E(\Gamma)}G_e .
\]

Put $Z=W\times G$ and $F_\Gamma=\{w\}\times G$.  Let
$p:Z\to W$ and $p_e:Z\to G_e$ be the projections.  Write
\[
\nu:=p^*\nu_W:
\widetilde{C}:=p^*\widetilde{\mathcal C}_W\longrightarrow C:=p^*\mathcal C_W,
\]
and let $\pi_e:R_e\to Z$ be the pullback along $p_e$ of the universal family of
five-pointed genus zero curves $\mathcal{F}_e\to G_e$.  We use the same notation for the
pulled-back sections.

Set $R=\coprod_e R_e$ and $A=\coprod_e(Z_e^+\amalg Z_e^-)$, where
$Z_e^+$ and $Z_e^-$ are copies of $Z$ indexed by the two half-edges of
$e$.  Form the pushout over $Z$ along the indicated sections
\cite[proof of Prop.~4.15]{Schmitt2020}:
\[
\begin{array}{ccc}
 A & \xrightarrow{\ q\ } & \widetilde{C}\\
 {\scriptstyle t}\big\downarrow && \big\downarrow{\scriptstyle j_{\widetilde{C}}}\\
 R & \xrightarrow{\ j_R\ } & D
\end{array}
\qquad\qquad
\begin{array}{c|cc}
 & Z_e^+ & Z_e^-\\ \hline
 q & q_e^+ & q_e^-\\
 t & a_e   & b_e
\end{array}
\]

We have collected almost all of the data thus far in the following diagram

\[
\begin{tikzcd}[
  row sep=2.6em,
  column sep=1.8em,
  cells={nodes={inner sep=2pt}}
]
A \arrow[rrr, "t", hook] \arrow[d, "q"', hook]
  & 
  & 
  & R=\coprod_e R_e
  & R_e \arrow[l, hook] \arrow[ld] \arrow[rd]
  & 
\\
\widetilde C \arrow[r, "\nu"] \arrow[d]
  & C \arrow[d] \arrow[rr, bend left=25]
  & F_\Gamma \arrow[r, hook] \arrow[d]
  & Z \arrow[r, "pr_G"] \arrow[d, "pr_W"']
      \arrow[rd, "p_e"]
  & G \arrow[d, "pr_e"]
  & \mathcal F_e \arrow[ld]
\\
\widetilde{\mathcal C}_W \arrow[r, "\nu_W"']
  & \mathcal C_W \arrow[rr, bend right=25]
  & w \arrow[r, hook]
  & W
  & G_e
  &
\end{tikzcd}
\]

The original $n$ markings on $\widetilde{C}$ and the markings $P_e$ on the $R_e$
make $D\to Z$ a stable $(n+3r)$-pointed curve.  Let $\eta:Z\to X$
be the induced classifying map.

For each $e$, let $\delta_e:=\nu q_e^+=\nu q_e^-:Z\to C$ be the
node section.  The maps $\nu:\widetilde{C}\to C$ and $\delta_e\pi_e:R_e\to C$
agree on both attaching sections.  The pushout therefore gives a unique
$Z$-morphism $\rho:D\to C$ satisfying
\[
\rho j_{\widetilde{C}}=\nu,\qquad
(\rho j_R)|_{R_e}=\delta_e\pi_e
\quad\text{for every }e.
\]
After forgetting the markings in the $P_e$, each inserted rational
tree $R_e$ has only its two attaching points retained.  Stabilization
contracts these trees to the corresponding nodes, recovering $C$.
Thus $\rho$ is the stabilization contraction, and uniqueness in families
\cite[proof of Prop.~4.25]{Schmitt2020} gives, up to a 2-natural transformation, a commutative diagram

\[
\begin{tikzcd}
Z \arrow[rr, "\eta"] \arrow[d, "p"] &                  & X \arrow[d, "f"] \\
W \arrow[r, "h"]                    & V \arrow[r, "a"] & Y               
\end{tikzcd}
\]

Hence, we obtain
\[
\xi':
Z\longrightarrow X\times_Y V=X_V
\]
is a morphism satisfying
\[
\operatorname{pr}_X\circ\xi'=\eta,
\qquad
f_V\circ\xi'=h\circ p=h\circ\operatorname{pr}_W.
\]

We now relate the map $\xi'$ to a certain clutching morphism.
Recall, $\widetilde{\mathcal S}_\Gamma\to\mathcal S_\Gamma$
is finite \'etale.

The projection $\ell:W\to\widetilde{\mathcal S}_\Gamma$ is
\'etale, being the base change of $U\to\mathcal S_\Gamma$.

Let $\widehat\Gamma$ be obtained from $\Gamma$ by subdividing the edges of $\Gamma$ and for the new vertex appearing on the what used to be the edge $e\in E(\Gamma)$, attach the three legs corresponding to the markings in $P_e$.
Its clutching morphism is
\[
\zeta_{\widehat \Gamma}:\mathcal P:=\widetilde{\mathcal S}_\Gamma\times G \longrightarrow X.
\]

The morphism $\theta=\ell\times\operatorname{id}_G:
Z\longrightarrow\widetilde{\mathcal S}_\Gamma\times G$ is \'etale. It follows easily that there is a  $2$-isomorphism
$\zeta_{\widehat \Gamma}\circ \theta\Rightarrow\eta$. Form the $2$-Cartesian square
\[
\begin{tikzcd}
\mathcal P_V:=\mathcal P\times_X X_V
  \arrow[r, "\zeta_V"] \arrow[d, "\tau"']
& X_V \arrow[d, "\operatorname{pr}_X"]\\
\mathcal P \arrow[r, "\zeta_{\widehat \Gamma}"']
& X .
\end{tikzcd}
\]
Since $\operatorname{pr}_X\xi'=\eta$, the preceding $2$-isomorphism
defines a lift $\theta_V:Z\to\mathcal P_V$ with
\[
\tau\theta_V=\theta,
\qquad
\zeta_V\theta_V=\xi'.
\]
The map $\theta_V$ is \'etale: its graph
$Z\to Z\times_{\mathcal P}\mathcal P_V$ is an open immersion
because $\tau$ is \'etale, and the projection
$Z\times_{\mathcal P}\mathcal P_V\to\mathcal P_V$
is \'etale because $\theta$ is \'etale.
Thus $\xi'=\zeta_V\theta_V$ is unramified.
It also easily follows that
\[
N_{\xi'}\simeq\theta_V^*N_{\zeta_V}
\simeq\theta^*N_{\zeta_{\widehat \Gamma}}.
\]
 The restriction of $\xi'$ to
$F_\Gamma$ factors through $X_u=f_B^{-1}(0)$.  The resulting map
$F_\Gamma\to X_u$ is unramified, since it further composes with $X_u\hookrightarrow X_V$ to give the unramified map
$F_\Gamma\hookrightarrow Z\xrightarrow{\xi}X_V$. It is easy to see that $\kappa_u:F_\Gamma\to X_u$ is injective on geometric
points.  Since $F_\Gamma$ is proper and $X_u$ is separated, $F_\Gamma\to X_u$
is proper.  It is therefore a closed immersion
\cite[Tags \textup{03MU} and \textup{05W8}]{stacks-project}.
Its composite $\kappa:F_\Gamma\hookrightarrow X_B$ is a regular immersion
because both spaces are smooth.

Let $r:F_\Gamma\hookrightarrow Z$ and $i:X_B\hookrightarrow X_V$ be the
inclusions.  At $z=(w,t)\in F_\Gamma$, put $y=\kappa(z)$. By the assumed transversalities,
\[
T_{i(y)}X_V\xrightarrow{\,df_V\,}T_uV/dk_0(T_0B)
\]
has kernel $di(T_yX_B)$.  Its composite with $d\xi'_z$ on
$T_wW\oplus0\subset T_zZ$ is an isomorphism, since
$f_V\circ\xi'=h\circ\operatorname{pr}_W$ and
$dh_w$ identifies $T_wW$ with the complement $T_uU$ of $dk_0(T_0B)$.
Thus
\[
T_{i(y)}X_V=di(T_yX_B)\oplus d\xi'_z(T_wW\oplus0).
\]
Since $i\circ\kappa=\xi'\circ r$, the remaining summand
$0\oplus T_tG$ of $T_zZ$ maps to $di(d\kappa(T_zF_\Gamma))$.
Taking quotients therefore gives the bundle isomorphism
\[
N_{F_\Gamma/X_B}\xrightarrow{\sim}r^*N_{\xi'},
\qquad [v]\longmapsto[di(v)].
\]

For a marking $q$, write $L_q$ for its cotangent line and $\psi_q=c_1(L_q)$.
The normal-bundle formula \cite[Fact~6.30]{Schmitt2020} gives
\[
N_\xi\simeq\bigoplus_{e\in E(\Gamma)}
\left(L_{q_e^+}^{\vee}\otimes L_{a_e}^{\vee}
\oplus L_{b_e}^{\vee}\otimes L_{q_e^-}^{\vee}\right).
\]
The lines $L_{q_e^\pm}$ are constant on $F_\Gamma$.  Consequently
\begin{equation}\label{eq:normal-bundle-bridge-cycle}
c(N_{F_\Gamma/X_B})=
\prod_{e\in E(\Gamma)}(1-\psi_{a_e})(1-\psi_{b_e}),
\qquad
c_{2r}(N_{F_\Gamma/X_B})=
\prod_e\psi_{a_e}\psi_{b_e}.
\end{equation}
The genus-zero formula
\cite[Lem.~2.5]{Sharma2019PsiHassett} gives
$\int_{\overline M_{0,5}}\psi_a\psi_b=2$, and therefore
\[
\deg c_{2r}(N_{F_\Gamma/X_B})=2^r\ne0.
\]
Since $\dim F_\Gamma=2r$ and $\dim X_B=4r$,
Lemma~\ref{lem:cycle-criterion} gives a point-supported direct summand
of ${}^p\!\mathcal H^0(K_B)$ at $0$.

Now, we  relate the support of $K_B$ to that of $K$. Let $i_0:0\to B$ and $i_x:x\to Y$ denote the chosen
geometric points of $B$ and $Y$. The (shifted) restriction $k^*[-s]$ is perverse
$t$-exact on complexes that are constructible with respect to the chosen stratification beforehand
\cite[Rem.~3.5.1 and Lem.~4.3.8]{deCataldoMigliorini2005HodgeTheoryAlgebraicMaps}.
By Equation \eqref{eq:normal-slice-base-change},
\[
0\ne H^0\!\left(i_0^*\,{}^p\!\mathcal H^0 K_B\right)
\simeq H^{-s}\!\left(i_x^*\,{}^p\!\mathcal H^0 K\right).
\]
Now, we show that such a non-zero contribution can only come from a summand supported at the origin. Consider a summand $\IC_D(L)$ in $^p\mathcal H ^0 K$.
If $\dim D>s$, the strict support bound for the intersection complex gives
$\dim\operatorname{Supp}\mathcal H^{-s}(\IC_D(L))<s$
\cite[\S3.8, p.~717]{deCataldoMigliorini2005HodgeTheoryAlgebraicMaps}.
Hence such a summand contributes nothing at a general point of
$\mathcal S_\Gamma$.  A support $D$ which does not contain
$\mathcal S_\Gamma$ cannot contribute anything at a general point of $\cS_{\Gamma}$.  Those two facts, force $D=\overline{\mathcal S}_\Gamma$. Hence, we are done with the case $m=n+3|E(\Gamma)|.$

Finally, put $K_m=Rf_{g,m,n,*}\Q[3g-3+m]$.  The shifted constant summand
in the universal-curve decomposition for $f_{g,m+1,m}$ gives $K_m[1]$
as a direct summand of $K_{m+1}$.  Thus every strict
support at level $m$ also occurs at level $m+1$. Hence, we are done.
\end{proof}

\appendix

\section{The stack-theoretic decomposition input}
\label{app: Decomposition Theorem for stacks}
We record the two stack-theoretic statements underlying
Theorem~\ref{thm:stack-decomposition}.

\begin{lem}[Schematic morphisms to quotient stacks]
\label{lem:appendix-quotient-presentation}
Let $f:\mathcal X\to[P/G]$ be a projective schematic morphism, where
$G$ is a complex affine algebraic group and $P$ is a scheme.  Then
$X_P:=\mathcal X\times_{[P/G]}P$ is a scheme with a natural $G$-action,
the base change $f_P:X_P\to P$ is projective and $G$-equivariant, and the
canonical morphism $[X_P/G]\to\mathcal{X}$ is an isomorphism.
\end{lem}

\begin{proof}
We only roughly sketch the proof. Pull back the morphism $P\to[P/G]$ to $P$. This gives a Cartesian square. Form fiber products of that square and the morphism $f.$ Looking at the maps and at universal properties gives
$G\times X_P\simeq X_P\times_{\mathcal X}X_P$, compatibly with the two
projections. One can show that $\mathcal X$ then becomes $[X_P/G]$ and that $f_P$ is projective, equivariant, and that it is the base change of $f$.
\end{proof}

Write $D_G^b(X)$ for Achar's bounded derived category of
$G$-equivariant mixed Hodge modules on $X$.
\begin{teo}[Equivariant decomposition theorem, \cite{tubach_2024,DavisonBPS}]
\label{thm:appendix-equivariant-decomposition}
Let $f:X\to Y$ be a $G$-equivariant morphism of smooth complex
$G$-schemes such that $[X/G]\to[Y/G]$ is projective.  If
$M\in D_G^b(X)$ is semisimple pure of equivariant weight $w$, then
\[
f_+M\simeq\bigoplus_i\mathcal H^i(f_+M)[-i],
\]
and each $\mathcal H^i(f_+M)$ is semisimple pure of equivariant weight
$w+i$.
\end{teo}

\begin{proof}
We use the free resolutions of \cite{BernsteinLunts1994}, as in the proof of
\cite[Thm.~2.1]{DavisonBPS}. Put $K=f_+M$. Choose a free $G$-resolution
$U\to Y$ that is sufficiently acyclic so that for $I$ an interval containing the cohomological range of $K$, the functor $D_G^I(MHM(Y)) \to D^I(MHM(U/G))$ is fully faithful
(see both \cite[Lem.~8.1]{achar_2013} and \cite[proof of Prop.~4.5.1]{tubach_2024}). Let $V=X\times_Y U$. The induced map $\bar f:V/G\to U/G$ is projective
by base change.

Write $M_V$ and $K_U$ for the corresponding complexes on $V/G$ and
$U/G$, using the shifts for which restriction is $t$-exact. Proper base change gives
$K_U\simeq\bar f_+M_V$. Saito's theorem splits $K_U$ into its shifted
cohomology objects. By $t$-exactness the two sides are the restrictions
of $K$ and $\bigoplus_i\mathcal H^i(K)[-i]$.
Full faithfulness lifts the isomorphism and its inverse. To see
semisimplicity, take a subobject of $\mathcal H^i(K)$. Its inclusion
splits on $U/G$ by Saito's theorem, and its retraction lifts because this subobject can be realized by an idempotent.

Finally, let $\delta=\dim(U/G)-\dim Y=\dim(V/G)-\dim X$. The weight of $M_V$  is $w+\delta$. Hence
$\mathcal H^i(\bar f_+M_V)$ has weight $w+\delta+i$. So,
$\mathcal H^i(K)$  has weight $w+i$.
\end{proof}

For finite-type complex
Deligne--Mumford stacks, Tubach's formalism gives the purity, splitting, and
semisimplicity used in Theorem~\ref{thm:stack-decomposition}; see its proof
in Section~\ref{sec:generalities}.

\section{Interpretations of the section-class morphism}
\label{app:ell-interpretations}
Let $X$ be a smooth complex variety of pure dimension $d$. The first Chern class of a line bundle with a choice of a Cartier divisor
$(L,D)$ on $X$ induces a morphism 
\[
 \ell=c_1^H(L):\mathbb Q_X^H\longrightarrow
                  \mathbb Q_X^H(1)[2].
\]
Note that we are abusing notation as $\ell$ does not depend on the choice of the divisor (\cite[(2.1.1)-(2.1.2)]{Saito01}). Suppose $L=\mathcal O_X(D)$ for a smooth effective divisor
$i:D\hookrightarrow X$. We describe $\ell$ in terms of $i$ and identify
its images in rational cohomology and in the filtered de Rham complex.

\begin{rem} In our genus zero application of the sections below, the reader should set $B:=\overline M_{0,r}$, and
$X:=\overline M_{0,r+1}$, and $d:=r-2$, with $r\geq3$.
The map $\pi:X\to B$ will be the forgetful map forgetting the last marking. The section $s_1:B\hookrightarrow X$ corresponding to the first marking identifies $B$ with the smooth boundary divisor $D=S_1$ corresponding to the partition $\{1,r+1\}\sqcup\{2,\ldots,r\}$. Under this identification, $i:=s_1$.
\end{rem}

\begin{rem}    
 Restriction, duality, and Gysin morphisms with
these conventions are discussed in
\cite[\S\S1.2--1.4]{EllSaito1989}.
\end{rem}

\subsection{Adjunction, purity, and the cycle morphism}
\label{app:ell-adjunction}

The unit of $(i^*,i_+)$ gives a global morphism
\[
 \eta:\mathbb Q_X^H\longrightarrow i_+i^*\mathbb Q_X^H
                         =i_+\mathbb Q_D^H.
\]

Recall that $i^!=\mathbb D_D i^*\mathbb D_X$ and that, on a smooth
$e$-dimensional variety $Y$, one has
$\mathbb D_Y\mathbb Q_Y^H\simeq\mathbb Q_Y^H(e)[2e]$
\cite[\S\S1.2--1.4]{EllSaito1989}. Since $\dim D=d-1$, these identities give
\[
 i^!\mathbb Q_X^H
 \simeq\mathbb D_D\bigl(\mathbb Q_D^H(d)[2d]\bigr)
 \simeq\bigl(\mathbb D_D\mathbb Q_D^H\bigr)(-d)[-2d]
 \simeq\mathbb Q_D^H(-1)[-2].
\]
Using this identification, define
\[
 g:i_+\mathbb Q_D^H
   \xrightarrow{\ \sim\ }i_+i^!\mathbb Q_X^H(1)[2]
   \xrightarrow{\ \epsilon\ }\mathbb Q_X^H(1)[2],
\]
where $\epsilon$ is the counit of $(i_+,i^!)$; here $i_+=i_!$
because $i$ is proper. Then
\begin{equation}\label{eq:app-ell-restriction-gysin}
 \ell=g\circ\eta.
\end{equation}

Additionally, one can also recover $g$ directly from $\eta$. More precisely, one can check that $g=\mathbb{D}_X (\eta) (1-d)[2-2d]$.
To see this, we note the following:

Since $i$ is proper,
$\mathbb D_X i_+\simeq i_+\mathbb D_D$. We have
\[
 \mathbb D_X\eta:\;
 i_+\mathbb Q_D^H(d-1)[2d-2]\longrightarrow\mathbb Q_X^H(d)[2d].
\]
Twisting by $(1-d)$ and shifting by $[2-2d]$ gives a map
$i_+\mathbb Q_D^H\to\mathbb Q_X^H(1)[2]$. While we will not go into full detail, to identify the morphism, one uses that
$\eta$ corresponds to $\mathrm{id}_{\mathbb Q_D^H}$ under
$i^*\dashv i_+$, and that duality takes this adjunction to $i_+\dashv i^!$.
Formula \eqref{eq:app-ell-restriction-gysin} is the smooth-divisor case of
the Hodge-module cycle-class construction \cite[\S1.15]{EllSaito1989}. 

\subsection{Localization and a Yoneda two-extension}
\label{app:ell-localization}

Write $j:U=X\setminus D\hookrightarrow X$. There are  two associated localization
triangles are
\begin{align*}
 j_!\mathbb Q_U^H&\longrightarrow\mathbb Q_X^H
       \xrightarrow{\eta}i_+\mathbb Q_D^H\xrightarrow{+1},\\
 i_+\mathbb Q_D^H(-1)[-2]&\xrightarrow{g(-1)[-2]}
       \mathbb Q_X^H\longrightarrow j_+\mathbb Q_U^H
       \xrightarrow{+1}.
\end{align*}
They will realize $\ell$ as a higher extension class.
Put
\[
 A=\mathbb Q_X^H[d],\quad C=i_+\mathbb Q_D^H[d-1],\quad
 E_!=j_!\mathbb Q_U^H[d],\quad E_*=j_+\mathbb Q_U^H[d].
\]
These four objects belong to $\operatorname{MHM}(X)$: the assertion
for $E_!$ and $E_*$ follows from the perverse exactness of pushforward
along the affine open immersion $j$. The triangles give exact sequences
\begin{equation}\label{eq:app-ell-two-short-exact}
 \begin{gathered}
 0\longrightarrow C\xrightarrow{a}E_!
       \longrightarrow A\longrightarrow0,\\
 0\longrightarrow A(1)\longrightarrow E_*(1)
       \xrightarrow{q}C\longrightarrow0.
 \end{gathered}
\end{equation}
Choose the signs of $a$ and $q$ so that the connecting morphisms are
$\eta[d]:A\to C[1]$ and $g[d-1]:C\to A(1)[1]$, respectively.

Splicing \eqref{eq:app-ell-two-short-exact} gives
\begin{equation}\label{eq:app-ell-yoneda}
 0\longrightarrow A(1)\longrightarrow E_*(1)
   \xrightarrow{a\circ q}E_!\longrightarrow A\longrightarrow0.
\end{equation}

Under the identification of Yoneda extensions with morphisms in the
derived category, splicing corresponds to composing the connecting
morphisms (\cite[Tag~06XP]{StacksProject}, see discussion after Lemma~13.27.6).
Thus the class of \eqref{eq:app-ell-yoneda} is the composite
\[
 A\xrightarrow{\eta[d]} C[1]\xrightarrow{g[d]} A(1)[2].
\]
By \eqref{eq:app-ell-restriction-gysin} this is
$\ell[d]\in\operatorname{Ext}^2_{\operatorname{MHM}(X)}(A,A(1))$.

\subsection{Betti class, Thom class, and cup product}
\label{app:ell-betti}

The rational realization of $\ell$, denoted
$\operatorname{rat}(\ell)$, belongs to
\[
 \operatorname{Hom}_{D_c^b(X,\mathbb Q)}
       (\mathbb Q_X,\mathbb Q_X(1)[2])
       =H^2(X,\mathbb Q(1)).
\]

The Thom isomorphism 
\[
 H^0(D,\mathbb Q)\xrightarrow{\ \sim\ }
 H_D^2(X,\mathbb Q(1))=H^2(X,X\setminus D;\mathbb Q(1)).
\]
Under this isomorphism $1$ maps to the Thom class (see \cite[Thm.~10.4 and \S11]{MilnorStasheff1974}). In sheaf terms, the Thom isomorphism is obtained
by applying $H^0(D,-)$ to $\mathbb Q_D\simeq i^!\mathbb Q_X(1)[2]$. The image of the Thom class in ordinary
cohomology is $i_*1=[D]=\operatorname{rat}(\ell)$. 
With the Tate factor suppressed, $[D]$ is the Poincar\'e dual of the
Borel--Moore fundamental class of $D$ pushed forward to $X$.

The action on cohomology is
\begin{equation}\label{eq:app-ell-cup}
 H^k(\ell):H^k(X,\mathbb Q)\longrightarrow H^{k+2}(X,\mathbb Q)(1),
 \qquad \alpha\longmapsto \alpha \smile [D]=i_*i^*\alpha.
\end{equation}
The last equality is the projection formula
$i_*(i^*\alpha\smile1)=\alpha\smile i_*(1)$.
This is a morphism of mixed Hodge structures. In particular,
\[
 \ell\bigl(F^pH^k(X,\mathbb C)\bigr)
       \subseteq F^{p+1}H^{k+2}(X,\mathbb C).
\]

For any $K\in D^b\operatorname{MHM}(X)$, the corresponding
coefficient operator is the global morphism
\begin{equation}\label{eq:app-ell-coefficients}
 \ell_K:K=K\otimes\mathbb Q_X^H
       \xrightarrow{\mathrm{id}_K\otimes\ell}
       K\otimes\mathbb Q_X^H(1)[2]=K(1)[2].
\end{equation}
Tensoring \eqref{eq:app-ell-restriction-gysin} and using the
projection-formula isomorphism
$K\otimes i_+\mathbb Q_D^H\simeq i_+i^*K$
factors this operator through $i_+i^*K$. Note, this factorization does
not assert an isomorphism $i^!K\simeq i^*K(-1)[-2]$ for arbitrary $K$.

\subsection{Absolute Hodge cohomology and uniqueness of the lift}
\label{app:ell-absolute}

Let $\operatorname{MHS}$ denote the category of polarizable rational mixed Hodge structures. A mixed Hodge structure $H$ is polarizable if each pure Hodge structure $\operatorname{Gr}^W_m H$ admits a polarization. This is the sense of \emph{polarizable} in Saito's identification
$\operatorname{MHM}(\mathrm{pt})=\operatorname{MHS}$
\cite[Thm.~1.4]{EllSaito1989}. For a smooth projective complex
variety $Y$, its second absolute Hodge cohomology group with
coefficients in $\mathbb Q(1)$, denoted
$H^2_{\mathcal H}(Y,\mathbb Q(1))$, is defined to be the group of
morphisms
$\mathbb Q_Y^H\to\mathbb Q_Y^H(1)[2]$
in $D^b\operatorname{MHM}(Y)$; see
\cite[Definition~A.1.9]{EllHuberWildeshaus1998}.
Writing $a_Y:Y\to\mathrm{pt}$ and using
$\mathbb Q_Y^H=a_Y^*\mathbb Q$, adjunction gives
\begin{align*}
H^2_{\mathcal H}(Y,\mathbb Q(1))
&=
\operatorname{Hom}_{D^b\operatorname{MHM}(Y)}
  \bigl(\mathbb Q_Y^H,\mathbb Q_Y^H(1)[2]\bigr)\\
&\simeq
\operatorname{Hom}_{D^b\operatorname{MHS}}
  \bigl(\mathbb Q,a_{Y,+}\mathbb Q_Y^H(1)[2]\bigr).
\end{align*}
This is also the definition in
\cite[(2.1.1)]{EllSaitoRefined}, where the notation is
$H^2_{\mathcal D}$. Since $Y$ is smooth and projective, this group
agrees with rational Deligne cohomology;
see \cite[\S2.2]{EllSaitoRefined}.

Put $K_Y=a_{Y,+}\mathbb Q_Y^H(1)$, so that
$H^q(K_Y)=H^q(Y,\mathbb Q)(1)$.
We have an exact sequence
\begin{equation}\label{eq:app-ell-absolute-exact}
0\longrightarrow
\operatorname{Ext}^1_{\operatorname{MHS}}
  \bigl(\mathbb Q,H^1(Y,\mathbb Q)(1)\bigr)
\longrightarrow H^2_{\mathcal H}(Y,\mathbb Q(1))
\xrightarrow{\ \rho_Y\ }
\operatorname{Hom}_{\operatorname{MHS}}
  \bigl(\mathbb Q,H^2(Y,\mathbb Q)(1)\bigr)
\longrightarrow0,
\end{equation}
 see \cite[Remark following Corollary~A.1.10, p.~87]{EllHuberWildeshaus1998}.

Let $u:\mathbb Q_Y^H\to\mathbb Q_Y^H(1)[2]$ be a morphism in
$D^b\operatorname{MHM}(Y)$, and let
$\widetilde u:\mathbb Q\to K_Y[2]$ be its adjoint. Then
\[
\rho_Y(u)
=
H^0(\widetilde u):
\mathbb Q\longrightarrow H^2(Y,\mathbb Q)(1).
\]
The ordinary Betti class represented by $u$ is
$\rho_Y(u)(1)$. Thus the left-hand term of
\eqref{eq:app-ell-absolute-exact} measures the ambiguity in
lifting a fixed rational Hodge class.

For $X=\overline M_{0,r+1}$, Keel's theorem
\cite[\S2, Theorem~1]{Keel1992} gives the vanishing of odd
rational cohomology. In particular, $H^1(X,\mathbb Q)=0$.
Hence \eqref{eq:app-ell-absolute-exact} shows that
\[
\rho_X:
H^2_{\mathcal H}(X,\mathbb Q(1))
\xrightarrow{\ \sim\ }
\operatorname{Hom}_{\operatorname{MHS}}
  \bigl(\mathbb Q,H^2(X,\mathbb Q)(1)\bigr).
\]
Consequently, $\ell$ is the unique morphism in
$D^b\operatorname{MHM}(X)$ lifting the divisor class $[D]$. Note however, this uniqueness is not neccesary for running any of our arguments.

\subsection{The de Rham and smooth forms}
\label{app:ell-filtered}

Work on $X^{\mathrm{an}}$.  After removing the dimension shift, the
de Rham complex of the constant Hodge module is $\Omega_X^\bullet$.
Resolving each $\Omega_X^a$ by its Dolbeault complex gives the smooth
de Rham complex $\mathcal A_X^\bullet$.

Choose a smooth Hermitian metric $h$ on $L=\mathcal O_X(D)$ and let
$\Theta_h$ be the curvature of its Chern connection.  The closed $(1,1)$-form
$\theta=\frac{\sqrt{-1}}{2\pi}\Theta_h$ represents $c_1(L)$.
We claim that $\ell$ can be realized as
\begin{equation}\label{eq:app-ell-forms}
 \mathcal A_X^\bullet\longrightarrow
 \mathcal A_X^\bullet[2],
 \qquad \alpha\longmapsto\theta\wedge\alpha .
\end{equation}

We use the description of $\eta$ and $g$ from
\S\ref{app:ell-adjunction}.  The map $\eta$ is the unit of
$(i^*,i_+)$, so on de Rham complexes it is the restriction
$\mathcal A_X^\bullet\to i_*\mathcal A_D^\bullet$,
$\alpha\mapsto i^*\alpha$.  As we have mentioned before,
\[
g=\bigl(\mathbb D_X\eta\bigr)(1-d)[2-2d],
\qquad d:=\dim X.
\]
This map $g$ can be realized as a map $i_* \mathcal{C}_D^{\bullet}\to \mathcal{C}_X^{\bullet}[2]$ between complexes of currents $S$ on $D$ to the currents on $X$.  Instead of going into more detail to explain this identification, we simply note that for a current $S$ on $D$, the map $g$ sends it to the current $g(S)$ on $X$ given by
$\beta\mapsto S(i^*\beta)$.
 A smooth $k$-form $\gamma$ on $D$ defines the current
$\lambda\mapsto\int_D\gamma\wedge\lambda$.  One can show that $g(\gamma)$
is the $(k+2)$-current
\[
\beta\longmapsto\int_D\gamma\wedge i^*\beta,
\qquad \beta\in\mathcal A^{2d-k-2}_c(X).
\]
We have,
\[
g\eta(\alpha)(\beta)
 =\int_D i^*\alpha\wedge i^*\beta
 =\int_D i^*(\alpha\wedge\beta)
 =\bigl([D]_{\mathrm{cur}}\wedge\alpha\bigr)(\beta).
\]
Let $s_D$ be the rational section of $L=\mathcal O_X(D)$ that gives $D$. Set
$u=\log\|s_D\|_h^2$.  Locally on $X$, pick a local frame $e$. We have $s_D=ze$ for some rational function $z$. Let $\|e\|_h^2=e^{-\varphi}$. We have $u=\log|z|^2-\varphi$.
This $u$ is locally integrable across $D$ and defines a (0,0)-current on $X$.
Define the $(1,0)$-current $T=-\frac{\sqrt{-1}}{2\pi}\partial u$.  Explicitly, for a compactly supported
form $\beta$ of type $(d-1,d)$,
\[
T(\beta)=\frac{\sqrt{-1}}{2\pi}\int_X u\,\partial\beta .
\]
The Poincar\'e--Lelong formula (\cite[Ch.~V, (13.2), p.~271]{DemaillyCADG}) gives
\[
dT=\frac{\sqrt{-1}}{2\pi}\partial\bar\partial u
   =[D]_{\mathrm{cur}}-\theta .
\]

For a smooth form $\alpha$,
put $H(\alpha)=T\wedge\alpha$.  Since $T$ has degree one, the Leibniz
rule gives
\[
dH(\alpha)+H(d\alpha)
=dT\wedge\alpha
=[D]_{\mathrm{cur}}\wedge\alpha-\theta\wedge\alpha .
\]
Thus $H$ is a homotopy between the two operators. Let $J:\mathcal A_X^\bullet\hookrightarrow\mathcal C_X^\bullet$ be the
inclusion of smooth forms into currents. It is well-known that $J$ is a
quasi-isomorphism.  The homotopy $H$ identifies
$[D]_{\mathrm{cur}}\wedge(-)$ with $J\circ(\theta\wedge(-))$,
so after inverting $J$ the map $\ell=g\eta=[D]_{\mathrm{cur}}\wedge(-)$ is represented by
$\theta\wedge(-)$.

\section*{Acknowledgements}
The author thanks Sebastian Casalaina-Martin, who has contributed by providing constructive feedback, making improvements in many versions of this article, answering many questions the author had about moduli of curves and stacks, and for interesting discussions related to the article. The author thanks his advisor, Mircea Musta\c{t}\u{a}, for useful discussions and all the support provided. Also, the author thanks Dan Petersen, Younghan Bae, and Sam Payne for helpful discussions about the geometry of the moduli spaces of curves. In particular, this work has been inspired by work of Dan Petersen. 

\section*{Declaration on the use of artificial intelligence} During the development and preparation of this manuscript, the authors used ChatGPT to discuss possible approaches to arguments concerning the decomposition theorem, to test formulations, and to improve the exposition. All mathematical statements, proofs, and references appearing in the manuscript were independently checked, revised, and approved by the author, who assumes full responsibility for the content and correctness of the work.

\bibliographystyle{amsalpha}
\bibliography{References}

@article{KnudsenII,
  author  = {Knudsen, Finn Faye},
  title   = {The projectivity of the moduli space of stable curves. II. The stacks $M_{g,n}$},
  journal = {Mathematica Scandinavica},
  volume  = {52},
  number  = {2},
  pages   = {161--199},
  year    = {1983}
}

@article{Keel1992,
  author = {Keel, Sean},
  title = {Intersection theory of moduli space of stable $N$-pointed curves of genus zero},
  journal = {Transactions of the American Mathematical Society},
  volume = {330},
  number = {2},
  pages = {545--574},
  year = {1992}
}

@article{AluffiMarcolliNascimento2025,
  author  = {Aluffi, Paolo and Marcolli, Matilde and Nascimento, Eduardo},
  title   = {Explicit formulas for the {G}rothendieck class of {$M_{0,n}$}},
  journal = {Moduli},
  volume  = {2},
  year    = {2025},
  pages   = {1--32},
}

@article{Hassett2003,
  author  = {Hassett, Brendan},
  title   = {Moduli spaces of weighted pointed stable curves},
  journal = {Advances in Mathematics},
  volume  = {173},
  number  = {2},
  pages   = {316--352},
  year    = {2003},
  doi     = {10.1016/S0001-8708(02)00058-0},
  eprint  = {math/0205009},
  archivePrefix = {arXiv},
  primaryClass = {math.AG}
}

@book{BernsteinLunts1994,
  author    = {Bernstein, Joseph and Lunts, Valery},
  title     = {Equivariant Sheaves and Functors},
  series    = {Lecture Notes in Mathematics},
  volume    = {1578},
  publisher = {Springer-Verlag},
  address   = {Berlin},
  year      = {1994},
  doi       = {10.1007/BFb0073549},
  isbn      = {978-3-540-58071-3}
}

@article{BBD,
  author = {Beilinson, Alexander A. and Bernstein, Joseph and Deligne, Pierre},
  title = {Faisceaux pervers},
  journal = {Ast\'erisque},
  volume = {100},
  year = {1982},
  pages = {5--171},
  note = {Avec la collaboration de Ofer Gabber}
}

@article{Saito1990,
  author    = {Morihiko Saito},
  title     = {Mixed Hodge Modules},
  journal   = {Publications of the Research Institute for Mathematical Sciences},
  volume    = {26},
  number    = {2},
  year      = {1990},
  pages     = {221--333},
}

@misc{Schmitt2020,
  author       = {Schmitt, Johannes},
  title        = {The moduli space of curves},
  year         = {2020},
  note         = {Lecture notes, University of Bonn},
  url          = {https://www.math.uni-bonn.de/~schmitt/ModCurves/Script.pdf}
}

@misc{achar_2013,
  author       = {Pramod N. Achar},
  title        = {Equivariant Mixed {H}odge Modules},
  howpublished = {Lecture notes from the {C}lay {M}athematics {I}nstitute workshop on Mixed {H}odge Modules and Applications},
  year         = {2013},
  note         = {\url{https://www.math.lsu.edu/~pramod/docs/emhm.pdf}}
}

@article{tubach_2024,
  author  = {Tubach, Swann},
  title   = {Mixed {H}odge modules on stacks},
  journal = {Forum Math. Sigma},
  volume  = {13},
  pages   = {e175},
  year    = {2025},
  doi     = {10.1017/fms.2025.10122}
}

@article{Ngo2010,
  author  = {Ng{\^o}, Bao Ch{\^a}u},
  title   = {Le lemme fondamental pour les alg{\`e}bres de {L}ie},
  journal = {Publications Math{\'e}matiques de l'IH{\'E}S},
  volume  = {111},
  year    = {2010},
  pages   = {1--169},
  doi     = {10.1007/s10240-010-0026-7}
}

@article{Ceyhan2009,
  author  = {Ceyhan, {\"O}zg{\"u}r},
  title   = {Chow groups of the moduli spaces of weighted pointed stable curves of genus zero},
  journal = {Advances in Mathematics},
  volume  = {221},
  number  = {6},
  pages   = {1964--1978},
  year    = {2009},
  eprint  = {math/0702472},
  archivePrefix = {arXiv},
  primaryClass = {math.AG}
}

@article{dCM2009,
  author       = {de Cataldo, Mark Andrea A. and Migliorini, Luca},
  title        = {The decomposition theorem, perverse sheaves and the topology of algebraic maps},
  journal      = {Bulletin of the American Mathematical Society},
  volume       = {46},
  number       = {4},
  pages        = {535--633},
  year         = {2009},
  doi          = {10.1090/S0273-0979-09-01260-9},
  eprint       = {0712.0349},
  archivePrefix= {arXiv},
  primaryClass = {math.AG}
}

@article{Sharma2019PsiHassett,
  author  = {Sharma, Nand},
  title   = {Psi-class intersections on {Hassett} spaces for genus 0 with all weights {$1/2$}},
  journal = {Rocky Mountain Journal of Mathematics},
  volume  = {49},
  number  = {7},
  year    = {2019},
  pages   = {2297--2324},
  doi     = {10.1216/RMJ-2019-49-7-2297},
  eprint  = {1801.09013},
  archivePrefix = {arXiv},
  primaryClass  = {math.AG}
}

@misc{CMZlog_general_type_KSBA,
      title={General moduli spaces of  {KSBA} stable pairs are naturally of log general type}, 
      author={Casalaina-Martin, Sebastian and Zhjeqi, Shend},
      year={2026},
      note ={preprint}
}

@misc{StacksProject,
  author       = {{Stacks Project Authors}},
  title        = {{The Stacks Project}},
  howpublished = {\url{https://stacks.math.columbia.edu}}
}

@article{deCataldoMigliorini2005HodgeTheoryAlgebraicMaps,
  author  = {de Cataldo, Mark Andrea A. and Migliorini, Luca},
  title   = {The {Hodge} theory of algebraic maps},
  journal = {Annales scientifiques de l'\'Ecole Normale Sup\'erieure},
  series  = {4},
  volume  = {38},
  number  = {5},
  pages   = {693--750},
  year    = {2005},
  doi     = {10.1016/j.ansens.2005.07.001},
  eprint  = {math/0306030},
  archivePrefix = {arXiv},
  primaryClass  = {math.AG},
  mrnumber = {2195257},
  zbl      = {1094.14005}
}

@misc{stacks-project,
  author       = {The {Stacks project authors}},
  title        = {The Stacks project},
  howpublished = {\url{https://stacks.math.columbia.edu}},
  year         = {2026},
}

@article{JuteauMautnerWilliamson2014Parity,
  author  = {Juteau, Daniel and Mautner, Carl and Williamson, Geordie},
  title   = {Parity sheaves},
  journal = {Journal of the American Mathematical Society},
  volume  = {27},
  number  = {4},
  year    = {2014},
  pages   = {1169--1212},
  doi     = {10.1090/S0894-0347-2014-00804-3},
  eprint  = {0906.2994},
  archivePrefix = {arXiv},
  primaryClass = {math.RT}
}

@article{GraberPandharipande2003,
  author  = {Graber, Tom and Pandharipande, Rahul},
  title   = {Constructions of nontautological classes on moduli spaces
             of curves},
  journal = {Michigan Mathematical Journal},
  volume  = {51},
  number  = {1},
  year    = {2003},
  pages   = {93--109},
  doi     = {10.1307/mmj/1049832895},
  eprint  = {math/0104057},
  archivePrefix = {arXiv},
  primaryClass  = {math.AG}
}

@article{LiFMmotive,
  author  = {Li, Li},
  title   = {Chow motive of Fulton--MacPherson configuration spaces and
             wonderful compactifications},
  journal = {Michigan Math. J.},
  volume  = {58},
  number  = {2},
  pages   = {565--598},
  year    = {2009},
  doi     = {10.1307/mmj/1250169077}
}

@article{Sato2013,
  author  = {Sato, Fumitoshi},
  title   = {The Chow motives of relative Fulton--MacPherson space},
  journal = {Math. Scand.},
  volume  = {113},
  number  = {1},
  pages   = {20--29},
  year    = {2013},
  doi     = {10.7146/math.scand.a-15479}
}

@article{PetersenFMChow,
  author  = {Petersen, Dan},
  title   = {The Chow ring of a Fulton--MacPherson compactification},
  journal = {Michigan Math. J.},
  volume  = {66},
  number  = {1},
  pages   = {195--202},
  year    = {2017},
  doi     = {10.1307/mmj/1488510032}
}

@article{BergstromMinabe,
  author  = {Bergstr{\"o}m, Jonas and Minabe, Satoshi},
  title   = {On the cohomology of moduli spaces of (weighted) stable
             rational curves},
  journal = {Math. Z.},
  volume  = {275},
  number  = {3--4},
  pages   = {1095--1108},
  year    = {2013},
  doi     = {10.1007/s00209-013-1171-8},
  eprint  = {1111.6438},
  archivePrefix = {arXiv},
  primaryClass  = {math.AG}
}

@article{PetersenTommasi2014,
  author  = {Petersen, Dan and Tommasi, Orsola},
  title   = {The {G}orenstein conjecture fails for the tautological ring of            {$\overline{\mathcal{M}}_{2,n}$}},
  journal = {Invent. Math.},
  volume  = {196},
  number  = {1},
  pages   = {139--161},
  year    = {2014},
  doi     = {10.1007/s00222-013-0466-z},
  eprint  = {1210.5761},
  archivePrefix = {arXiv},
  primaryClass  = {math.AG}
}

@article{Petersen2016,
  author  = {Petersen, Dan},
  title   = {Tautological rings of spaces of pointed genus two curves of compact type},
  journal = {Compos. Math.},
  volume  = {152},
  number  = {7},
  pages   = {1398--1420},
  year    = {2016},
  doi     = {10.1112/S0010437X16007478},
  eprint  = {1310.7369},
  archivePrefix = {arXiv},
  primaryClass  = {math.AG}
}

@article{MSV,
  author  = {Migliorini, Luca and Shende, Vivek and Viviani, Filippo},
  title   = {A support theorem for Hilbert schemes of planar curves, {II}},
  journal = {Compos. Math.},
  volume  = {157},
  number  = {4},
  pages   = {835--882},
  year    = {2021},
  doi     = {10.1112/S0010437X20007745},
  eprint  = {1508.07602},
  archivePrefix = {arXiv},
  primaryClass  = {math.AG}
}

@misc{PPSW2026,
  author        = {Pandharipande, Rahul and Petersen, Dan and
                   Schmitt, Johannes and Wood, Sofia},
  title         = {Universal compactified Jacobians: cohomological invariance
                   and boundary combinatorics},
  year          = {2026},
  eprint        = {2604.18377},
  archivePrefix = {arXiv},
  primaryClass  = {math.AG}
}

@misc{Wu2026,
  author        = {Wu, Yifan},
  title         = {Support theorem of universal compactified Jacobians},
  year          = {2026},
  eprint        = {2605.03097},
  archivePrefix = {arXiv},
  primaryClass  = {math.AG}
}

@article{DavisonBPS,
  author  = {Davison, Ben},
  title   = {{BPS} Lie algebras and the less perverse filtration on the
             preprojective {CoHA}},
  journal = {Adv. Math.},
  volume  = {463},
  pages   = {Paper No. 110114, 75},
  year    = {2025},
  doi     = {10.1016/j.aim.2025.110114},
  eprint  = {2007.03289},
  archivePrefix = {arXiv},
  primaryClass  = {math.RT}
}

@article{GoettscheSoergel1993,
  author  = {G{\"o}ttsche, Lothar and Soergel, Wolfgang},
  title   = {Perverse sheaves and the cohomology of {Hilbert} schemes of
             smooth algebraic surfaces},
  journal = {Math. Ann.},
  volume  = {296},
  number  = {2},
  pages   = {235--245},
  year    = {1993},
  doi     = {10.1007/BF01445104}
}

@article{Franco2020,
  author  = {Franco, Davide},
  title   = {Explicit decomposition theorem for special {Schubert} varieties},
  journal = {Forum Math.},
  volume  = {32},
  number  = {2},
  pages   = {447--470},
  year    = {2020},
  doi     = {10.1515/forum-2019-0064},
  eprint  = {1809.08012},
  archivePrefix = {arXiv},
  primaryClass  = {math.AG}
}

@misc{FelisettiSzenesTrapeznikova2025,
  author        = {Felisetti, Camilla and Szenes, Andr{\'a}s and
                   Trapeznikova, Olga},
  title         = {Parabolic bundles and the intersection cohomology of
                   moduli spaces of vector bundles on curves},
  year          = {2025},
  eprint        = {2502.20327},
  archivePrefix = {arXiv},
  primaryClass  = {math.AG}
}

@article{KontsevichManin1994,
  author  = {Kontsevich, Maxim and Manin, Yuri I.},
  title   = {{G}romov--{W}itten classes, quantum cohomology, and enumerative geometry},
  journal = {Comm. Math. Phys.},
  volume  = {164},
  number  = {3},
  pages   = {525--562},
  year    = {1994},
  doi     = {10.1007/BF02101490}
}

@article{CattaniKaplanSchmid1987,
  author  = {Cattani, Eduardo and Kaplan, Aroldo and Schmid, Wilfried},
  title   = {{$L^2$} and intersection cohomologies for a polarizable variation of {H}odge structure},
  journal = {Inventiones Mathematicae},
  volume  = {87},
  number  = {2},
  pages   = {217--252},
  year    = {1987},
  doi     = {10.1007/BF01389415}
}

@misc{Zhang2026,
  author        = {Hao Zhang},
  title         = {On the decomposition theorem for forgetful maps between
                   moduli spaces of stable pointed curves},
  year          = {2026},
  eprint        = {2608.10461},
  archivePrefix = {arXiv},
  primaryClass  = {math.AG},
  url           = {https://arxiv.org/abs/2608.10461}
}

@article{MiglioriniShende2013,
  author  = {Luca Migliorini and Vivek Shende},
  title   = {A support theorem for Hilbert schemes of planar curves},
  journal = {Journal of the European Mathematical Society},
  volume  = {15},
  number  = {6},
  pages   = {2353--2367},
  year    = {2013},
  doi     = {10.4171/JEMS/423},
  url     = {https://doi.org/10.4171/JEMS/423},
}

@article{MaulikYun2014,
  author  = {Davesh Maulik and Zhiwei Yun},
  title   = {Macdonald formula for curves with planar singularities},
  journal = {Journal f{\"u}r die reine und angewandte Mathematik},
  volume  = {694},
  pages   = {27--48},
  year    = {2014},
  doi     = {10.1515/crelle-2012-0093},
  url     = {https://doi.org/10.1515/crelle-2012-0093},
}

@misc{MauriMiglioriniPagaria2023,
  author        = {Mauri, Mirko and Migliorini, Luca and Pagaria, Roberto},
  title         = {Combinatorial Decomposition Theorem for {Hitchin} Systems via Zonotopes},
  year          = {2023},
  eprint        = {2209.00621},
  archivePrefix = {arXiv},
  primaryClass  = {math.AG},
  url           = {https://arxiv.org/abs/2209.00621}
}

@article{MaulikShen2021Endoscopic,
  author  = {Maulik, Davesh and Shen, Junliang},
  title   = {Endoscopic decompositions and the {Hausel--Thaddeus} conjecture},
  journal = {Forum of Mathematics, Pi},
  volume  = {9},
  pages   = {e8},
  year    = {2021},
  doi     = {10.1017/fmp.2021.7},
  url     = {https://doi.org/10.1017/fmp.2021.7}
}

@article{MaulikShen2022IntersectionCohomology,
  author  = {Maulik, Davesh and Shen, Junliang},
  title   = {On the intersection cohomology of the moduli of
             {$\mathrm{SL}_n$}-{Higgs} bundles on a curve},
  journal = {Journal of Topology},
  volume  = {15},
  number  = {3},
  pages   = {1034--1057},
  year    = {2022},
  doi     = {10.1112/topo.12250},
  url     = {https://doi.org/10.1112/topo.12250}
}

@misc{deCataldoKimSchnell2026Support,
  author        = {de Cataldo, Mark Andrea A. and Kim, Yoon-Joo
                   and Schnell, Christian},
  title         = {Meromorphic Group Actions and the Support Theorem
                   for {Lagrangian} Fibrations},
  year          = {2026},
  eprint        = {2607.12312},
  archivePrefix = {arXiv},
  primaryClass  = {math.AG},
  doi           = {10.48550/arXiv.2607.12312},
  url           = {https://arxiv.org/abs/2607.12312}
}

@misc{Schnell2023HodgeTheory,
  author        = {Schnell, Christian},
  title         = {Hodge Theory and {Lagrangian} Fibrations on
                   Holomorphic Symplectic Manifolds},
  year          = {2023},
  eprint        = {2303.05364},
  archivePrefix = {arXiv},
  primaryClass  = {math.AG},
  doi           = {10.48550/arXiv.2303.05364},
  url           = {https://arxiv.org/abs/2303.05364}
}

@article{GrushevskyHulek2017Satake,
  author  = {Grushevsky, Samuel and Hulek, Klaus},
  title   = {The intersection cohomology of the {Satake} compactification
             of {$\mathcal{A}_g$} for {$g \leq 4$}},
  journal = {Mathematische Annalen},
  volume  = {369},
  number  = {3--4},
  pages   = {1353--1381},
  year    = {2017},
  doi     = {10.1007/s00208-016-1491-1},
  url     = {https://doi.org/10.1007/s00208-016-1491-1}
}

@misc{Park2023DuBois,
  author        = {Park, Sung Gi},
  title         = {{Du Bois} complex and extension of forms beyond rational singularities},
  year          = {2023},
  eprint        = {2311.15159},
  archivePrefix = {arXiv},
  primaryClass  = {math.AG},
  url           = {https://arxiv.org/abs/2311.15159}
}

@article{deCataldoHeinlothMigliorini2021,
  author  = {de Cataldo, Mark Andrea A. and Heinloth, Jochen and Migliorini, Luca},
  title   = {A Support Theorem for the {Hitchin} Fibration:
             The Case of {$\mathrm{GL}_n$} and {$K_C$}},
  journal = {Journal für die reine und angewandte Mathematik
             (Crelles Journal)},
  volume  = {780},
  pages   = {41--77},
  year    = {2021},
  doi     = {10.1515/crelle-2021-0045},
  url     = {https://doi.org/10.1515/crelle-2021-0045}
}

@article{MaulikShen2023CohomologicalIndependence,
  author  = {Maulik, Davesh and Shen, Junliang},
  title   = {Cohomological {$\chi$}-Independence for Moduli of
             One-Dimensional Sheaves and Moduli of {Higgs} Bundles},
  journal = {Geometry \& Topology},
  volume  = {27},
  number  = {4},
  pages   = {1539--1586},
  year    = {2023},
  doi     = {10.2140/gt.2023.27.1539},
  url     = {https://doi.org/10.2140/gt.2023.27.1539}
}

@article{AcharKitchen2014,
  author  = {Achar, Pramod N. and Kitchen, S.},
  title   = {Koszul duality and mixed {Hodge} modules},
  journal = {International Mathematics Research Notices},
  volume  = {2014},
  number  = {21},
  pages   = {5874--5911},
  year    = {2014},
  doi     = {10.1093/imrn/rnt148},
  eprint  = {1105.2181},
  archivePrefix = {arXiv},
  primaryClass  = {math.RT}
}

@article{EllSaito1989,
  author  = {Saito, Morihiko},
  title   = {Introduction to mixed {Hodge} modules},
  journal = {Ast{\'e}risque},
  volume  = {179--180},
  year    = {1989},
  pages   = {145--162},
  url     = {https://www.numdam.org/item/AST_1989__179-180__145_0/}
}

@misc{EllSaitoRefined,
  author        = {Saito, Morihiko},
  title         = {Refined Cycle Maps},
  year          = {2001},
  eprint        = {math/0103116},
  archivePrefix = {arXiv},
  primaryClass  = {math.AG},
  note          = {Version 5; especially Sections 2.1--2.2},
  url           = {https://arxiv.org/abs/math/0103116}
}

@article{EllHuberWildeshaus1998,
  author  = {Huber, Annette and Wildeshaus, J{\"o}rg},
  title   = {Classical motivic polylogarithm according to
             {Beilinson} and {Deligne}},
  journal = {Documenta Mathematica},
  volume  = {3},
  year    = {1998},
  pages   = {27--133},
  doi     = {10.4171/DM/37-5}
}

@misc{HennecartNAH,
  author        = {Hennecart, Lucien},
  title         = {Nonabelian {Hodge} isomorphisms for stacks and
                   cohomological {Hall} algebras},
  year          = {2023},
  eprint        = {2307.09920},
  archivePrefix = {arXiv},
  primaryClass  = {math.AG}
}

@article{Mather2012,
  author  = {Mather, John},
  title   = {Notes on topological stability},
  journal = {Bulletin of the American Mathematical Society (N.S.)},
  volume  = {49},
  number  = {4},
  year    = {2012},
  pages   = {475--506},
  doi     = {10.1090/S0273-0979-2012-01383-6}
}

@book{Dimca2004,
  author    = {Dimca, Alexandru},
  title     = {Sheaves in Topology},
  series    = {Universitext},
  publisher = {Springer-Verlag},
  address   = {Berlin},
  year      = {2004},
  isbn      = {978-3-540-20665-1},
  doi       = {10.1007/978-3-642-18868-8}
}

@book{MilnorStasheff1974,
  author    = {Milnor, John W. and Stasheff, James D.},
  title     = {Characteristic Classes},
  series    = {Annals of Mathematics Studies},
  number    = {76},
  publisher = {Princeton University Press},
  address   = {Princeton, NJ},
  year      = {1974},
  isbn      = {0-691-08122-0}
}

@misc{DemaillyCADG,
  author = {Demailly, Jean-Pierre},
  title  = {Complex Analytic and Differential Geometry},
  year   = {2012},
  note   = {Online book, version of June 21, 2012},
  url    = {https://www-fourier.univ-grenoble-alpes.fr/~demailly/manuscripts/agbook.pdf}
}

@misc{Saito01,
  author        = {Saito, Morihiko},
  title         = {Refined Cycle Maps},
  year          = {2001},
  eprint        = {math/0103116},
  archivePrefix = {arXiv},
  primaryClass  = {math.AG},
  doi           = {10.48550/arXiv.math/0103116},
  url           = {https://arxiv.org/abs/math/0103116}
}

\end{document}